\documentclass[reqno, 12pt]{smfart}
\makeatletter
\def\@by{by}
\makeatother
\usepackage[bbgreekl]{mathbbol}
\usepackage{amsmath,amssymb,amsthm,amsfonts, amscd, url, enumerate, leftidx}
\usepackage{appendix}
\usepackage{extarrows}
\usepackage{enumitem}
\usepackage[numeric]{amsrefs}

\usepackage[mathscr]{eucal}
\usepackage{etoolbox} 
\input xy
\xyoption{all}

\usepackage{tikz}
\usetikzlibrary{matrix}
\usetikzlibrary{cd}

\makeatletter
\def\@tocline#1#2#3#4#5#6#7{\relax
	\ifnum #1>\c@tocdepth 
	\else
	\par \addpenalty\@secpenalty\addvspace{#2}%
	\begingroup \hyphenpenalty\@M
	\@ifempty{#4}{%
		\@tempdima\csname r@tocindent\number#1\endcsname\relax
	}{%
		\@tempdima#4\relax
	}%
	\parindent\z@ \leftskip#3\relax \advance\leftskip\@tempdima\relax
	\rightskip\@pnumwidth plus4em \parfillskip-\@pnumwidth
	#5\leavevmode\hskip-\@tempdima
	\ifcase #1
	\or\or \hskip 1em \or \hskip 2em \else \hskip 3em \fi%
	#6\nobreak\relax
	\dotfill\hbox to\@pnumwidth{\@tocpagenum{#7}}\par
	\nobreak
	\endgroup
	\fi}
\makeatother

\usepackage{graphicx}
\usepackage{hyperref}
\hypersetup{
pdftitle={Quantum and iquantum dualities for metaplectic Gelfand--Graev spaces},	
pdfauthor={Valentin Buciumas}
}

\newcounter{todo}

\usepackage{mathptmx} 
\usepackage[scaled=0.90]{helvet} 
\usepackage{courier} 
\normalfont
\usepackage[T1]{fontenc}
\newcommand{\vol}{\textsf{vol}}

\DeclareMathOperator{\Hom}{Hom}

\DeclareMathOperator{\End}{End}
\DeclareMathOperator{\Span}{Span}
\DeclareMathOperator{\Avg}{Avg}

\newcommand{\define}[4]{\expandafter#1\csname#3#4\endcsname{#2{#4}}}
\forcsvlist{\define{\DeclareMathOperator}{}{}}{ad,Ad,codim,GL,SL,vdim, Sp} 
\forcsvlist{\define{\newcommand}{\mathbf}{b}}{A,B,C,D,H,S,T,U,v,w,Z,a,b,i,j,k,g,1,K} 
\forcsvlist{\define{\newcommand}{\mathbb}{bb}}{A,B,D,H,N,Z,F,Q,R,P,S,C,T,L,G,V} 
\forcsvlist{\define{\newcommand}{\mathcal}{c}}{A,B,C,D,E,F,G,H,I,J,K,L,M,N,O,P,Q,R,S,T,U,V,W,X,Y,Z} 
\forcsvlist{\define{\newcommand}{\mathfrak}{f}}{a,h,g,gl,H,I,p,S,sl,z,W} 
\forcsvlist{\define{\newcommand}{\mathrm}{}}{crit,id,Id,pt,op,sm,gdim,aff,Ann,asph,colim,ext,Ext,Frac,gr,Gr,Ind,Ker,Mat,mon,Proj,Res,RHom,rk,Stab,Sym,sgn,Tor,Tr,triv,ind} 
\forcsvlist{\define{\DeclareMathOperator}{\mathsf}{}}{BM,Bun,Coh,Coker,Cone,Fl,Fun,Graph,Hecke,Higgs,loc,Pol,Quot,Spec,Rep,Supp,Vect} 
\def\<{\langle}%
\def\>{\rangle}%
\def\-{\text{-}}%

\newtheorem*{nthm}{Theorem}
\newtheorem*{nprop}{Proposition}
\newtheorem*{nlem}{Lemma}
\newtheorem*{ncor}{Corollary}

\newtheorem*{nrem}{Remark}
\newtheorem*{notrem}{Notational Remark}

\newtheorem*{hypo}{Hypothesis}

\theoremstyle{plain}
\newtheorem{introtheorem}{Theorem}

\newtheorem{introcorollary}[introtheorem]{Corollary}

\newtheorem{introtheoremC}{Theorem}

\newtheorem{introcorollaryC}[introtheoremC]{Corollary}

\makeatletter
\let\smf@begintheorem@orig\@begintheorem
\def\@begintheorem#1#2[#3]{%
	\smf@begintheorem@orig{#1}{#2}[#3]%
\@ifempty{#2}%
{\phantomsection}%
{\Hy@raisedlink{\hyper@anchorstart{\@currentHref}\hyper@anchorend}}%
	\ignorespaces}
\makeatother

\newcommand{\be}{\begin{eqnarray}}
\newcommand{\ee}{\end{eqnarray}}

\newcommand{\tpoint}[1]{\subsubsection{#1}}

\numberwithin{equation}{section}

\newcommand{\GLrn}{\widetilde{\GL}^{(n)}_r}
\newcommand{\Sprn}{\widetilde{\Sp}^{(n)}_{2r}}

\newcommand{\lv}{\check{\lambda}}
\newcommand{\mv}{\check{\mu}}
\newcommand{\nv}{\check{\nu}}

\newcommand{\rhov}{\check{\rho}}

\newcommand{\Qv}{\check{Q}}
\newcommand{\av}{\check{a}}

\newcommand{\ta}{\widetilde{a}}

\newcommand{\tav}{\widetilde{a}^\vee}
\newcommand{\betav}{\check{\beta}}

\newcommand{\etav}{\check{\eta}}
\newcommand{\ev}{\check{e}}

\newcommand{\bfi}{\mathbf{i}}
\newcommand{\bfj}{{\mathbf{j}}}
\newcommand{\bfk}{\mathbf{k}}

\newcommand{\bfz}{\mathbf{z}}
\newcommand{\bfu}{\mathbf{u}}
\newcommand{\bfs}{\mathbf{s}}

\newcommand{\res}{\operatorname{res}}
\newcommand{\redpi}{\operatorname{red}}

\newcommand{\mfpq}{\mathfrak{pq}}

\newcommand{\scrT}{\mathscr{T}}
\newcommand{\scrS}{\mathscr{S}}

\newcommand{\la}{\langle}
\newcommand{\ra}{\rangle}

\newcommand{\Ciota}{\C^{\iota}}

\newcommand{\Cvg}{\C_{\tau, \bbg}}
\newcommand{\bbg}{\mathbb{g}}

\newcommand{\K}{\mathscr{K}}
\newcommand{\Q}{\mathbb{Q}}

\newcommand{\C} {\mathbb{C}}

\newcommand{\Z}{\mathbb{Z}}
\newcommand{\N}{\mathbb{N}}
\renewcommand{\O}{\mathscr{O}}

\newcommand{\Bs}{\mathsf{B}}
\newcommand{\Qs}{\mathsf{Q}}

\newcommand{\ZZ}{\mathbb{Z}}

\newcommand{\CC}{\mathbb{C}}
\newcommand{\TT}{\mathbb{T}}
\newcommand{\YY}{\mathbb{Y}}

\newcommand{\avg}{\mathrm{Av}^{gen}_{U^-}}
\newcommand{\bG}{\mathbf{G}}

\newcommand{\FSWA}{\mathcal{F}^A_{SW}}

\newcommand{\FSWC}{\mathcal{F}^C_{SW}}

\newcommand{\Rv}{\check{R}}

\newcommand{\Piv}{\check{\Pi}}
\newcommand{\Phiv}{\check{\Phi}}

\newcommand{\Waff}{W_{\mathrm{aff}}}
\newcommand{\Haff}{H_{\mathrm{aff}}}
\newcommand{\tHaff}{\widetilde{H}_{\mathrm{aff}}}
\newcommand{\Hsph}{H_{\mathrm{sph}}}
\newcommand{\tHsph}{\widetilde{H}_{\mathrm{sph}}}
\newcommand{\VV}{\mathbb{V}}
\newcommand{\VVsph}{\VV_{\mathrm{sph}}}
\newcommand{\vv}{\mathbb{v}}
\newcommand{\vvsph}[1]{[\mathbb{v}_{#1}]}
\newcommand{\vvp}{{\mathbb{w}}}
\newcommand{\vvq}{\mathbb{v}}
\newcommand{\vvpsph}[1]{[\vvp_{#1}]}
\newcommand{\vvqsph}[1]{[\vvq_{#1}]}

\newcommand{\Vmzr}{V_m(z)^{\otimes r}}
\newcommand{\Vmz}{V_m(z)}

\newcommand{\HaffA}{H_{\mathrm{aff}}^A}

\newcommand{\HaffC}{H_{\mathrm{aff}}^C}
\newcommand{\HA}{H^A}

\newcommand{\HC}{H^C}

\newcommand{\As}{\mathsf{A}}

\newcommand{\tAQn}{\mathsf{A}^-_{(\Qs,n)}}
\newcommand{\tboxQn}{\square_{(\Qs,n)}}

\newcommand{\WA}{W^A}

\newcommand{\WC}{W^C}

\newcommand{\mcD}{\mathcal{D}}
\newcommand{\mcDA}{\mathcal{D}_A}

\newcommand{\mcDC}{\mathcal{D}_C}
\newcommand{\mcDAt}{\widetilde{\mathcal{D}}_A}

\newcommand{\mcDCt}{\widetilde{\mathcal{D}}_C}
\newcommand{\mcDv}{\check{\mcD}}
\newcommand{\mcDt}{\mathcal{D}_{(\Qs,n)}}

\newcommand{\mcP}{\mathcal{P}}

\newcommand{\dw}{\dot{w}}

\newcommand{\dx}{\dot{x}}

\newcommand{\Iop}{I}

\newcommand{\tY}{Y_{(\Qs, n)}}
\newcommand{\tWaff}{\widetilde{W}_{\mathrm{aff}}}
\newcommand{\tn}{\tilde{n}}

\newcommand{\tG}{\widetilde{G}}
\newcommand{\tA}{\widetilde{A}}
\newcommand{\tB}{\widetilde{B}}

\newcommand{\tC}{\widetilde{C}}
\newcommand{\thiw}{\widetilde{\cH}(G, \Iop)}
\newcommand{\thsp}{\widetilde{\cH}(G, K)}
\newcommand{\twiw}{\widetilde{\cW}_\psi(G, \Iop)}
\newcommand{\twsp}{\widetilde{\cW}_\psi(G, K)}

\newcommand{\mun}{\mu_n}
\newcommand{\ek}{\mathbf{e}_K}

\newcommand{\GQn}{G_{(\Qs,n)}}
\newcommand{\GQnv}{G^{\vee}_{(\Qs,n)}}
\renewcommand{\th}{\tilde{h}}

\newcommand{\Cq}{\CC_q}

\newcommand{\barA}{\bar{A}}

\newcommand{\Uqgl}{U_{q}(\widehat{\mathfrak{gl}}_m)}
\newcommand{\Uqsl}{U_{q}(\widehat{\mathfrak{sl}}_m)}
\newcommand{\Uqglfin}{U_{q}({\mathfrak{gl}}_m)}
\newcommand{\Uqslfin}{U_{q}({\mathfrak{sl}}_m)}
\newcommand{\Uqglpadic}{U_{\sqrt{v}}(\widehat{\mathfrak{gl}}_{\tn})}

\newcommand{\UqCslpadic}{U^{\mathfrak{c}}_{\sqrt{v}}(\widehat{\mathfrak{sl}}_{n})}

\newcommand{\RepUqsl}{\Rep \Uqsl}
\newcommand{\ReplUqsl}{\Rep^l \Uqsl}
\newcommand{\RepUqCsl}{\Rep \UqCsl}
\newcommand{\ReplUqCsl}{\Rep^l \UqCsl}

\newcommand{\Uzetaglr}{U_{\zeta}(\mathfrak{gl}_r)}

\newcommand{\qFockA}{\mathfrak{F}_\tau^A}

\newcommand{\SmrA}{\mathcal{S}^A_{q}(m,r)}

\newcommand{\SmrC}{\mathcal{S}^C_{q}(m,r)}

\newcommand{\ulj}{\underline{j}}

\newcommand{\ulbfj}{\underline{\bfj}}
\newcommand{\boxA}{\square^A}

\newcommand{\boxC}{\square^C}

\newcommand{\FqA}{\mathcal{F}_q^A}

\newcommand{\FqC}{\mathcal{F}_q^C}
\newcommand{\Ar}{A^{(r)}}
\newcommand{\Cr}{C^{(r)}}

\newcommand{\HsphA}{\Hsph^A}

\newcommand{\HsphC}{\Hsph^C}

\newcommand{\ReptG}{\operatorname{Rep}\tG}
\newcommand{\ReptGI}{\operatorname{Rep}^{\Iop}\tG}

\newcommand{\UqCsl}{U^{\mathfrak{c}}_q(\widehat{\mathfrak{sl}}_m)}

\newcommand{\qFr}{\operatorname{qFr}}

\newcommand{\loccit}{{\it{loc. cit.}}}
\newcommand{\cf}{{\it{cf.}} }

\renewcommand{\neg}{\operatorname{neg}}

\newcommand{\Cvgp}{\Cvg^{\circ}}

\newcommand{\AO}{A_{\O}}

\newcommand{\FBC}{\mathcal{F}_{BC}}

\newcommand{\RepGLrnI}{\Rep^{\Iop} \GLrn}

\newcommand{\RepSprnI}{\Rep^{\Iop} \Sprn}

\newcommand{\istar}{i^*}
\newcommand{\pq}{\mathfrak{pq}}

\newcommand{\sigmav}{\sigma^{\vee}}

\newcommand{\Wh}{\operatorname{Wh}_{\psi^{-1}}}
\newcommand{\cind}{\operatorname{c-ind}}
\newcommand{\supp}{\operatorname{supp}}
\newcommand{\mcV}{\mathcal{V}}
\newcommand{\mcW}{\mathcal{W}}

\renewcommand{\Im}{\operatorname{Im}}

\AtBeginDocument{\def\subjclassname{\textup{2020} Mathematics Subject Classification}}
\subjclass{primary 22E50; secondary 11F70, 17B37, 20C08.}
\keywords{metaplectic group, $p$-adic group, Whittaker functions, affine Hecke algebra, quantum affine group, $\imath$quantum group, Schur--Weyl duality, quantum Fock space.}

\usepackage{etoolbox}

\makeatletter
\newcommand{\smfTitlePatchError}{%
	\PackageError{smf-title}{Could not patch \string\@maketitle}{}}

\patchcmd{\@maketitle}{\vtop to 55 mm}{\vtop}
{}{\smfTitlePatchError}
\patchcmd{\@maketitle}{\hrule}{}
{}{\smfTitlePatchError}
\patchcmd{\@maketitle}{\vrule height .4pt width .3\textwidth}{}
{}{\smfTitlePatchError}

\patchcmd{\@maketitle}{\large\vfil}
{\normalsize\baselineskip=14pt\relax
	\let\smfbyname\@empty
	\def\smf@authorfont{\footnotesize}}
{}{\smfTitlePatchError}

\patchcmd{\@maketitle}{\andify\authors\authors\par}
{\ifx\authors\@empty\else
	\vskip1.25em\relax
	\def\smfandname{and}%
	\andify\authors\MakeUppercase{\authors}\par
	\fi}
{}{\smfTitlePatchError}
\makeatother

\title{Quantum and $\imath$quantum dualities for metaplectic Gelfand--Graev spaces}
\author{Valentin Buciumas}
\address{Pohang University of Science and Technology, Pohang, Republic of Korea}
\email{valentin.buciumas@gmail.com}

\begin{abstract}
	We study the Iwahori and spherical components of the Gelfand--Graev space associated to Savin's metaplectic $n$-cover of $\operatorname{GL}_r$ and the metaplectic $n$ cover of $\operatorname{Sp}_{2r}$ over a local non-archimedean field. 
	The structure of these spaces as modules over the corresponding Hecke algebras has been described by the work of Gao--Gurevich--Karasiewicz and the author and Patnaik.
	Using affine Schur--Weyl dualities, we endow these spaces with actions of quantum group $U_q(\widehat{\mathfrak{sl}}_{\tilde{n}})$ in the case of $\operatorname{GL}_r$ and of an affine $\imath$quantum group $U_q^{\mathfrak{c}}(\widehat{\mathfrak{sl}}_{\tilde{n}})$ of type AIII in the case of $\operatorname{Sp}_{2r}$; the actions commute with the action of the corresponding Hecke algebra. 
	Under these identifications, $p$-adic intertwining operators can be connected to R-matrices and K-matrices.
	As applications, we identify the endomorphism algebras of the Iwahori Gelfand--Graev space over the Iwahori Hecke algebra in terms of quantum affine Schur algebras of type A or C, and we identify the spherical Gelfand--Graev module with the finite Fock space of Kashiwara--Miwa--Stern or with a new type C analogue. 
	We show that dimensions of Whittaker models for Iwahori-spherical representations of the two metaplectic groups can be identified with dimensions of certain representations of affine ($\imath$)quantum groups. 
	In type A, these dimensions are computable by the work of Frenkel--Mukhin and Nakajima.
	Some of the results in type A are proved by Gao--Gurevich--Karasiewicz, for which we give new proofs.  	  
\end{abstract}

\begin{document}
	
\maketitle
	
\vspace{-2em}
	
\setcounter{tocdepth}{2}
\begin{small}
	\renewcommand{\contentsname}{Table of contents}
	\tableofcontents
\end{small}
	
\section{Introduction}

Let $G$ be a split connected reductive group over a local non-archimedean field $\K$. 
Let $\tG$ be an $n$-fold cover of $G$ and denote by $\mcW$ its Gelfand--Graev representation. 
Motivated by the theory of automorphic forms on metaplectic groups, one is led to local problems involving the study of Hecke algebras and spaces of Whittaker functions associated to $\tG$. 

Denote the Iwahori and spherical Hecke  algebras of $\tG$ by $\thiw$ and $\thsp$, respectively.
They will act on $\twiw$ and $\twsp$, the spaces of Iwahori and spherical fixed vectors in $\cW$, respectively. 
The algebra $\thiw$ has been first studied by Savin~\cite{savin} (see also~\cites{savin:crelle, mcnamara:principal:series}) who came up with the notion of local Shimura correspondence, to denote the isomorphism between the metaplectic Iwahori Hecke algebra associated to $\tG$ and an Iwahori Hecke algebra associated to \emph{reductive} group $\GQn$, while McNamara~\cite{mcnamara:principal:series} wrote down a Satake isomorphism relating $\thsp$ to the representation theory of $\GQnv$. 
The group $\GQn$ is a reductive group whose root datum can be constructed by a simple algebraic method from the root datum of $G$ and the data needed to construct the metaplectic cover $\tG$.  
Savin's notion of local Shimura correspondence is related to the original Shimura correspondence~\cite{shimura73} relating modular forms of half-integral weight (which live on the metaplectic double cover $\widetilde{\operatorname{SL}}_2$) to modular forms of even integral weight (which live on linear group $\operatorname{PGL}_2 \cong \operatorname{SO}_3$), with representation theoretic reformulations by Gelbart--Piatetski-Shapiro, Flicker, and Waldspurger~\cites{gelbart:piatetski-shapiro80,flicker80,waldspurger80}. 

The Whittaker spaces $\twiw$ and $\twsp$ have a more intricate structure than the Hecke algebras in the metaplectic setting (\cf very early observation by Hecke that eigenvalues of Hecke operators are too coarse in the metaplectic setting compared to the linear setting, compare with~\cite[p. 2700]{campbell:dhillon:raskin}). 
This is related to the failure of uniqueness of Whittaker models in the metaplectic setting. 
The structure of $\twiw$ and $\twsp$ as modules over the corresponding Hecke algebra has only recently been elucidated. 
In~\cite{ggk1}, the structure of $\twiw$ is understood in terms of certain ``generalized'' antispherical modules by using pro-$p$ Iwahori level techniques. 
They understand the structure of $\twiw$, which they connect to the work of Sahi--Stokman--Venkateswaran~\cite{ssv1} (and implicitly~\cite{patnaik:puskas:iwahori}) involving certain complicated Demazure--Lusztig operators constructed using the Chinta--Gunnells action. 
In~\cite{buciumas:patnaik}, we reprove the main result in~\cite{ggk1} (in slightly less generality, but by a different method) which allows us to construct a Kazhdan--Lusztig basis of $\twiw$ and use these results to give explicit formulas for the action of $\thsp$ on $\twsp$ to show 
\be\label{eq:intro:bp:equiv}
\twsp \cong \C_q[\Rep U_{\zeta} (\mathfrak{g}^\vee)] \otimes_{\C[q,q^{-1}]} \C
\ee
as modules over the algebras $\thsp \cong \C [\Rep \GQnv]$. 
The right-hand side in~\eqref{eq:intro:bp:equiv} is the (enriched) Grothendieck ring of the category of finite dimensional representations of Lusztig's quantum group at a primitive $2m$-th root of unity $\zeta$. 
The tensor product $\otimes_{\C[q,q^{-1}]} \C$ means we specialize $q$ to $\sqrt{v}$, where $v^{-1}$ is the cardinality of the residue field of $\K$. 
This gives a proof, in the function theoretic setting, of a conjecture of Gaitsgory--Lurie~\cite{gaitsgory} (see~\cite[\S12]{lysenko:gafa} for a reformulation and~\cite{campbell:dhillon:raskin} for a proof of a geometric version of this result). 

The purpose of this paper is to study the spaces $\twiw$ and $\twsp$ as modules over a \emph{dual} quantum (affine) group (or a quantum affine symmetric pair, also known as an $\imath$quantum group).
Here we use the word dual in the sense of Schur--Weyl. 
These quantum affine groups and their generalizations are different from the (finite) quantum groups at a root of unity mentioned above, but they interact in an interesting way (see Figure~\ref{fig:diagram:enlightning:A}). 
Because of the nature of how Schur--Weyl dualities work, we have to work case by case. 
We study two instances of metaplectic groups: first we look at $\GLrn$, Savin's $n$-fold cover of $\GL_r$ and explain how to endow the modules $\twiw$ and $\twsp$ with the action of a quantum affine group $\Uqgl$, dual to the action of the Hecke algebras $\thiw$ and $\thsp$, respectively. 
We use this action to derive several applications including an isomorphism between the endomorphism algebra $\End_{\thiw} \twiw$ and the quantum affine Schur algebra,
understanding the structure of $\twsp$ in terms of the finite Fock space of Kashiwara--Miwa--Stern and 
deriving a formula for dimensions of Whittaker models for Iwahori-spherical representations of $\GLrn$ in terms of dimensions of representations of $\Uqsl$.
The latter can be computed via an algorithm of Frenkel--Mukhin--Nakajima.
Secondly, we look at $\Sprn$, the $n$ cover of $\Sp_{2r}$ for $n$ odd, and explain how to endow the corresponding modules $\twiw$ and $\twsp$ with the action of a quantum affine symmetric pair (or $\imath$quantum group) $\UqCsl \subset \Uqsl$, and deduce analogous statements as in the general linear case. 

This paper builds on two lines of work.
Brubaker--Buciumas--Bump~\cite{bbb} and Gao--Gurevich--Karasiewicz~\cite{ggk2} introduced dualities of type A between $\GLrn$ and quantum affine groups, and
Gao--Gurevich--Karasiewicz~\cite{ggk1} and Buciumas--Patnaik~\cite{buciumas:patnaik}
determined the structure of $\twiw$ and $\twsp$ as modules over the corresponding Hecke algebras.
In type A we reprove several results of~\cites{bbb,ggk2} in a slightly different way, and we add new results at the spherical level.
The type C results are new. 
Let us now describe the results in more detail.

\subsection{General linear dualities}
The idea of Schur--Weyl duality arises naturally when comparing the representation theories of the symmetric group and the general linear group (or its Lie algebra).
A generalization of this relates the (extended) affine Hecke algebra (of type A) $\HaffA$ of rank $r$ to the quantum affine group $\Uqgl$ or its subalgebra $\Uqsl$.
The structure of the quantum group allows one to define R-matrices on tensor products of representations.
A way to state quantum affine Schur--Weyl duality is as follows: let $\Vmz$ be the natural $\Uqsl$ module (see \S\ref{subsub:Vmz:even} for definitions).
There is a double commuting action
\be \label{eq:intro:double:commuting:A}
\Uqsl \,\,\,\, \rotatebox[origin=c]{-90}{$\circlearrowright$} \,\,\,\, \Vmzr \,\,\,\,
\rotatebox[origin=c]{90}{$\circlearrowleft$} \,\,\,\, \HaffA,
\ee
where $\Uqsl$ acts on $\Vmzr$ via the coproduct and $\HaffA$, the type A affine Hecke algebra, has a \emph{right} action on $\Vmzr$ given in terms of certain affine $R$-matrices.
This double action satisfies a double centralizer property (see Proposition~\ref{prop:double:comm:A}) and one may use it to write a functor:
\be
\FSWA : \Rep \HaffA \to \Rep \Uqsl, \quad M \mapsto \Vmzr \otimes_{\HaffA} M,
\ee
where $\Rep \HaffA$ is the category of \emph{left}, finite dimensional modules of $\HaffA$ and $\Rep \Uqsl$ is the category of finite dimensional, type $1$ modules of $\Uqsl$ (see \S\ref{sec:quantum} for definitions).
The functor $\FSWA$, first defined by Chari--Pressley~\cite{chari:pressley:duality} (see also~\cite{deng:du:fu}) has several nice properties: it is exact, it maps induction of modules on the Hecke algebra side to tensor product of representations on the quantum side and it is an equivalence into a subcategory $\Rep^r \Uqsl$ of $\Rep \Uqsl$ if $m >r$. 
 
The connection to $p$-adic groups comes as follows: one may decompose the category of smooth complex representations of $\GL_r$ into Bernstein blocks; the principal block is the Iwahori block.
The Iwahori block is equivalent to $\Rep \HaffA$~\cite{borel:iwahori}, after specializing the quantum parameter of $\HaffA$ to a (half integral) power of the cardinality of the residue field.
This result may be generalized to other blocks in the Bernstein decomposition, as well as to (some) metaplectic covers of $\GL_r$, especially to Savin type covers~\cite{savin:crelle}. 
Using this result and the functor $\FSWA$ defined above one may study smooth representations of a $p$-adic group (which are usually infinite dimensional) by linking them to finite dimensional representations of $\Uqsl$; in this picture parabolic induction gets replaced by the more pleasant tensor product.
Several recent papers have used this type of equivalences to prove interesting result on the $p$-adic side via connections to the quantum side~\cites{gurevich:sw, lapid:minguez:aim, miemietz:stroppel}.

Throughout the rest of the introduction set $m = \tn = n / \gcd(n,2)$ and specialize $q \to \sqrt{v}$. 

\tpoint{Iwahori level duality}
\label{subsub:intro:iwahori:A}
Let $\K$ be a local non-Archimedean field with ring of integers $\O$, maximal ideal $\varpi \O$ for a fixed uniformizer $\varpi$ and residue field $\kappa$ of cardinality $v^{-1}$. 
Fix a positive integer $n$ and assume that $v^{-1} \equiv 1 \pmod{2n}$; fix an embedding $\iota: \mu_n \to \C^*$.
We denote by $\GLrn$ Savin's $n$-cover of $\GL_r$ (see~\S\ref{subsub:twisted:root:datum:A}). 
Denote by $U$ the positive unipotent of $\GL_r$ and by $K$ and $\Iop$ the maximal compact and \emph{negative} Iwahori subgroup of $\GL_r$, respectively.  
The properties of Savin's cover allow us to define splittings of these subgroups, so we may talk about subgroups $U \subset \GLrn$ and $\Iop \subset K \subset \GLrn$.
Fix an additive character $\psi:\K \to \C^*$ of conductor $\varpi\O$ and use it to define a character of $\psi:U \to \C^*$ as in~\S\ref{subsub:p-adic:char:psi}.
We show in Proposition~\ref{prop:iso:module:p:comb:q}:

\begin{introtheorem}\label{thm:intro:iwahori:A}
There is an isomorphism $\twiw \cong \Vmzr$ of $\thiw \cong \HaffA$ modules. 
\end{introtheorem} 
Theorem~\ref{thm:intro:iwahori:A} and~\eqref{eq:intro:double:commuting:A} induce an action of $\Uqgl$ on $\twiw$. 
An immediate corollary is 
\begin{introcorollary}
	The endomorphism algebra $\End_{\thiw} \twiw$ is isomorphic to the quantum affine Schur algebra $\SmrA$.
\end{introcorollary}
The quantum affine Schur algebra is a well-studied object on the quantum representation theory side~\cite{green:affine:qschur}.
One understands both standard and canonical bases of this algebra, as well as algorithms for multiplication of basis elements and stabilization properties (see~\S\ref{subsub:qasa:A}).
These bases appear naturally on the quantum side, so it would be interesting to see if they have a $p$-adic interpretation. 

We then show that under the isomorphism in Theorem~\ref{thm:intro:iwahori:A}, the action of certain ``intertwiners'' in $\thiw$ on $\twiw$ matches the action of certain affine $R$-matrices on $\Vmzr$ (see Corollary~\ref{cor:Si:intertwiner:Rmatrix}). 
This can be thought of as a ``universal version'' of the original result in~\cite[Theorem 1.1]{bbb} identifying intertwiners on spaces of Whittaker coinvariants of the unramified principal series with quantum affine R-matrices acting on evaluation representations of $\Uqgl$. 

The results in this paragraph are first proved in~\cite{ggk2}. 
We give slightly different proofs here, which we need for the spherical statements and type C statements we will discuss below. 

To show the isomorphism in Theorem~\ref{thm:intro:iwahori:A} we need to understand the action of $\thiw$ on $\twiw$. 
A description of this action appears in~\cite{ggk1} (see also~\cite{buciumas:patnaik}) and it involves certain Gauss sums, which are natural from the $p$-adic side, but do not appear on the quantum side. 
To match the actions, we rescale the $p$-adic basis of $\twiw$ into a ``quantum basis'' on which the Gauss sums appearing in the action of $\thiw$ disappear. 
This allows us to match the actions on the nose.
The change of basis between the quantum and $p$-adic sides is explicit, see~Lemma~\ref{lem:qvsp:basis} and as such one may understand the action of $\Uqsl$ on the $p$-adic basis of $\twiw$.
We employ this technique for essentially all the isomorphisms we prove in this paper. 

\tpoint{Spherical level dualities}
\label{subsub:intro:spherical:dualities:A}
Let $\FqA$ denote the \emph{finite, level $0$} Fock space as appearing in~\cites{kashiwara:miwa:stern,leclerc:thibon}. 
It is the $r$-th quantum exterior power of $\Vmz$; it can be realized as a quotient of $\Vmzr$ by certain relations which can be described in terms of affine R-matrices and it admits commuting actions of $\Uqgl$ on the left and $\HsphA \cong \C[x_1^{\pm 1}, \cdots , x_r^{\pm 1}]^{S_r}$ on the right.   
The intertwiner to R-matrix connection in the previous paragraph allows us to show,

\begin{introtheorem}\label{thm:intro:spherical:A}
There is an isomorphism $\twsp \cong \FqA$ of $\thsp \cong \HsphA$ modules. 
\end{introtheorem} 
This induces an action of $\Uqgl$ on $\twsp$. 
The space $\FqA$ can be endowed with a Kazhdan--Lusztig type basis~\cite{leclerc:thibon}. 
Moreover, one can show that 
$\FqA \cong \C[\Rep U_\zeta (\mathfrak{gl}_r)]$ in such a way that the standard basis and the Kazhdan--Lusztig basis of $\FqA$ correspond to (co-)standard objects and irreducible objects in $\C[\Rep U_\zeta (\mathfrak{gl}_r)]$ by using the work of~\cite{leclerc:thibon} and~\cite{varagnolo:vasserot}. 
This allows us to prove~\eqref{eq:intro:bp:equiv} for $\GLrn$ without the technical arguments on Kazhdan--Lusztig theory developed in~\cite[\S3,\S4]{buciumas:patnaik} (but using the technical arguments in~\cites{leclerc:thibon} instead). 

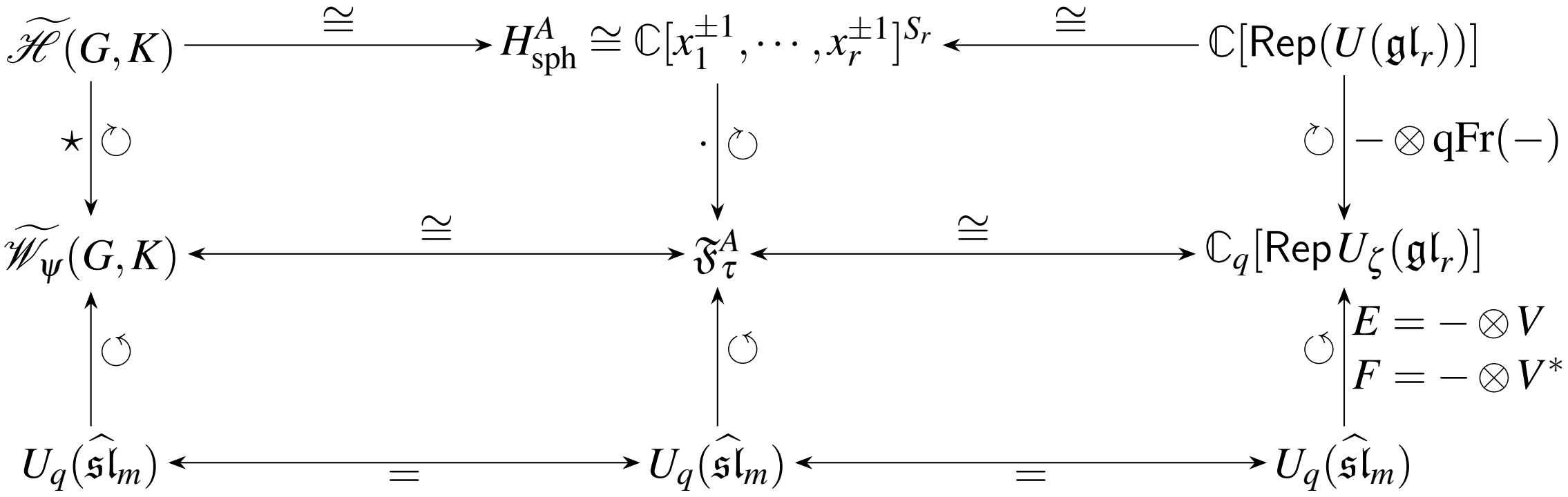
\begin{figure}  
\hspace{2em}
\begin{tikzpicture}
	[every node/.style={inner sep=2pt},
	>=Stealth]
	
	\begin{scope}
		\node (A) at (0,0) {$\thsp$};
		\node (B) at (6,0) {$\HsphA \cong \C[x_1^{\pm1}, \cdots, x_r^{\pm 1}]^{S_r}$};
		\node (C) at (12,0) {$\C[\Rep (U(\mathfrak{gl}_r))]$};
		\node (D) at (0,-2) {$\twsp$};
		\node (E) at (6,-2) {$\qFockA$};
		\node (F) at (12,-2) {$\C_q[\Rep \Uzetaglr ]$};
		\node (G) at (0,-4) {$\Uqsl$};
		\node (H) at (6,-4) {$\Uqsl$};
		\node (I) at (12,-4) {$\Uqsl$};
		
		\draw[->] (A) -- node[above,  xshift=0pt] {$\cong$}  
		node[below,  xshift=0pt] {} (B);
		\draw[->] (C) -- node[above,  xshift=0pt] {$\cong$} 
		node[below,  xshift=0pt] {} (B);
		
		\draw[->] (A) -- node[left,yshift=2pt] {$\star$} node[right, yshift=2pt] {$\circlearrowright$}	(D);
		\draw[->] (B) -- node[left,yshift=2pt] {$\cdot$} node[right, yshift=2pt] {$\circlearrowright$} (E);
		\draw[->] (C) -- node[left,yshift=2pt] {$\circlearrowright$} node[right, yshift=2pt] {$ - \otimes \qFr( -)$} (F);
		
		
		\draw[<->] (D) -- node[above,  xshift=0pt] {$\cong$} (E);
		\draw[<->] (F) -- node[above,  xshift=0pt] {$\cong$} (E);
		
		
		\draw[->] (G) -- node[left,yshift=2pt] {} node[right, yshift=2pt] {$\circlearrowleft$}	(D);
		\draw[->] (H) -- node[left,yshift=2pt] {} node[right, yshift=2pt] {$\circlearrowleft$} (E);
		\draw[->] (I) -- node[left, yshift=2pt] {$\circlearrowleft$} node[right, yshift=2pt, align=left] {$E = -\otimes V$ \\ $F = -\otimes V^*$} (F);

		\draw[<->] (G) -- node[below,  xshift=0pt] {$=$} (H);
		\draw[<->] (I) -- node[below,  xshift=0pt] {$=$} (H);
		
	\end{scope}
\end{tikzpicture}
\caption{Hecke algebra and quantum group actions on the spherical Gelfand--Graev space and their dual interpretation}
\label{fig:diagram:enlightning:A}
\end{figure}

Figure~\ref{fig:diagram:enlightning:A} explains the connection between the different $p$-adic quantum objects.
The isomorphisms on the top row are Satake transform and taking characters. 
The actions from top to middle are $p$-adic convolution, an algebraic action from~\cite{kashiwara:miwa:stern} and tensoring with quantum Frobenius 
\cite{lusztig:book}. 
In the middle row, the first isomorphism is a $U^-$ averaging map (similar in spirit to Satake transform), while the second isomorphism is algebraic.

The action of $\Uqsl$ on the Whittaker space comes from Proposition~\ref{prop:iso:sph:module:p:comb:q}, the action in the middle from~\cite{kashiwara:miwa:stern} . 
The action of $\Uqsl$ on the right is a shadow of certain categorical actions of Chuang--Rouquier type~\cite{chuang:rouquier}, see~\cite[\S6]{riche:williamson:asterique}. 
Let $V$ be the defining representation of $\Uzetaglr$. 
By considering endofunctors $E = -\otimes V$ and $F = -\otimes V^*$ on $\Rep \Uzetaglr$ and decomposing them into generalized eigenspaces with respect to the action of the Casimir, we obtain subfunctor $E_i, F_i$ which endow $\C[\Rep \Uzetaglr]$ with an action of $U(\widehat{\mathfrak{sl}}_m)$ (the functors $E_i, F_i$ correspond to generators $E_i, F_i$ of $U(\mathfrak{sl}_m)$). 
By taking into account the grading on $\Rep \Uzetaglr$, one is \emph{expected} to get the quantized action on the bottom right of the diagram, i.e. the bottom right square is expected to commute. 
The commutativity of the top squares form the main result of~\cite{buciumas:patnaik} applied to $\GLrn$ and the left bottom square is studied in this paper.

The connection to the natural (from the quantum point of view) action of $\Rep U(\mathfrak{gl}_r)$ on $\Rep \Uzetaglr$ works only for Savin's cover of $\GL_r$. 
For other covers (like the Kazhdan--Patterson covers), one expects to replace $U(\mathfrak{gl}_r)$ by the metaplectic dual group $\GQnv$ in Figure~\ref{fig:diagram:enlightning:A}; the corresponding action is less studied from the quantum representation theory side. 

\tpoint{Finite dimensional dualities}
\label{subsub:intro:fd:dualities:A}
Let us explain some applications of this work to smooth representations of $\GLrn$. 
Let $\RepGLrnI$ be the category of smooth admissible complex anti-genuine representation of $\GLrn$ that are generated by their $\Iop$ fixed vectors. 
The functor 
\be 
\RepGLrnI \to \Rep \thiw,  \quad 
\pi \mapsto \pi^{\Iop},
\ee
gives an equivalence of categories into the category of finite dimensional $\thiw$ modules. 
For $\pi \in \RepGLrnI$, define its space of Whittaker coinvariants $\pi_{U,\psi^{-1}} := \pi / \langle u v-\psi^{-1}(u) v \mid u \in U, v \in \pi \rangle$. 
We show (see Theorem~\ref{thm:functor:equivalence:A} and also~\cite[Corollary 4.4]{ggk2}):
\begin{introtheorem}\label{thm:intro:dim:A}
	Let $\pi \in \RepGLrnI$.
	We have the following equality of dimensions:
	\be
	\dim(\pi_{U,\psi^{-1}}) = \dim (\FSWA (\pi^{\Iop})).
	\ee
\end{introtheorem}
We give two proofs of this theorem in~\S\ref{subsub:whit:coinv:thm:proof1} and \S\ref{subsub:alternative:proof:dim:A}. 
The first is essentially the proof in~\cite{ggk2}, where we use Proposition~\ref{prop:functor:equiv:padic} to relate $\pi_{U,\psi^{-1}}$ to $\twiw \otimes_{\thiw} \sigma^{\Iop}$ and then use Theorem~\ref{thm:intro:iwahori:A}. 
The second is an unpublished proof of the author from 2021, where we use a version of~\cite[Theorem 1.1]{bbb} relating intertwiners on Whittaker coinvariants of unramified principal series and affine R-matrices on evaluation modules (see~Proposition~\ref{prop:bbb:A} for the precise statement)  
as well as a stronger fact about the category $\RepGLrnI$, namely that each irreducible in $\RepGLrnI$ can be realized as $\Im \overline{A}_w$ for some (normalized) intertwiner $\overline{A}_w$ between unramified principal series.
The first proof has the advantage that it is more conceptual and can be generalized to $\Sprn$, which we do.
The second proof can be useful if one is interested in doing precise computations. 

Theorem~\ref{thm:intro:dim:A} allows one to compute dimensions of Whittaker models (\cites{gao:annalen,ggk1,gao:pacific}) for \emph{all} $\pi \in \RepGLrnI$ by using algorithms of Frenkel--Mukhin~\cite{frenkel:mukhin} and Nakajima~\cite{nakajima,nakajima:annals} (meant to compute $q$-characters of $\Uqsl$ representations). 
Moreover, one immediately gets the following corollary using the fact that $\FSWA$ is an equivalence of categories  if $m>r$ (\cite{chari:pressley:duality}). 
\begin{introcorollary}\label{cor:intro:dim:Whit:A}
	If $m = n / \gcd (n,2) > r$, we have $\dim \pi_{U,\psi^{-1}} >0$ for any irreducible $\pi \in \RepGLrnI$, i.e. any such $\pi$ is generic.  
\end{introcorollary}

\subsection{Symplectic dualities}	
Quantum symmetric pairs, nowadays also known as $\imath$quantum groups ($\imath$ stands for involution) were introduced by Letzter~\cite{letzter:ja} and for Kac--Moody algebras by Kolb~\cite{kolb:aim}.
It has become apparent, especially after the work of Bao--Wang~\cites{bao:wang:asterique,bao:wang:inventiones}, Ehrig--Stroppel~\cite{ehrig:stroppel}, Balagovi\'c--Kolb~\cite{balagovic:kolb:crelle} that $\imath$quantum groups are \emph{natural} objects generalizing quantum groups with respect to many basic properties (universal R/K matrix, canonical basis, Schur--Weyl dualities etc.). 
Similar to how quantum groups produce R-matrices which solve the Yang--Baxter equation, $\imath$quantum groups produce $K$-matrices which (together with R-matrices) solve the reflection equation (see~\eqref{eq:reflectioneq:K:fd}). 
Let $\UqCsl \subset \Uqsl$ be the quantum affine symmetric pair of type AIII, with parameters specialized as in~\S\ref{subsub:iquantum:group:typeC}. 
Then~\cite{flllww:duality} generalize~\eqref{eq:intro:double:commuting:A} to give a double commuting action on the same space by $\UqCsl$ and $\HaffC$, the affine Hecke algebra of type C. 
The action of $\HaffC$ is now given in terms of R-matrices associated to $\Uqsl$ and the $K$ matrix associated to $\UqCsl$. 
This double commuting action is consistent with~\eqref{eq:intro:double:commuting:A} with respect to the inclusions $\UqCsl \subset \Uqsl$ and $\HaffA \subset \HaffC$: 
\be \label{eq:intro:double:commuting:C}
\begin{tikzcd}[column sep = 0.5em, row sep = 0em]
	\UqCsl \quad \rotatebox[origin=c]{-90}{$\circlearrowright$}
	& \Vmzr 
	& \rotatebox[origin=c]{90}{$\circlearrowleft$} \quad \HaffC \\
	\hspace{-1.5em}\cap & \rotatebox[origin=c]{90}{=} & \hspace{1.5em} \cup \\
	\Uqsl \quad \rotatebox[origin=c]{-90}{$\circlearrowright$}
	& \Vmzr 
	& \rotatebox[origin=c]{90}{$\circlearrowleft$} \quad \HaffA
\end{tikzcd}
\ee

\tpoint{Iwahori level dualities}
Fix an odd integer $n\geq 1$ and set $n=m$ and use the same notation as in~\S\ref{subsub:intro:iwahori:A}. 
Let $\Sprn$ be the canonical metaplectic cover of $\Sp_{2r}$ of degree $n$. 
We show: 
\begin{introtheoremC}\label{thm:intro:iwahori:C}
	There is an isomorphism $\twiw \cong V_n(z)^{\otimes r}$ of $\thiw \cong \HaffC$ modules. 
\end{introtheoremC} 
As before, this isomorphism and~\eqref{eq:intro:double:commuting:C} induce an action of $\UqCsl$ on $\twiw$ and we have
\begin{introcorollaryC}
	The endomorphism algebra $\End_{\thiw} \twiw$ is isomorphic to the quantum affine Schur algebra $\mathcal{S}_q^{C}(n,r)$ of type C.
\end{introcorollaryC}
The algebra $\SmrC$ has been introduced only recently in~\cites{flllw:memoirs1,flllw:memoirs2,flllww:duality}, with many of the properties of $\SmrA$ being generalized to this setting which implies several structural properties of the endomorphism space $\End_{\thiw} \twiw$. 

\tpoint{Spherical level dualities}
We define a quantum Fock space in type C, denoted $\FqC$, which is a $\UqCsl$ module. 
It can be realized as a quotient of $\Vmzr$, and the space we quotient by can be described in terms of action of R-matrices and a K-matrix. 
It also admits commuting actions of $\UqCsl$ on the left and $\HsphC \cong \C[x_1^{\pm 1}, \cdots , x_r^{\pm 1}]^{\WC}$ on the right, where $\WC$ is the finite Weyl group of type C.
We show

\begin{introtheoremC}
	There is an isomorphism $\twsp \cong \FqC$ of $\thsp \cong \HsphC$ modules. 
\end{introtheoremC} 
Combining with~\eqref{eq:intro:bp:equiv}, we get isomorphisms $\twsp \cong \FqC \cong \C_q[\Rep U_\zeta (\mathfrak{so}_{2r+1})]$ as dual representations of $\HsphC$ and $\UqCsl$ similar to Figure~\ref{fig:diagram:enlightning:A}.
Let $V$ be the defining representation of $U_\zeta (\mathfrak{so}_{2r+1})$ and note that $V \cong V^*$.
The action of $\UqCsl$ on $\C_q[\Rep U_\zeta (\mathfrak{so}_{2r+1})]$ is expected to come from taking the endofunctor $-\otimes V$ on $\C_q[\Rep U_\zeta (\mathfrak{so}_{2r+1})]$ and decomposing it to produce one set of generators which can be matched to the generators $b_i$ in \eqref{eq:UqCsl:defining}. 
I learnt about this action at $q=1$ from unpublished computations of Hankyung Ko.

\tpoint{Finite dimensional dualities}
We may generalize the Chari--Pressley functor to type C:
\be
\FSWC : \Rep \HaffC \to \Rep \UqCsl, \quad M \mapsto \Vmzr \otimes_{\HaffC} M.
\ee
Using similar techniques as in the (first) proof of Theorem~\ref{thm:intro:dim:A}, we show for $\pi \in \RepSprnI$:
\begin{introtheoremC}\label{thm:intro:dim:C}
	We have the following equality of dimensions:
	\be
	\dim(\pi_{U,\psi^{-1}}) = \dim (\FSWC (\pi^{\Iop})).
	\ee
\end{introtheoremC}
This is less effective than Theorem~\ref{thm:intro:dim:A} as no analogue of the Frenkel--Mukhin--Nakajima algorithm is known for $\UqCsl$.
In fact, we do not even know when $\FSWC$ is an equivalence of categories, so we cannot conclude a version of Corollary~\ref{cor:intro:dim:Whit:A} for $\Sprn$. 
There is ongoing work into the structure of affine $\imath$quantum groups~\cite{chen:guay:ma, appel:przezdziecki,li:przezdziecki} which might elucidate these questions.

We also generalize~\cite[Theorem 1.1]{bbb} to the symplectic case as follows: 
in Proposition~\ref{prop:bbb:C} we construct vector space isomorphisms 
between the Whittaker coinvariants of the unramified principal series and a certain $\UqCsl$ module under which the normalized $p$-adic intertwiners $\overline{A}_{s_i}$ correspond to affine R-matrix $\Rv$ and a $K$ matrix acting locally on the tensor product.

\subsection*{Organization of the paper}
Sections~\ref{sec:algebraic} and~\ref{sec:p-adic} set up the algebraic and $p$-adic framework, following~\cites{ggk1,buciumas:patnaik}; in \S\ref{sec:quantum} we introduce quantum groups, $\imath$quantum groups and their properties; in \S\ref{sec:dualitiesA} and \S\ref{sec:dualitiesBC} we prove our main results connecting the $p$-adic and quantum objects.

Sections~\ref{sec:dualitiesA} treats $\GLrn$ for all $n$ and~\S\ref{sec:dualitiesBC} treats $\Sprn$ for odd $n$.
After fixing the $\mfpq$ specialization in \S\ref{subsub:pq:specialization:A},
in \S\ref{sub:Iwahori:dualities} we study the Iwahori Gelfand--Graev module $\twiw$ and prove the results discussed in~\S\ref{subsub:intro:iwahori:A}.
In \S\ref{sub:spherical:dualities:A} we describe the structure of the spherical Gelfand--Graev module $\twsp$ and prove the results mentioned in~\S\ref{subsub:intro:spherical:dualities:A}.
Finally, in~\ref{sub:fd:dualities:A} we look at tamely ramified representations of $\GLrn$ including the universal principal series and prove the results introduced in~\S\ref{subsub:intro:fd:dualities:A}. 
Section~\ref{sec:dualitiesBC} has the same structure and relation to the introduction. 

\addtocontents{toc}{\protect\setcounter{tocdepth}{1}}
\subsection*{Acknowledgements}
I would like to thank many people for discussions and encouragement regarding the work in this paper, including: 
Ben Brubaker, Daniel Bump, Fan Gao, Maxim Gurevich, Nadya Gurevich, Ed Karasiewicz, Myungho Kim, Hankyung Ko, Jae-Hoon Kwon, Chun-Ju Lai, Manish Patnaik, Yiannis Sakellaridis, Weiqiang Wang, Yongchang Zhu and Jiandi Zou.

I would like to thank the organizers of the Relative Langlands Programme at the National University of Singapore, and the conference Langlands Program for Covering Groups at  Xiamen University for inviting me to speak about this work and the participants in these conferences for many insightful discussions and feedback. 

This work was partially supported by the National Research Foundation of Korea (NRF) grants 2021R1A6A1A10042944 and RS-2026-25479778.

\addtocontents{toc}{\protect\setcounter{tocdepth}{2}}
\section{Algebraic preliminaries}
\label{sec:algebraic}
\subsection{Root systems and root data}

\tpoint{Cartan datum}
\label{subsub:Cartan:datum}
Let $(I, \cdot)$ be a Cartan datum with associated Cartan matrix $\As = (a_{ij})_{i, j \in I},$ where $a_{ij} = 2 \frac{i \cdot j}{i \cdot i}$.  
We assume throughout the paper $(I, \cdot)$ is of \emph{finite type}, i.e. the Cartan matrix $\As$ is invertible and its symmetrization is positive definite.

Let $W$ be the Weyl group associated to $(I, \cdot)$.
It has generators $s_i, i\in I$ which satisfy $s_i^2=1$ and the corresponding braid relations determined by the Cartan datum. 
The Weyl group has the structure of a Coxeter group which will be useful: we denote by $\leq$ the Bruhat order and by $\ell: W \to \N$ the length of an element in $W$.
See~\cite[Chapter IV]{bourbaki:456} for precise definitions and statements. 

\tpoint{Root datum}\label{subsub:rootdatum}
A \emph{root datum} of type $(I, \cdot)$ is a quadruple $\mcD = (Y, \{\av_i\}_{i\in I}, X, \{ a_i \}_{i\in I})$ such that $Y, X$ are free abelian groups of finite rank with a perfect pairing $\la \cdot, \cdot\ra : Y \times X \to \Z$ and with $\av_i \in Y, a_i \in X$ satisfying $\la \av_i, a_j \ra =a_{ij}$ for $i, j \in I$.

There are actions of the Weyl group $W$ on $Y$ and $X$ given by:
\be \label{eq:WactionY}
s_{i} (y) = y-\la y, a_i \ra \av_i, \quad s_{i} (x) = x-\la \av_i, x \ra a_i,
\ee 
as well as corresponding right action given by $y \cdot w := w^{-1}(y)$ on $Y$ and similarly on $X$. 
We refer to the set $\Piv:=\{ \av_i \}_{i \in I}$ as the set of \emph{simple coroots} (associated to $\mcD$) and to the set $W \Piv=: \Phiv$ as the set of \emph{coroots} (and similarly for simple roots and roots).
Define the \emph{coroot lattice} $\Qv$ and the root lattice $Q$ as the $\Z$ span of the simple coroots and roots, resp. 
Let $ 2\rhov := \sum_{\av \in \Phiv_{+}} \av$ and $2\rho := \sum_{a \in \Phi_{+}} a$.

Define the dominance order $\leq$ on $Y$ as $y' \leq y$ if $y -y' \in \Qv_{+}:= \{\sum_i c_i \av_i, c_i \in \N\}$. 
Define:
\be
Y^+ := \{ y \in Y \mid \langle y, a_i \rangle \geq 0 \mbox{ for all } i\in I \}, \quad 
Y^{++} := \{ y \in Y \mid \langle y, a_i \rangle > 0 \mbox{ for all } i\in I \}.
\ee

Define the (extended) \emph{affine Weyl group} associated to $\mcD$ to be  $\Waff:= W \ltimes Y$. 
We may write elements $h \in \Waff$ as $h=w y$ where $w\in W, y \in Y$.
There is an action of $\Waff$ on $Y$ where $w\in W$ acts as in~\eqref{eq:WactionY} and $\lv \in Y$ acts by translation. 
We may also define the corresponding right action. 

\tpoint{A root datum in type A}\label{subsub:rootdatumA}
Fix $\{ e_i \}_{1 \leq i \leq r}$ a basis of $\Z^r$ and $\{ \ev_i \}_{1 \leq i \leq r}$ a dual basis. 

Define the root datum $\mcDA$ as follows. 
Let $Y := \Z^r$ and $\av_i = e_i-e_{i+1} \in \Z^r$. 
Let $X = (\Z^r)^*$ and $a_i = \ev_i-\ev_{i+1} \in (\Z^r)^*$ and choose the natural pairing $\langle \cdot,\cdot\rangle : Y \times X \to \Z$.
Then $\mcDA$ is a root datum of Cartan type $A_{r-1}$. 
We call $\mcDA$ the $\GL_r$ root datum (for reasons we will explain in~\S\ref{subsub:groups:root:data}). 

The associated Weyl group $W \simeq S_r$ is generated by simple reflections $s_i, 1 \leq i \leq r-1$ which act on $Y$ by permuting the $i$-th and $i+1$-th component in $\Z^r$.
The simple reflections $s_i$ satisfy
\be \label{eq:braidtypeA} 
s_i s_{i+1} s_i = s_{i+1} s_i s_{i+1} \mbox{ for } 1 \leq i \leq r-2,
\ee
as well as $s_i s_j = s_j s_i$ for $|i-j|>1$. 
These are known as the braid relations. 
The affine Weyl group is $\Waff \cong S_r\ltimes \Z^r$.

\tpoint{A root datum in type C}\label{subsub:rootdatumC}	

Define the root datum $\mcDC$ as follows: let $Y = \Z^r, X = (\Z^r)^* $, $\av_i = e_i-e_{i+1}, a_i = \ev_i-\ev_{i+1}$ for $1\leq i \leq r-1$, $\av_r = e_r$, $a_r = 2\ev_r$. 
We have a natural pairing $\langle \cdot,\cdot\rangle:Y \times X \to \Z$.
Then $\mcDC$ is a root datum of Cartan type $C_r$. 
We call it the $\Sp_{2r}$ root datum. 

The corresponding Weyl group $W$ is generated by simple reflections $s_i$ for $1 \leq i \leq r-1$ and $s_r$; the $s_i$ act on $Y$ by permuting the $i$-th and $i+1$-th component in $\Z^r$ and $s_r$ acts by negating the last entry of a vector in $\Z^r$.
Note that there is an embedding of $W_{\mcDA} \hookrightarrow W_{\mcDC}$, $s_i \mapsto s_i$ for $1 \leq i \leq r-1$.
The last reflection satisfies the following braid relation: 
\be  \label{eq:braidtypeC}
s_{r-1}s_rs_{r-1}s_r= s_rs_{r-1}s_rs_{r-1}
\ee   
and $s_r$ commutes with $s_j$ for $j \leq r-2$. 
The affine Weyl group is just $\Waff = \Waff(\mcDC) \cong W_{\mcDC}\ltimes \Z^r$. 

\begin{notrem}\label{norem:WmcD:WA:WC}
	We will denote the finite and affine Weyl groups appearing in sections~\S\ref{sec:algebraic}, \S\ref{sec:p-adic} by $W$ and $\Waff$, respectively, and if we want to emphasize the root datum they correspond to, we denote them by $W_{\mcD}$ and $\Waff(\mcD)$.
	In section~\S\ref{sec:quantum} we will also introduce the finite Weyl group $\WA$ of type A and $\WC$ of type C.
	We have non-standard isomorphisms $\WA \cong W_{\mcDA}$ and $\WC \cong W_{\mcDC}$, given by $s_i \mapsto s_{r-i}$ (so in particular $\WC$ has generators $s_i$ for $0 \leq i \leq r-1$, with generator $s_0$ corresponding to generator $s_r$ of $W_{\mcDC}$).
	The reason for this setup is to more clearly match to the literature on the $p$-adic and quantum side.   	
	We will also abuse notation heavily and use $s_i$ to denote generators of both sets of Weyl groups, even though they do not correspond to one another; one should be to tell from context where each $s_i$ lives.
\end{notrem}

\tpoint{Metaplectic twists}\label{subsub:metrootdatum}

Let $\mcD$ be a root datum. 
Fix a positive integer $n$ and let $\Qs:Y \to \Z$ be a $W$-invariant quadratic form. To such a form we attach the symmetric $W$-invariant bilinear form
\begin{equation}
	\Bs : Y \times Y \to \Z, \quad \Bs(\lv,\mv) = \Qs(\lv+\mv) - \Qs(\lv) - \Qs(\mv) \mbox{ for } \lv, \mv \in Y. 
\end{equation}
One may alternatively obtain $\Qs$ from $\Bs$ via $\Qs(\lv) = \frac{1}{2}\Bs(\lv,\lv)$.
As such, we will freely switch between working with the data $(\Qs, n)$ and $(\Bs, n)$.
Then for $y\in Y$ we have that~\cite[(3.17)]{buciumas:patnaik}: 
\begin{equation}\label{eq:Qsratio} 
	\Bs(\av_i, y) = \Qs(\av_i) \langle y, a_i \rangle, \mbox{ and } 
	\Qs(\av_j) a_{ij} = \Qs(\av_i) a_{ji},
\end{equation}
where $a_{ij}$ are the entries of the Cartan matrix associated to $\mcD$. 
For $\av \in \Piv$ a coroot, define $n(\av)$ to be the smallest positive integer such that 
\begin{equation}\label{eq:n:alphav}
	n(\av)\Qs(\av) \equiv 0 \pmod{n}.
\end{equation}
The $(\Qs, n)$ twist of the root datum $\mcD = (Y, \{\av_i\}, X, \{a_i\})$ is the new root datum 
\begin{equation}
	\mcDt := (Y_{(\Qs, n)}, \Piv_{(\Qs, n)}, X_{(\Qs, n)}, \Pi_{(\Qs, n)}), \mbox{ where }
\end{equation} 
\begin{itemize}
	\item $Y_{(\Qs, n)} := \{\lv \in Y \,\,\vert \,\, \Bs(\lv, \mv)\in n\Z \text{ for all } \mv\in Y\}$,
	\item $\Piv_{(\Qs, n)} := \{ \tav_i := n(\av_i)\av_i \}$,
	\item $X_{(\Qs, n)} := \{x \in \Q \otimes_\Z X \,\, \vert \,\, \langle \lv, x \rangle \in \Z \text{ for all } \lv\in \tY\}$,
	\item $\Pi_{(\Qs, n)} := \{ \ta_i := n(\av_i)^{-1}a_i \}$.
\end{itemize}
Then $\mcDt$ is indeed a root datum as proved in~\cite[Theorem 12]{mcnamara:principal:series}. 

The finite Weyl group associated to the root datum $\mcDt$ is isomorphic to the finite Weyl group associated to $\mcD$: we will denote both by $W$.  
We denote by $\tWaff := W \ltimes \tY$ the affine Weyl group associated to $\mcDt$. 
We warn the reader that $\tWaff$ might not be necessarily isomorphic to $\Waff$. 
There is a right action of $\tWaff$ on $Y$, as $\tY \subset Y$, which induces a right action of $\tWaff$ on $Y$.

Finally, define $\mcDv = (X, \{a_i\}, Y, \{\av_i\})$ to be the dual root datum of $\mcD = (Y, \{\av_i\}, X, \{a_i\})$.

\tpoint{Metaplectic twist of type A root datum}
\label{subsub:twisted:root:datum:A}
Let $\mcDA$ be the root datum described in~\S\ref{subsub:rootdatumA}.
Fix $n\geq 1$ and recall the basis $\{e_i\}_{1\leq i \leq r}$ of $Y= \Z^r$. 
A $W$-invariant bilinear form $\Bs:Y \times Y \to \Z$ such that $\Bs(y,y) \in 2\Z$ is determined by two integers $\mathbf{p}, \mathbf{q}$ as explained in~\cite[\S5]{gao:weissman:imrn}, where:
\begin{equation}\label{eq:cover:typeA:general}
	\Bs(e_i, e_j) = 
	\begin{cases}
		2\mathbf{p} & \text{ if } i=j; \\
		\mathbf{q} & \text{ if } i\neq j,
	\end{cases}
\end{equation}
There are two specializations of $\Bs$ that have appeared extensively in the literature. 
Setting $2\mathbf{p}-\mathbf{q}=-1$ (or equivalently $\Qs(\av_i)=-1$), we are working with the Kazhdan-Patterson twist~\cite{kazhdan:patterson}.

If we set $\mathbf{q} \equiv 0 \pmod{n}$, then we obtain \emph{Savin's nice twist} that has been studied by Savin and appeared in connection to quantum groups and lattice models~\cites{bbb,bbbg:cmp,bbbg:metahori}, as well as in~\cites{zou:jussieu, zou:gg} and~\cite{ggk2}.
We further specialize $\mathbf{q}=0$ and $\mathbf{p}=1$. 
We have 
\be \label{eq:metdata:savin:nice:cover}
\Bs (e_i,e_j)=2\delta_{ij} \mbox{ and therefore }\Qs(\av_i)=2. 
\ee
Set $\tn:= \frac{n}{\gcd(n,2)}$. 
Then $\tY = \tn Y$, $n(\av_i) = \tn$ and $\tav_i=\tn \av_i$. 
Denote the resulting twisted root datum by $\mcDAt$.
Our results generalize essentially verbatim to general $\mathbf{p}$ and $\mathbf{q}\equiv 0\pmod{n}$, by working with $n(\av_i) = \tn =n/ \gcd(n, 2\mathbf{p})$ and $\tY = \tn \Z^r$. 

Define the fundamental domain associated to this particular choice of twist:
\be \label{eq:fundamental:domain:GL}
\tAQn := \{ \mv \in Y \mid -\tn \leq \mv_1 \leq \mv_2 \leq \cdots \leq \mv_r \leq -1\}.
\ee 
It is a fundamental domain for the action of $\tWaff$ on $Y$.
Define the box
\be \label{eq:fundamental:box:A}
\tboxQn :=\{ \mv \in Y \mid 0 \leq \mv_1, \mv_2, \cdots \mv_r \leq \tn-1 \}.
\ee
Then $\tboxQn$ is a fundamental domain for the action of $\tY$ on $Y$.

In this paper, whenever we specialize to Cartan type A, we will exclusively work with metaplectic root datum $\mcDAt$ corresponding to Savin's twist. 
It is still unclear how to generalize our results to the Kazhdan--Patterson twists or to the more general twists, though we do mention work on lattice models related to more general twists by Frechette~\cite{frechette} (a generalization of~\cite{bbb} for more general $\GL_r$ covers) which might provide insights on that problem.

\tpoint{Metaplectic twist of type C root datum}
\label{subsub:twisted:root:datum:C}
For an irreducible, simply connected root datum (one where $Y=\Qv$), there is essentially a unique (up to a $\pm$ sign) \emph{primitive} $W$-invariant $\Qs:Y \to \Z$ such that all other $W$-invariant quadratic forms on $Y$ are integer multiples of the primitive one.
To compute the primitive $\Qs$, one sets $\Qs$ to be $1$ on the shortest coroot, and then equation $\eqref{eq:Qsratio}$ determines $\Qs$ on all the simple coroots.
By simply connectedness, $\Qs$ is determined on $Y$.

The root datum $\mcDC$ introduced in~\S\ref{subsub:rootdatumC} is simply connected. To find the primitive $\Qs$, we take $\Qs(\av_r)=1$; this implies $\Qs (\av_i)=2$ for $1\leq i \leq r-1$. 
The metaplectic data can be summarized as
\be \label{eq:metdata:typec:primitive} 
\Qs(\av_r)=1, \quad \Qs (\av_i)=2 \mbox{ for } 1 \leq i \leq r-1, \quad \Bs (e_i, e_j)=2\delta_{ij}.
\ee
Fix a positive integer $n$ and let $\mcDCt$ denote the corresponding twisted root datum to $(\Qs, n)$.  
All other $W$-invariant quadratic forms on $Y$ are integer multiples of the primitive $\Qs$ in~\eqref{eq:metdata:typec:primitive} and their corresponding twists of $\mcDC$ are easy to deal with once we understand the primitive case.

In this setting we have $\tY =\tn Y$. 
From~\eqref{eq:n:alphav} we get $n(\av_i)=\tn$ if $i \leq r-1$ and $n(\av_r)=n$.  
As such $\tav_i=\tn \av_i$ for 
$1\leq i \leq r-1$ and $\tav_r=n \av_r$.
The root datum $\mcDCt$ will be the same as or dual to $\mcDC$ if $n$ is odd or even, respectively. 
Define:
\be \label{eq:fundamental:domain:Sp}
\tAQn := \{ \mv \in Y \mid - \left\lfloor \frac{\tn}{2} \right\rfloor \leq \mv_1 \leq \mv_2 \leq \cdots \leq \mv_r \leq 0 \}.
\ee 
Then $\tAQn$ is a fundamental domain for the action of $\tWaff$ on $Y$.
Define the restricted box 
\be \label{eq:fundamental:box:Sp}
\tboxQn :=\{ \mv \in Y \mid -\frac{\tn}{2} < \mv_1, \mv_2, \cdots \mv_r \leq \frac{\tn}{2} \}.
\ee
Then $\tboxQn$ is a fundamental domain for the action of $\tY$ on $Y$.

Note that if $n \equiv 0\pmod{4}$, then $n(\av_r)\av_r = n e_r$, but $\frac{n}{2}e_r \in \tY$, so $\tY$ is strictly larger than the span of $n(\av_i)\av_i$. 
As a consequence we might have 
\be 
\label{eq:sp2rn:n04:issue}
s_r \mv \in \mv + \tY \quad \mbox{when} \quad \langle \mv, a_r \rangle \not\equiv 0\pmod{n(\av_r)}.
\ee

\subsection{Quantum Hecke algebras}
\label{sub:quantum:heke:algebra}
Fix a positive integer $n$ as in the previous section. 
Fix indeterminates $\tau$ and $\bbg_k$ for $k\in \ZZ$ and let $\Cvg = \C[\tau, \tau^{-1}, \bbg_k]$ quotient the following relations:
\be \label{eq:Gauss:sums:algebraic}
\bbg_k = \bbg_m \,\, \mbox{ if } k\equiv m \pmod{n}, \quad 
\bbg_{k} \bbg_{-k} = \tau^2 \,\, \mbox{ for } k \not\equiv 0 \pmod{n}, 
\quad \bbg_0=-1.
\ee

\tpoint{Finite Hecke algebra}
\label{subsub:finite:hecke}
Let $\mcD=(Y, \{\av_i\}_{i\in I}, X, \{a_i\}_{i\in I})$ be a root datum as in~\S\ref{subsub:rootdatum} with associated Cartan matrix $\As$ and Weyl group $W$. 
To this data we may associate a \emph{finite} Hecke algebra $H=H(\mcD)$ as follows: $H$ is the unital algebra over $\Cvg$ with generators $\TT_i, i \in I$\footnote{generators $\TT_i$ correspond to generators $\tau H_i$ in\cite[\S3.3.2]{buciumas:patnaik}} subject to the quadratic relation 
\be \label{eq:Haff:quadratic:tau}
(\TT_i-\tau^2)(\TT_i+1)=0, \quad \mbox{ or alternatively } \quad
\TT_i^2 = (\tau^2-1) \TT_i + \tau^2,
\ee
and braid relations determined by $W$.
The quadratic relation implies that $\TT_i$ is invertible:
\be 
\label{eq:Haff:TT:inverse}
\TT_i^{-1}= \tau^{-2}\TT_i + (\tau^{-2}-1).
\ee
For a reduced decomposition $w=s_{i_1}\cdots s_{i_k}$, we may define $\TT_w : = \TT_{s_{i_1}} \cdots \TT_{s_{i_k}}$; because of the braid relations, $\TT_w$ only depends on $w$ and not on the reduced decomposition. 
The elements $\{\TT_w\}_{w\in W}$ form a basis of $H$. 

The Hecke algebra associated to a twist $\mcDt$ of $\mcD$ will be isomorphic to the one associated to $\mcD$; we will identify them and denote both by $H$ throughout the paper.
Let 
\be \label{eq:epsilon:definition}
\epsilon := \sum_{w\in W} \TT_{w} \in H
\ee 
be the pseudo-idempotent corresponding to the trivial representation of $H$: 
It satisfies 
\be \label{eq:epsilon:properties}
\TT_i \epsilon = \epsilon \TT_i= \tau^2 \epsilon , \quad  
\epsilon^2=\mcP(\tau^2) \epsilon, \quad 
\mbox{ where }\mcP(\tau^2)=\sum_{w\in W} \tau^{2\ell(w)}.
\ee

\tpoint{Affine Hecke algebra}
\label{subsub:affine:Hecke}
Let $\Haff$ be the affine Hecke algebra associated to $\mcD$. 
It is the unital $\Cvg$-algebra generated by $\TT_i, i \in I$ and $\YY_{\mv}, \mv \in Y$ subject to relations 
\be \label{eq:Haff:relations1}
(\TT_i-\tau^2)(\TT_i+1)=0, \quad \mbox{braid relations for } \TT_i, \\
\label{eq:Haff:relations2}
\YY_{\mv} \YY_{\lv} = \YY_{\mv + \lv}, \quad \YY_0 = 1, \quad 
\TT_{i} \YY_{\mv} - \YY_{s_i \mv} \TT_{i} = (\tau^2-1)\frac{\YY_{\mv}-\YY_{s_i \mv}}{1-\YY_{-\av_i}},
\ee
where the quotient in the last equation, the Bernstein relation, should be thought of as living in $\Span\{\YY_{\mv}\}_{\mv \in Y}$. 
Denote by $\tHaff$ the affine Hecke algebra associated to $\mcDt$.  
We emphasize here the Bernstein relation for $\tHaff$ will contain the factor $1-\YY_{-\tav_i}=1-\YY_{-n(\av_i)\av_i}$ in the denominator, and not $1-\YY_{-\av_i}$ .

The algebra $\Haff$ has basis $\{ \TT_w \YY_{\mv}, w\in W, \mv \in Y \}$ where the $\TT_w$ are defined as in~\S\ref{subsub:finite:hecke}, and $\tHaff$ has basis $\{ \TT_w \YY_{\mv}, w\in W, \mv \in \tY \}$. 
We have natural embeddings $H \hookrightarrow \tHaff, H \hookrightarrow \Haff$ given by $\TT_w \mapsto \TT_w$.

\tpoint{The module $\VV$ and its $p$-adic basis} 
\label{subsub:VVmodule:padic}
Let $\tHaff$ be the affine Hecke algebra associated to the $(\Qs, n)$ twist of a root datum $\mcD$.
We now define a \emph{right} module $\VV = \VV(\mcDt)$ of $\tHaff$ (\cf~\cite[\S4.1.2, \S4.2.1]{buciumas:patnaik}, see also~\cite[Lemma 7.2]{ggk1}).
In this paper (see~\S\ref{subsub:localfields}), we will be working with character $\psi:\K \to \C^*$ of conductor $\varpi\O$; this is the same convention as in~\cites{ggk1,ggk2}, but different to~\cite{buciumas:patnaik}, where we use conductor $\O$.
As such our formulas will differ from $\loccit$ by a $\rhov$ shift (and the dot action will be replaced by the regular action); our formulas will match the formulas in~\cite{ggk1}. 
 
The module $\VV = \VV(\mcDt)$ has basis ${\vvp}_{\mv}, \mv \in Y$ and action given as follows: 
\be{} \label{eq:VV:TT:action:p-adic}  
&{\vvp}_{\lv} \cdot \TT_{s_i} := 	
	\begin{cases} 
		\bbg_{\la \lv , a_i \ra \Qs(\av_i)} \, {\vvp}_{ \lv \cdot s_i } + 
		(\tau^2-1) \sum \limits_{\substack{k \geq 0 \\ k n(\av_i) < \la \lv, a_i \ra }} {\vvp}_{\lv - k n(\av_i) \av_i} \text{ if } \la \lv, a_i \ra \geq 0, \\	
		\bbg_{\la \lv , a_i \ra \Qs(\av_i)} \, {\vvp}_{  \lv \cdot s_i  } + (1-\tau^2) \sum \limits_{\substack{k > 0 \\ k n(\av_i) \leq - \la \lv, a_i \ra  }} {\vvp}_{\lv + k n(\av_i) \av_i} \text{ if } \la \lv,  a_i \ra < 0,  
\end{cases} \\
\label{eq:VV:YY:action:p-adic}
&{\vvp}_{\lv} \cdot \YY_{\mv} := {\vvp}_{\lv+\mv}.
\ee 
The fact that equations~\eqref{eq:VV:TT:action:p-adic},~\eqref{eq:VV:YY:action:p-adic} induce a right action of $\tHaff$ is non-trivial, see~\cite[\S4.2]{buciumas:patnaik} for a proof and a different interpretation of the space $\VV$.
In short, the action of $\TT_i$ can be reinterpreted in terms of certain Demazure--Lusztig operators~\cite[(4.9)]{buciumas:patnaik} built by using the Chinta--Gunnells action of $W$~\cite{chinta:gunnells}. 
Results of Chinta--Gunnells~\cite{chinta:gunnells} then imply the desired result. Alternatively,~\cite{ggk1} connect this action to the work of~\cites{ssv1,ssv2} for a different approach; see also~\cites{chinta:gunnells:puskas,patnaik:puskas:iwahori}.

The formula~\eqref{eq:VV:TT:action:p-adic} specializes to
\be{} \label{eq:VV:TT:action:p-adic:fundamental} 
{\vvp}_{\mv} \cdot \TT_{s_i}= 
\begin{cases}  
	\bbg_{\la \mv , a_i \ra \Qs(\av_i)} {\vvp}_{\mv \cdot s_i  } & \mbox{ if } -n(\av_i)  <  \la \mv , a_i \ra < 0,   \\
	\bbg_{\la \mv , a_i \ra \Qs(\av_i)} {\vvp}_{\mv \cdot s_i} +(\tau^2-1) {\vvp}_{\mv} & \mbox{ if }  0 < \la \mv  , a_i \ra < n(\av_i),    \\
	-{\vvp}_{\mv} = -{\vvp}_{\mv \cdot s_i}  & \mbox{ if } \la \mv , a_i \ra = 0, 
\end{cases} 
\ee where in the first two cases, note that $ \la \mv , a_i \ra \Qs(\av_i) \not\equiv 0 \mod n$ by the definition of $n(\av_i)$~\eqref{eq:n:alphav}. 
\begin{nrem}\label{rem:box:Bernstein:generation}
The module $\VV$ is a free $\C[\tY]$ module. 
Therefore formulas~\eqref{eq:VV:TT:action:p-adic:fundamental} and~\eqref{eq:VV:YY:action:p-adic} plus the Bernstein relation imply~\eqref{eq:VV:TT:action:p-adic}.
\end{nrem}

We call ${\vvp}_{\mv}$ the $p$-adic basis of $\VV$ for reasons to be explained in Remark~\ref{rem:p-adic:quantum:basis}.

\tpoint{The module $\VV$ and the quantum basis} 
Let $\mv \in Y$.
Assume the root datum $\mcD$ is the $\GL_r$ root datum with the $(\Qs, n)$ twist from \S\ref{subsub:twisted:root:datum:A} or the $\Sp_{2r}$ root datum with the twist from~\S\ref{subsub:twisted:root:datum:C}.
Denote by $\etav_{\mv} = \etav$ the unique representative of
$\mv \cdot \tWaff$ living in $\tAQn$ (see~\eqref{eq:fundamental:domain:GL},~\eqref{eq:fundamental:domain:Sp} for the definition of $\tAQn$ in the cases we are interested in; see~\cite[\S3.4]{buciumas:patnaik} for a more general definition). 
Write $\mv = \etav \cdot \sigma \betav$ for $\sigma \in W, \betav \in \tY$ with $\sigma$ of minimal length.
Define the rescaled basis of $\VV$:
\be \label{eq:vv:qbasis:pbasis}
\vvq_{\mv} := \kappa(\mv) \vvp_{\mv}, \quad 
			\mbox{ where } \,\, \kappa(\mv) := 
			\left( \prod_{a \in \Phi_+, a \cdot \sigma < 0} (- \tau^{-1} \bbg_{ \la \etav, a \ra \Qs(\av) }) \right).
\ee 
We call $\vvq_{\mv}$ the quantum basis of $\VV$ (\cf  Remark~\ref{rem:p-adic:quantum:basis}).
The coefficients $\kappa(\mv)$ satisfy the property 
\be \label{eq:kappa:ratio}
\kappa(s_i \mv) / \kappa(\mv) =-\tau^{-1} \bbg_{\langle \mv, a_i \rangle \Qs(\av_i)},
\ee
when $s_i \mv \not\in \mv + \tY$. 
For $\mcDA$ and $\mcDC$, $n\not\equiv 0\pmod{4}$, it is equivalent to $\langle \mv, a_i \rangle \neq 0$. 
For $\mcDC$ and $n \equiv 0\pmod{4}$, the two conditions are not equivalent~\eqref{eq:sp2rn:n04:issue}.
Note the consistency with~\eqref{eq:Gauss:sums:algebraic}. 
Let
\be{} 
\upsilon_m = 
\begin{cases} 
	-1 & \text{ if } m \equiv 0 \mod n, \\ 
	-\tau & \mbox{ if } m \not\equiv 0 \mod n.
\end{cases}
\ee 
The following result holds for $\mcDA$ and any $n$ and $\mcDC$ when $n \not\equiv 0\pmod{4}$. 
It does not hold for $\mcDC$ when $n\equiv0\pmod{4}$ unless we impose $\bbg_{\frac{n}{2}}=\tau$. 
A priori,~\eqref{eq:Gauss:sums:algebraic} only requires $\bbg_{\frac{n}{2}}^2=\tau^2$ so we could have $\bbg_{\frac{n}{2}}=\pm\tau$. 
On the $p$-adic side, $\bbg_{\frac{n}{2}}$ corresponds to a Gauss sum $\bg_{\frac{n}{2}}$ satisfying $\bg_{\frac{n}{2}}^2=v^{-1}$ (see~\eqref{eq:Gauss:sums:padic}) which can be $\pm \sqrt{v^{-1}}$.

\begin{nlem}
	\label{lem:qvsp:basis}
	The action of $\tHaff$ on the quantum basis of $\VV$ is given as follows:
	\be{} \label{eq:VV:TT:action}  
	&\vv_{\lv} \cdot \TT_{s_i} = 	
	\begin{cases} 
		\upsilon_{\la \lv, a_i \ra \Qs(\av_i)} \, \vv_{ \lv \cdot s_i } + 
		(\tau^2-1) \sum \limits_{\substack{k \geq 0 \\ k n(\av_i) < \la \lv, a_i \ra }} \vv_{\lv - k n(\av_i) \av_i} \text{ if } \la \lv, a_i \ra \geq 0, \\	
		\upsilon_{\la \lv , a_i \ra \Qs(\av_i)} \, \vv_{  \lv \cdot s_i  } + (1-\tau^2) \sum \limits_{\substack{k > 0 \\ k n(\av_i) \leq - \la \lv, a_i \ra  }} \vv_{\lv + k n(\av_i) \av_i} \text{ if } \la \lv,  a_i \ra < 0,  
	\end{cases} \\
	\label{eq:VV:YY:action}
	&\vv_{\lv} \cdot \YY_{\mv} := \vv_{\lv+\mv}.
	\ee
	Moreover, equation~\eqref{eq:VV:TT:action} reduces to 
	\be
	\label{eq:VV:TT:fundamental}
	&\vv_{\mv} \cdot \TT_{s_i}= 
	\begin{cases}  
		-\tau \vv_{\mv \cdot s_i  } & \mbox{ if } -n(\av_i)  <  \la \mv , a_i \ra < 0,   \\
		-\tau \vv_{\mv \cdot s_i} +(\tau^2-1) \vv_{\mv} & \mbox{ if }  0 < \la \mv  , a_i \ra < n(\av_i),    \\
		-\vv_{\mv} = -\vv_{\mv \cdot s_i}  & \mbox{ if } \la \mv , a_i \ra = 0. 
	\end{cases} 
	\ee 
\end{nlem}

\begin{proof}	
We prove this lemma for $\GL_r$ root datum for any $n$ and $\Sp_{2r}$ root datum for $n$ odd. 
In the latter case we have $n=\tn$.
We have $\tY = \tn \Z^r$ in both cases. 

The fact that $n(\av_i)\av_i \in \tY$ implies $\kappa (\lv) = \kappa(\lv \pm k n(\av_i)\av_i)$.
Since $\kappa(\mv)$ is independent of $\beta \in \tY$ appearing in $\mv = \etav \cdot \sigma \beta$, we only have to match equation~\eqref{eq:VV:TT:action:p-adic:fundamental} to~\eqref{eq:VV:TT:fundamental}. 

To finish the proof, first notice that by definition $\vv_{\etav} = \vvp_{\etav}$ for $\etav \in \tAQn$. 
Then the proof works by induction on the length of $\sigma \in W$, by comparing the top lines of equations ~\eqref{eq:VV:TT:action:p-adic:fundamental},~\eqref{eq:VV:TT:fundamental}, noting that $\la \etav, a \ra \Qs(\av)$ is $W$ invariant and using~\eqref{eq:kappa:ratio}. 
\end{proof}

\tpoint{The spherical Hecke algebra and its module $\VVsph$}
\label{subsub:spherical:Hecke:VVsph}
Consider the element $\epsilon$ defined in~\eqref{eq:epsilon:definition} and define $\tHsph := \epsilon \tHaff \epsilon$ as a $\Cvgp := \Cvg [\frac{1}{\mcP(\tau^2)}]$ algebra. 
The properties in~\eqref{eq:epsilon:properties} and the presentation of $\tHaff$ allows one to deduce that $\tHsph$ is a unital algebra with unit $\frac{1}{\mcP(\tau^2)}\epsilon$ and basis $\epsilon \YY_{\mv} \epsilon, \mv \in \tY^{+}$.

Let $\VVsph:= \VV \epsilon$. 
The space $\VVsph$ is by definition a right $\tHsph = \epsilon \tHaff \epsilon$ module. 
Denote $\vvpsph{\lv}:= \vvp_{\lv} \epsilon$ 
and $\vvqsph{\lv}:= \vvq_{\lv} \epsilon$.
Then $\VVsph$ has spanning set $[\vv_{\mv}]$ for $\mv\in Y$ satisfying the following \emph{straightening relations}~\cite[Proposition 3.6.6]{buciumas:patnaik}:
\begin{enumerate}[label=(\arabic*)]
	\item if $\la \mv, a_i  \ra \geq 0$ and $\la \mv, a_i  \ra \equiv 0\pmod{n(\av_i)}$, then $[\vv_{\mv}]+[\vv_{\mv \cdot s_i}]=0$,
	\item if $0 < \la \mv, a_i  \ra < n(\av_i)$, then $\vvqsph{\mv}+\tau \vvqsph{\mv \cdot s_i} =0$,
	\item if $\la \mv , a_i  \ra > n(\av_i)$ and $\la \mv, a_i  \ra \not\equiv 0 \pmod{n(\av_i)}$ then setting
	\be \label{eq:straight:three}
	\mv^{(1)} := \mv - \res_{n(\av_i)}(\la \mv, a_i \ra)\av_i,
	\quad \mbox{ we have } \quad
	\vvqsph{\mv} = -\tau \vvqsph{\mv \cdot s_i} - \tau \vvqsph{\mv^{(1)}}-\vvqsph{\mv^{(1)}\cdot s_i}.
	\ee
\end{enumerate}
Note that the first equation implies $\vvqsph{\mv}=0$ if $\mv \cdot s_i = \mv$. 
The second and third equations allow one to straighten any coweight $\mv$ into a strictly dominant coweight; it follows that $\{\vvpsph{\mv}, \mv \in Y^{++}\}$ or $\{\vvsph{\mv}, \mv \in Y^{++}\}$ form bases of $\VVsph$. 
We call the former the $p$-adic basis of $\VVsph$~\cite[Corollary 3.6.7]{buciumas:patnaik} and the latter the quantum basis of $\VVsph$.

\section{Metaplectic groups, Hecke algebras and Gelfand--Graev modules}
\label{sec:p-adic}
\subsection{$p$-adic groups and their metaplectic covers}
\label{sub:p-adic:metaplectic:groups}

\tpoint{Non-archimedean local fields}
\label{subsub:localfields}
Let $\K$ be a local non-archimedean field with ring of integers $\O$. 
Let $\varpi \in \O$ be a uniformizer and let $\kappa := \O / \varpi\O$ be the residue field; denote the cardinality of $\kappa$ by $v^{-1}$. 
Fix a positive integer $n$ and assume that $v^{-1} \equiv 1 \pmod{2n}$ which implies the group of $n$-th roots of unity $\mu_n \subset \K^*$ has cardinality $n$; fix an embedding $\iota: \mu_n \to \C^*$.

Let $\psi: \K \to \C^*$ be an additive character of conductor $\varpi \O$, i.e. $\psi|_{\varpi\O}= 1$ and $\psi\mid_{\O}$ is non-trivial.
Denote by $(\cdot, \cdot)_n = (\cdot,\cdot):\K^* \times \K^* \to \mun$ the Hilbert $n$-symbol and denote by $\bg_k$ for $k \in \Z$ the Gauss sums associated to $(\cdot,\cdot)$ and $\psi$ (see~\cite[\S2.2.2, \S2.2.4]{buciumas:patnaik} for precise definitions). 
Our assumptions on $n$ imply $(-1,\varpi)=1$ (this factor is denoted $\epsilon$ in~\cite{ggk1}). 
The Gauss sums satisfy:
\be \label{eq:Gauss:sums:padic}
\bg_k = \bg_l \text{ if } k \equiv l \pmod{n}, \quad \bg_0=-1, 
\quad \bg_{k}\bg_{-k}=v^{-1} \text{ if } k\not\equiv 0 \pmod{n}. 
\ee
Recall the ring $\Cvg$ from \S\ref{sub:quantum:heke:algebra}. 
Define the \emph{$p$-adic specialization} $\mathfrak{p}: \Cvg \to \C$
\be
\label{eq:padic:specialization}
\tau \mapsto  v^{-\frac{1}{2}}, \quad \bbg_k \mapsto \bg_k \mbox{ for } k \in \ZZ.
\ee

\begin{nrem}
	Note that~\cites{buciumas:patnaik,bbb} work with $\psi$ of conductor $\O$; the change in conductor is not essential, but it does shift certain formulas so that they become easier to interpret from the quantum point of view.
	The conductor of our character matches the one in~\cites{ggk1,ggk2}.
\end{nrem}

\tpoint{Groups associated to root data}
\label{subsub:groups:root:data}
Fix a root datum $\mcD = (Y, \{\av_i\}_{i\in I}, X, \{a_i\}_{i\in I})$ as in~\S\ref{subsub:rootdatum} and denote by $\bG$ the corresponding split connected reductive group corresponding to $\mcD$ as defined in~\cite{tits:presentation} and by $G:=\bG(\K)$ its $\K$ points. 
The group $\bG$ comes equipped with a split torus $\bA$ such that $A := \bA(\K) \cong \Hom (X,\K^*)$.
For $s\in \K^*$ and $\lv \in Y$, we write $s^{\lv} \in A$ for the map $s^{\lv} : \mu \mapsto s^{\la \lv, \mu \ra}$ for $\mu \in X$.
There is a natural action of the Weyl group $W$ associated to $\mcD$ on $A$ induced by the action of $W$ on $X$ from~\eqref{eq:WactionY}.

The group $\bG$ also comes with positive Borel $\bB$ containing $\bA$ determined by the choice of positive roots. 
We fix the Borel $\bB$ containing $\bA$ and denote $B = \bB(\K)$. 
Let $B^{-}$ be the opposite Borel. 
Fix a Chevalley–Steinberg system $\{ x_{a} : \mathbb{G}_a \to \bU_a \}_{a \in \Phi}$ of integral pinnings for $(\bG, \bA)$ which allows us to define root groups $U_a=\{x_a(s) \mid s\in \K \}$ for $a\in \Phi$ that satisfy the Chevalley--Steinberg relations~\cite[(2.45)]{tits:presentation}. 
We can use this to construct elements $w_a(s), h_a(s)$ for $a \in \Phi, s \in \K^*$:
\be 
w_a(s) := x_a(s) x_{-a}(-s^{-1}) x_a(s), \quad
h_a(s) := w_a(s) w_a(1)^{-1}.
\ee
Denote $\dw_i := w_{a_i}(-1)$ for $a_i \in \Pi$ and note that the $\dw_i$ satisfy the braid relations (but do not necessarily square to $1$) which enables us to define $\dw \in G$ for any $w\in W$. 

Denote by $U$ the subgroup of $G$ generated by $U_a$ for $a>0$ (and similarly define $U^-$). 
If we let $N$ be the subgroup generated by $A$ and $\dw_{i}, a_i\in \Pi$, then the triples $(B, N, \{s_i\}_i)$ (and $(B^-, N, \{s_i\}_i)$) form Tits systems in $G$ and one has the corresponding Bruhat decompositions:
\be 
G = \sqcup_{w\in W} B \dw B = \sqcup_{w \in W} B^{-}\dw B^{-}.
\ee

\begin{nrem}
The root datum $\mcDA$ introduced in~\S\ref{subsub:rootdatumA} can be used to construct the group $\GL_r$, while the root datum $\mcDC$ in~\S\ref{subsub:rootdatumC} can be used to construct the group $\Sp_{2r}$. 
\end{nrem}

\tpoint{Some subgroups of $G$}
Define $K:= \bG(\O)$ to be the spherical subgroup.
Recall the canonical projection $\O \to \O / \varpi \O = \kappa$ and let $\Iop$ be the \emph{negative} Iwahori subgroups
\be 
\Iop := \redpi^{-1}_{\varpi} \bB^{-}(\kappa),
\ee
where $\redpi_{\varpi}$ denotes the reduction map $\redpi_{\varpi} : \bG(\O) \to \bG(\kappa)$.
Bruhat decomposition can be used to show $K = \sqcup_{w\in W}\Iop \dw \Iop$.
We have the Cartan decomposition 
\be 
G = \sqcup_{\lv \in Y^+} K \varpi^{\lv} K,
\ee
as well as the Iwahori decomposition which follow from the previous two decompositions:
\be 
G  = \sqcup_{w\in \Waff} \Iop \dw \Iop. 
\ee
Finally, we have Iwasawa type decompositions:
\be 
G = \sqcup_{\mv \in Y} U \varpi^{\mv} K = \sqcup_{x \in \Waff} U \dx \Iop.  
\ee

\tpoint{Metaplectic groups}
Fix a positive integer $n$ and a root datum $\mcD$ with associated group $G$. 
We are working under the assumptions in~\S\ref{subsub:localfields}, in particular $v^{-1}\equiv 1 \pmod{2n}$, so our covers will be tame (\cf~\cite[\S2.5]{ggk1}). 

Given a metaplectic data $(\Qs, n)$ (or alternatively $(\Bs,n)$) as in~\S~\ref{subsub:metrootdatum} and the Hilbert symbol $(\cdot ,\cdot)_n$ as in~\S\ref{subsub:localfields}, one may construct, using results of Brylinski--Deligne~\cite{brylinski:deligne} a metaplectic cover $\tG$ of $G$ (see also ~\cites{mcnamara:principal:series,gan:gao:asterique},\cite[\S2.3]{ggk1}), 
which fits into the exact sequence:
\be\label{eq:metaplectic:extension}
	1 \to \mu_n \to \tG \xrightarrow{\hspace{0.5em}p\hspace{0.5em}} G \to 1,
\ee
where we denote by $p:\tG \to G$ the projection onto $G$. 
We will not review the construction here, instead we only remind the reader of certain properties of the construction that will be useful later on, following the exposition in~\cite{buciumas:patnaik},~\cite[\S2]{ggk1}.  
In this paper we focus on two metaplectic groups: 
\begin{enumerate}[label=(\arabic*)]
	\item $\GLrn$, the cover of $\GL_r$ corresponding to Savin's nice twist $(\Qs,n)$ from~\S\ref{subsub:twisted:root:datum:A}. 
	\item $\Sprn$, the cover of $\Sp_{2r}$ corresponding to the primitive twist $(\Qs,n)$ from~\S\ref{subsub:twisted:root:datum:C}.
\end{enumerate}

\tpoint{The torus}
\label{subsub:metaplectic:torus}
The group $\tG$ comes with a (potentially non-commutative) torus $\tA= \{ \zeta \prod \th_{b_i}(t_i) \mid \zeta \in \mun, t_i \in \K^*, b_i \in Y  \}$ which is generated by $\mun$ as well as elements $\th_{a}(s)$ for $a\in Y, s\in \K^*$ which satisfy
\be \label{eq:metaplectic:torus:commutativity}
\th_{a}(s) \th_{a}(t) \th_{a}(st)^{-1} = (s,t)^{\Qs (a)} \quad \mbox{and} \quad [ \th_a(s), \th_b(t)] = (s,t)^{\Bs(a, b)}, \quad \mbox{for } a, b \in Y, s,t \in \K^*.  
\ee
For simplicity, we will denote by $\varpi^{\lv}$ the elements $\th_{\lv} (\varpi)$ for $\lv \in Y$.

\tpoint{Splittings} \label{subsub:splittings}
In general, for a subgroup $C$ of $G$ we will denote by $\tC := p^{-1}(C)$ the corresponding subgroup of $\tG$. 
We say a subgroup $C$ of $G$ is split by the central extension~\eqref{eq:metaplectic:extension} if there exists an
isomorphism $p^{-1}(C) \cong \mun \times C $ which commutes with the projection map to $C$. 
We require the splitting of two subgroups of $G$:
\begin{hypo}\label{hypo:splittings}
\begin{enumerate}[label=(\arabic*)]
	\item \label{hypo:splitting:U} The unipotent $U$ is split by the central extension $\tG$. 
	\item \label{hypo:splitting:K}The spherical subgroup $K$ is split by the central extension $\tG$ in such a way that the splitting is compatible with the $U$ splitting on $K \cap U$.
\end{enumerate}
\end{hypo}
The first part of the hypothesis holds: it is a classical result proved in higher generality in~\cite[Appendix 1]{moeglin:waldspurger}, see also~\cite[\S13.4]{mcnamara:principal:series} for a different proof. 

The second part is an assumption we impose. 
The assumption is known to be true in a large number of cases by~\cite[Theorem 4.2]{gan:gao:asterique}, in particular \emph{loc. cit.} implies the result for our covers of $\GL_r$ and $\Sp_{2r}$ (the latter of which is simply connected). 
We fix a splitting $s_K : K \to \tG$ (the splitting of $U$ is unique), so now we may talk of subgroups $U \subset \tG$ and $\Iop \subset K \subset \tG$. 

The following decompositions hold for $\tG$ under the assumptions in Hypothesis~\ref{hypo:splittings}:
\be
\label{eq:metaplectic:Cartan:Iwahori}
\tG &=& \sqcup_{\mv \in Y^+} \mun K \varpi^{\mv} K 
= \sqcup_{x \in \Waff} \mun \Iop \dx \Iop, \\
\label{metaplectic:Iwasawa}
\tG &=& \sqcup_{\mv \in Y} \mun U \varpi^{\mv} K 
= \sqcup_{x \in \Waff} \mun U \dx \Iop. 
\ee

Denote $A_{\O} := \tA \cap K \subset K$ and $\AO := \mun A_{\O}$. 
Define $H = C_{\tA} (\widetilde{\AO})$ the centralizer of $\widetilde{\AO}$ in $\tA$.
Then $H$ is a maximal abelian subgroup of $\tA$ (\cite[Lemma 1]{mcnamara:principal:series}) and the map $\mv \mapsto \varpi^{\mv}$ induces isomorphisms $Y \cong \tA / \widetilde{\AO}$ and $\tY \cong H / \widetilde{\AO}$.

\subsection{$p$-adic Hecke algebras}
When working with metaplectic groups, one considers their anti-genuine representations (i.e. those on which $\mun$ acts by $\iota^{-1}$; representations with non-faithful central character factor through a smaller cover of $G$) which leads to considering algebras of $\iota$-genuine functions on $\tG$. 
Recall the subgroup $\mu_n \subset \K$ and the embedding $\iota: \mu_n \to \C^*$ defined in~\S\ref{subsub:localfields}. 
A function $f : \tG \to \C$ is \emph{$\iota$-genuine} if 
\begin{equation}
	f(\zeta g) = \iota(\zeta)f(g) \mbox{ for } g \in \tG, \zeta \in \mu_n. 
\end{equation}
Denote by $\Ciota(\tG)$ the space of $\iota$-genuine functions on $\tG$.

\tpoint{Iwahori Hecke algebras}
The Iwahori Hecke algebra is the algebra of compactly supported, $\iota$-genuine functions on $\tG$ that are $\Iop$ bi-invariant:
\begin{equation}
	\thiw := \{ f \in \Ciota(\tG)\,\, \vert \,\, f(i_1 g i_2) = f(g) \mbox{ for } i_1,i_2 \in \Iop \mbox{ and } g\in \tG, f \mbox{ has compact support} \}.
\end{equation}
The multiplication in $\thiw$ is given by convolution $\star$ with respect to the Haar measure assigning $\mun \Iop$ volume $1$. 
Following the Iwahori decomposition~\eqref{eq:metaplectic:Cartan:Iwahori}, define $\scrT_{x}:= \mathbb{1}_{\mu_n\Iop \dx\Iop}$ for $x\in \Waff$ if such a function is well-defined (by $\mathbb{1}_{\mu_n\Iop \dx\Iop}$ we mean the function supported on $\mun \Iop \dx \Iop$ which satisfies $\mathbb{1}_{\Iop \dx \Iop} (\zeta i_1 \dx i_2) = \iota(\zeta)$). 
It is a standard exercise to show that if $\mv \in Y - \tY$, then a genuine $\Iop$-biinvariant function supported on $\Iop \dw \varpi^{\mv}  \Iop$ must equal $0$ for any $w\in W$.
Savin~\cites{savin, savin:crelle} (see also McNamara~\cite{mcnamara:principal:series}) show that  the set $\{ \scrT_{w \varpi^{\mv}}\}$ for $w\in W, \mv \in \tY$ spans $\thiw$. 
For $\mv \in \tY$, define $\theta_{\mv}:=v^{\langle\mv_1-\mv_2, \rho \rangle}\scrT_{\varpi^{\mv_1}}\scrT_{\varpi^{\mv_2}}^{-1}$ for any $\mv_1, \mv_2 \in \tY^+$ such that $\mv = \mv_1-\mv_2$ (here one has to actually prove that $\scrT_{\varpi^{\mv_2}}$ is invertible, which is done in~\cite{savin}).
Then $\thiw$ is generated by elements $\scrT_i := \scrT_{\dot s_{i}}, i\in I$ and $\theta_{\mv}, \mv \in \tY$ subject to the relations:
\be 
(\scrT_i-v^{-1})(\scrT_i+1)=0, \,\, \mbox{ braid relations}, \,\,\theta_0=1,\\
\theta_{\lv} \theta_{\mv} = \theta_{\lv+\mv} \,\,\mbox{ and }\,\,
\scrT_i \theta_{\mv} - \theta_{s_i \mv} \scrT_{i} = (v^{-1}-1)\frac{\theta_{\mv}-\theta_{s_i\mv}}{1-\theta_{-n(\av_i)\av_i}}.
\ee
The set $\{\scrT_w\theta_{\mv} \}_{w\in W, \mv \in \tY}$ forms a basis of $\thiw$.
In essence, we have~\cites{savin,savin:crelle,mcnamara:principal:series}:
\begin{nprop}
\label{prop:Haff:HIwa:iso}
Under the $p$-adic specialization~\eqref{eq:padic:specialization} we have an isomorphism of $\C$ algebras: 
\be \label{eq:Haff:HIwa:iso}
\tHaff \otimes_{\Cvg} \C \xrightarrow{\hspace{0.3em} \sim \hspace{0.3em}} \thiw \quad \mbox{which maps} \quad \TT_w \mapsto \scrT_w, \,\, \YY_{\mv} \mapsto \theta_{\mv}, 
\ee
where $\tHaff$ is the affine Hecke algebra (introduced in~\S\ref{subsub:affine:Hecke}) corresponding to the $(\Qs, n)$ twist of $\mcD$, the root datum of $G$. 
\end{nprop}
As above, $\mathbb{1}_{\mun K}: \zeta k \mapsto \iota (\zeta)$ for $\zeta \in \mun, k \in K$. 
Recall $\mcP$ from~\eqref{eq:epsilon:properties} and consider the element
\be 
\ek := \frac{\mathbb{1}_{\mun K}}{\vol(K)}  = \frac{1}{\mcP(v^{-1})} \sum_{w\in W} \scrT_w \in \thiw.
\ee
Then $\mcP(v^{-1})\ek$ corresponds under the isomorphism~\eqref{eq:Haff:HIwa:iso} to $\epsilon\in \tHaff$. 

\tpoint{Spherical Hecke algebras}
\label{subsub:thsp:padic}
The spherical Hecke algebra $\thsp$ is defined as follows:
\begin{equation}
	\thsp := \{ f \in \Ciota(\tG)\,\, \vert \,\, f(k_1 g k_2) = f(g) \mbox{ for } k_1,k_2 \in K \mbox{ and } g\in \tG, f \mbox{ has compact support}  \}.
\end{equation}
Multiplication is given by convolution $\star$, but now with respect to the Haar measure assigning $\mun K$ volume $1$. 
McNamara~\cite[\S13.9]{mcnamara:principal:series} shows, using Cartan decomposition~\eqref{eq:metaplectic:Cartan:Iwahori}, that $\thsp$ has basis $h_{\mv}:=\mathbb{1}_{\mun K \varpi^{\mv}K}$ for $\mv \in \tY^+$. 
Consider the Satake transform 
\be 
S : \thsp \to \C[Y], \quad S(f) := \sum_{\mv} \left( \delta^{\frac{1}{2}}(\varpi^{\mv}) \int_U f(\varpi^{\mv}u)du \right) Y_{\mv}, 
\ee
where $du$ is the measure on $U$ which gives $U_{\O}$ measure $1$ and $\delta$ is the modular quasicharacter of $\tB$. 
Then $S$ induces an isomorphism~\cite[\S13.9, \S13.10]{mcnamara:principal:series} 
\be \label{eq:satake:iso}
S : \thsp \xrightarrow{\hspace{0.3em} \sim \hspace{0.3em}} \C[\tY]^W \cong \C[\Rep \GQnv],
\ee
where $\GQnv$ is the complex group associated to the dual of the root datum $\mcDt$ and $\C[\Rep \GQnv] := \C \otimes_{\Z} K_0(\Rep \GQnv)$ is the complexified Grothendieck ring of $\Rep \GQnv$ with multiplication induces by tensor product. 
Denote by $c_{\mv}$ the basis of $\thsp$ corresponding to basis $[V_{\mv}]$ given by images of irreducibles in $\Rep \GQnv$. 

Recall $\tHsph$ from~\S\ref{subsub:spherical:Hecke:VVsph}. 
We note here the following isomorphism 
\be \label{eq:padic:Iwahori:to:spherical}
\thsp \cong \ek \star \thiw \star \ek, 
\ee
where $\mathbb{1}_{\mun K} \in \thsp \mapsto \ek \in \ek \star \thiw \star \ek$.
This allows us to identify, under the $p$-adic specialization~\eqref{eq:padic:specialization}: 
\be \label{eq:Hsph:iso:padic:combinatorial}
\tHsph \otimes_{\Cvg} \C \xrightarrow{\hspace{0.3em} \sim \hspace{0.3em}} \thsp.
\ee

\subsection{The Gelfand--Graev module}

The Gelfand--Graev space (sometimes also known as the Whittaker space) is the space of genuine Whittaker functions on $\tG$ with compact support mod $U$. 
We will be interested in its $\Iop$-fixed points and $K$-fixed points as modules over the Iwahori and spherical Hecke algebras, respectively. 

\tpoint{On the character $\psi$}
\label{subsub:p-adic:char:psi}
Recall the character $\psi: \K \to \C^*$ defined in~\S\ref{subsub:localfields} is of conductor $\varpi\O$. 
Using the surjection $U / [U,U] \to \oplus_{i} U_{a_i}(\K)$, where $U_{a_i}(\K) \cong \K$, we can define a character of $U$, also denoted by $\psi$, as follows
\be 
\psi : u \to U / [U,U] \to \oplus_i U_{a_i}(\K) \xrightarrow{\prod_i \psi} \C^*.
\ee

\tpoint{The Iwahori level}
\label{subsub:GGmodule:Iwahori}
Let $\twiw$ be defined as the space of functions $f \in \Ciota (\tG)$ that have compact support mod $U$ and satisfy 
\begin{equation}
	f(u g i) = \psi(u) f(g) \text{ for } u\in U, g \in \tG, i \in \Iop.
\end{equation}
For $x \in \Waff$, let $\mathbf{v}_x$ denote the unique function (if it exists) in $\twiw$ that is supported on $\mu_n U \dx \Iop$ and takes the value $1$ when evaluated at $x$. 

Consider the averaging operator $\avg : \twiw \to \VV$, where $\VV$ is defined in~\S\ref{subsub:VVmodule:padic}, given by
\be{} 
\avg (f) = \sum_{\mv \in Y} v^{- \la \mv, \rho \ra }\left( \int_{U^-} f(\varpi^{\mv} u^- ) du^- \right) \vvp_{\mv},
\ee 
where we use measure on $U^{-}$ which gives $U^-_{\O}$ volume $1$.

\begin{nthm}[Propositions 6.1.6 and 6.2.1 in~\cite{buciumas:patnaik}, see also Lemma 7.2 in~\cite{ggk1}]
	\label{thm:isomorphism:av:iwahori}
	The averaging operator is an isomorphism $\avg : \twiw \to \VV$ which intertwines the action of $\thiw$ on $\twiw$ with the action of $\tHaff$ on $\VV$, i.e. the following diagram commutes
\begin{center}	
	\begin{tikzcd}[column sep = 8em, row sep = 2em]
		\thiw \arrow[r, "\simeq"] \arrow[d, "{\star}" left, "{\circlearrowright}" right] 
		& \tHaff \arrow[d, "{\cdot}" left, "{\circlearrowright}" right] \\
		\twiw \arrow[r, "\simeq", "\avg"'] 
		& \VV
	\end{tikzcd}
\end{center}
\end{nthm}
\begin{nrem}
	\label{rem:p-adic:quantum:basis}
	If $\mv$ is dominant, $\avg$ maps $\mathbf{v}_{\mv}$, which is defined $p$-adically, to $v^{-\la \mv, \rho \ra }\vvp_{\mv}$~\cite[eq. (6.4)]{buciumas:patnaik}. 
	This is why we call $\vvp_{\mv}$ the ``$p$-adic basis''. 
	We call $\vvq_{\mv}$ the quantum basis because this basis is more natural to use when relating the module $\VV$ to a quantum affine group as we do in \S\ref{sec:dualitiesA}, or to a quantum symmetric pair as we do in \S\ref{sec:dualitiesBC}. 
	Equation~\eqref{eq:vv:qbasis:pbasis} allows us to easily go from one basis to the other at both the Iwahori and spherical level.  
\end{nrem}

To connect the result we stated above to~\cite[Lemma 7.2]{ggk1}, note that by our assumption we have $v^{-1}\equiv1\pmod{2n}$, we get that the Hilbert symbol $(-1,\varpi)_n = 1$ which makes their $\epsilon=1$. 
Also, note a typo in~\cite[Lemma 7.2]{ggk1}: their $(q-1)$ on the third line should be $(1-q)$.
To connect it to~\cite[Propositions 6.1.6 and 6.2.1]{buciumas:patnaik} note that we use $\psi$ with different conductor, which ``shifts'' the formulas by a $\rhov$. 
Theorem~\ref{thm:isomorphism:av:iwahori} is the key $p$-adic input which allows us to connect the Iwahori and spherical Whittaker modules to the quantum side.

\tpoint{The spherical level}

The spherical Whittaker space $\twsp$ is defined as the space of functions $f \in \Ciota (\tG)$ satisfying 
\begin{equation}
	f(u g k) = \psi(u) f(g) \text{ for } u\in U, g \in \tG, k \in K,
\end{equation}
such that $f$ is supported on finitely many cosets of the form $\mu_nU\pi^{\lv}K$\footnote{The last condition replaces the compact support condition for the Hecke algebra, as $U$ is not compact}. 
Left $(U, \psi)$ equivariance and right $K$ invariance can be used to show that $f\in \twsp$ is supported on cosets $\mu_nU\pi^{\mv}K$ with $\mv \in Y^{++}$ (the argument is the same as in the non-metaplectic setting, and standard).

Let $J_{\mv} \in \twsp$ for $\mv\in Y^{++}$ be the (unique if it exists) function that takes value $1$ on $\varpi^{\mv}$ and is supported on $\mu_n U \pi^{\mv} K$. 
Then $J_{\mv}$ is well defined and the set $\{J_{\mv} \}_{\mv \in Y^{++}}$ forms a basis of $\twsp$ (cf.~\cite[\S6.1]{buciumas:patnaik}). 
Moreover we have that 
\be 
\twsp \cong \twiw \star \ek,
\ee
which together with~\eqref{eq:padic:Iwahori:to:spherical}, Theorem~\ref{thm:isomorphism:av:iwahori} and the correspondence $\mcP(v^{-1}) \ek \mapsto \epsilon$ imply:
\be \label{eq:Wsph:iso:p:combinatorial}
\twsp \cong \VVsph \quad \mbox{ as } \quad \thsp \cong \tHsph \mbox{ modules}.
\ee
The diagram below visualizes the relations between the $p$-adic objects and the algebraic objects: 
\be \label{eq:big-diagram}
\begin{tikzpicture}[
	every node/.style={inner sep=2pt},
	>=Stealth
	]
	\begin{scope}[shift={(1.5,1.5)}]
		\node (A') at (0,0) {$\thiw$};
		\node (B') at (5,0) {$\tHaff$};
		\node (C') at (0,-3) {$\twiw$};
		\node (D') at (5,-3) {$\VV$};
		
		\draw[->] (A') -- node[above] {$\simeq$} (B');
		\draw[->] (A') -- node[left,yshift=+13pt] {$\raisebox{2pt}{$\displaystyle\substack{\star\\[-2pt]\curvearrowright}$}$}
		node[right] {} (C');
		\draw[->] (B') -- node[left] {}
		node[right,yshift=+13pt] {$\raisebox{2pt}{$\displaystyle\substack{\star\\[-2pt]\curvearrowright}$}$} (D');
		\draw[->] (C') -- node[below, xshift=-10pt] {$\simeq$} (D');
	\end{scope}
	
	\fill[white] (1.5,0) circle (.15);
	\fill[white] (5,-1.5) circle (.15);
	
	\begin{scope}
		\node (A) at (0,0) {$\thsp$};
		\node (B) at (5,0) {$\tHsph$};
		\node (C) at (0,-3) {$\twsp$};
		\node (D) at (5,-3) {$\VVsph$};
		
		\draw[->] (A) -- node[above,  xshift=0pt] {$\simeq$} (B);
		\draw[->] (A) -- node[left,yshift=+13pt] {$\raisebox{2pt}{$\displaystyle\substack{\star\\[-2pt]\curvearrowright}$}$}
		(C);
		\draw[->] (B) -- node[left] {}
		node[right,yshift=+13pt] {$\raisebox{2pt}{$\displaystyle\substack{\star\\[-2pt]\curvearrowright}$}$} (D);
		\draw[->] (C) -- node[below, xshift=-10pt] {$\simeq$} (D);
	\end{scope}
	
	\draw[->] (A') -- node[pos=0.4, right, yshift=-4pt, xshift =1pt] {} 
	node[pos=0.6, left, yshift=4pt] {$\ek \star \cdot \star \ek$} 
	(A);
	\draw[->] (B') -- node[pos=0.4, right, yshift=-4pt] {} 
	node[pos=0.6, left, yshift=4pt] {$\epsilon \cdot \epsilon$} 
	(B);
	\draw[->] (C') -- node[pos=0.4, right, yshift=-4pt] {$\star \ek$} 
	node[pos=0.6, left, yshift=4pt] {} 
	(C);
	\draw[->] (D') -- node[pos=0.4, right, yshift=-4pt] {$\epsilon$} 
	node[pos=0.6, left, yshift=4pt] {} 
	(D);
\end{tikzpicture}
\ee

\subsection{Representations of the metaplectic group}
\label{sub:RepG}

\tpoint{Representations of $\tG$}\label{subsub:RepG}
Following~\cite[\S13.2]{mcnamara:principal:series}, we consider the category $\ReptG$ of smooth, complex, anti-genuine left representations of $\tG$. 
Denote by $\ReptGI$ the subcategory of $\ReptG$ consisting of representations generated by their $\Iop$ fixed vectors. 
For $\sigma \in \ReptG$, denote by $\sigmav$ the contragredient representation, it is a genuine left representation of $\tG$.

For $\sigma \in \ReptGI$, the space $\sigma^{\Iop}$ is non-zero; it is a finite dimensional left $\thiw$ module, where the action is given by 
\be
h \cdot v = \int_{\tG} h(g) gv dg \quad \mbox{for } h \in \thiw, v \in \sigma.
\ee
For $\sigmav$ which is a left \emph{genuine} representation, we can define a \emph{right} action of $\thiw$ via 
\be
v \cdot h = \int_{\tG} h(g) g^{-1} v dg \quad \mbox{for } h \in \thiw, v \in \sigma^\vee.
\ee

For $M$ a left $\thiw$ module, let $M^*$ be its dual (as a vector space); it is naturally a \emph{right} $\thiw$ module. 
Using our conventions, we have
\be \label{eq:dualvee:veedual}
(\sigma^{\Iop})^* \cong (\sigmav)^{\Iop}. 
\ee

Let $\Rep \thiw$ denote the category of finite dimensional left modules of $\thiw$. 
The Borel--Casselman functor:
\be 
\FBC: \ReptGI \to \Rep \thiw, \quad V \mapsto V^{\Iop}
\ee 
is an equivalence of categories (see~\cite[\S6]{savin:crelle} and~\cite[Proposition (17.1)]{flicker:kazhdan:ihes}). 
See also~\cite{kaplan:lapid:zou} for generalizations to other blocks.  

\tpoint{Unramified principal series representations}
\label{subsub:ups}
Recall $H = C_{\tA} (\widetilde{\AO})$ from~\S\ref{subsub:splittings}. 
Let $\chi$ be an anti-genuine unramified character of $H$. 
Here unramified means that $\chi$ is trivial on $H \cap K$. 
Such characters will be indexed by elements $\bfs \in \hat{T}_{(\Qs,n)}(\C)$, the complex torus of the dual group $G^\vee_{(\Qs,n)}$.
We write $\chi = \chi_{\bfs}$ when we wish to emphasize the dependence. 

The construction of the unramified principal series follows similarly to the linear case.
Let $i (\chi) := \Ind_{H}^{\tA} \chi$. 
A basis of $i(\chi)$ is indexed by elements in $Y/\tY$ (\cite[\S5]{bbb}).
Inflate $i (\chi)$ from $\tA$ to $\tB $, and let 
\be
I(\chi):= \Ind_{\tB}^{\tG} i(\chi) = \{ f:\tG \to i(\chi) \mid f(bg) = \delta^{1/2}(b) b f(g) \mbox{ for } b \in \tB, g \in \tG \}.
\ee
We note here the following facts from~\cite{savin:crelle}:
\begin{nprop}\label{prop:subquotient:ups}
\begin{enumerate}	
	\item Every irreducible representation in $\ReptGI$ can be realized as a subquotient of $I(\chi)$ for some $\chi$.
	\item Every irreducible subquotient $\sigma$ of $I(\chi)$ satisfies $\sigma^{\Iop} \neq 0$.
\end{enumerate}	
\end{nprop}

For $w\in W$, define $U_w:= U \cap w U^{-}w^{-1} \subset U$.
We may use this to define the intertwining operator
\be \label{eq:def:intertwiner}
A^\chi_w = A_{w} : I(\chi) \to I(w \chi), \quad A_{w} (f)(g) := \int_{U_w} f(\dot w^{-1} u  g)du,
\ee
where the integral is absolutely convergent, and by meromorphic
continuation in general (see~\cite[\S7]{mcnamara:principal:series} for more details).
The intertwining integrals $A_{s_i}$ satisfy the braid relations (corresponding to the simple reflections $s_{i} \in W$); moreover, we have that if $w = s_{i_1}\cdots s_{i_k}$ is reduced, then $A_{w}= A_{s_{i_1}} \cdots A_{s_{i_k}}$ (\cite[Proposition 4.1]{mcnamara:cs}). 
Moreover we have the unitarity condition
\be
A_{s_i}^{s_i \chi} \circ A_{s_i}^\chi = c_{s_i} (\chi) c_{s_i} (s_i \chi), \quad \mbox{where } \quad 
c_{s_i}(\chi) := \frac{1-v \chi(\varpi^{n(\av_i)\av_i})}{1-\chi(\varpi^{n(\av_i)\av_i})}. 
\ee

\tpoint{Whittaker functionals and coinvariants}
\label{subsub:whittaker:coinvariants}  
Define the  following functors $\ReptG \to \Vect$:
\be
\Wh (\sigma) := \Hom_{U} (\sigma, \psi^{-1}), \quad 
\sigma_{U,\psi^{-1}} := \sigma / \langle u v - \psi^{-1}(u) v \mid u \in U, v\in \sigma \rangle.   
\ee
We call the former functor the Whittaker functor; the space $\Wh (\sigma)$ consists of Whittaker functionals on $\sigma$.
We call the latter functor taking Whittaker coinvariants. 
Their definitions imply 
\be \label{eq:Wh:Upsi:dual}
\Wh (\sigma) = (\sigma_{U,\psi^{-1}})^*.
\ee

Define the Gelfand--Graev representation of $\tG$ to be $\mcW := \cind_{\mun U}^{\tG} (\iota \times \psi)$ i.e.
\be
\mcW =
\{ f : \tG \to \C, f \mbox{ smooth}, \,\, f(\zeta u g) = \iota(\zeta) \psi(u) f(g),\,\, \supp(f) \mbox{ compact mod } U\},
\ee
where $\tG$ acts by right translation. 
Then $\mcW$ is a genuine representation, so we may define a right $\thiw$ action on $\mcW^{\Iop}$ and we get (by definition)
\be
\twiw \cong \mcW^{\Iop} \mbox{ as right } \thiw \mbox{ modules}. 
\ee

\begin{nprop}\label{prop:functor:equiv:padic}
	Let $\sigma \in \ReptGI$.
	We have the following isomorphism, natural in $\sigma$:
	\be
	\Wh(\sigma) \xrightarrow{\hspace{0.3em} \sim \hspace{0.3em}} 
	\Hom_{\thiw}(\twiw, (\sigma^{\Iop})^*) \cong 
	( \twiw \otimes_{\thiw} \sigma^{\Iop} )^*,
	\ee
	which implies the following dual isomorphism:
	\be
	\sigma_{U, \psi^{-1}} \cong \twiw \otimes_{\thiw} \sigma^{\Iop}.
	\ee  
\end{nprop}
\begin{proof}
We have $\Hom_{\tG} (\mcV, \sigmav) \cong \Hom_{\tG} (\sigma, \mcV^\vee)$ where $\mcW^\vee = \Ind_{\mun U}^{\tG} (\iota^{-1} \times \psi^{-1})$, which means that we get, by applying Frobenius reciprocity (see~\cite[Thm. 2.28]{bernstein:zelevinsky:surv})
\be 
\Hom_{\tG} (\mcW, \sigmav) \cong \Hom_{\tG} (\sigma, \mcW^\vee) \cong 
\Hom_{\mun U} (\sigma, \iota^{-1} \times \psi^{-1}) \cong \Wh (\sigma). 
\ee

Secondly, we have that the natural restriction map 
\be
\Hom_{\tG} (\mcW, \sigmav) \to \Hom_{\thiw} (\mcV^{\Iop}, (\sigmav)^{\Iop})
\ee
is injective, which follows from the fact that $\sigma^\vee$ is generated by $\sigma^{\Iop}$.
Note that here we are not using the fact that $\mcV \in \ReptGI$ (which is not true). 
By the above and~\eqref{eq:dualvee:veedual} we get an injective map
\be
\label{eq:Wh:Hom:inj}
\Wh(\sigma)  \to
\Hom_{\thiw}(\twiw, (\sigma^{\Iop})^*)
\ee
To show that the map is an isomorphism, we may first compute the dimensions of both objects for $\sigma = I(\chi)$ a principal series representation.
We obtain $\mid Y / \tY \mid$ in both cases. 
The first case follows from the fact that $I(\chi)^{\Iop}$ is isomorphic to the regular left $H$ modules as $H$ modules, where $H \subset \thiw$ is the finite Hecke algebra. 
For the second case see~\cite[Th. 6.2]{mcnamara:cs}). 

Now, both functors in~\eqref{eq:Wh:Hom:inj} are exact (see~\cite{bernstein:zelevinsky:surv}), and by using both parts of Proposition~\ref{prop:subquotient:ups}, we may conclude that~\eqref{eq:Wh:Hom:inj} is an isomorphism for all irreducibles in $\ReptGI$, and by additivity for all representations in $\ReptGI$. 
\end{proof}

\tpoint{Intertwiners and Whittaker coinvariants}

There is an isomorphism~\cite[Theorem 6.2]{mcnamara:cs}
\be \label{eq:iso:ichi:Wh}
i(\chi)^* \cong \Wh(I(\chi)) \quad \mbox{ and dual to this } \quad
I(\chi)_{U,\psi^{-1}} \cong i(\chi). 
\ee
The intertwining integral $A_w : I(\chi) \to I(w\chi)$ defined in~\eqref{eq:def:intertwiner} induces maps
\be
A_w : \Wh(w\chi) \to \Wh(\chi), \quad A_w : I(\chi)_{U, \psi^{-1}} \to I(w\chi)_{U, \psi^{-1}}. 
\ee
The set $\{\mv \mid \mv \in Y / \tY\}$ indexes a basis of $i(\chi)$, which then can be used to index the corresponding basis of $I(\chi)_{U, \psi^{-1}}$; we denote that basis $W_{\mv} := W_{\mv}^\chi$ (see~\cite[\S6]{mcnamara:principal:series} for a precise definition of the basis).
The map $A_w: I(\chi)_{U, \psi^{-1}} \to I(w\chi)_{U, \psi^{-1}}$ is determined by the following structure constants:
\be \label{eq:Asi:Whittaker}
A_w W^{\chi}_{\mv} = \sum_{\lv \in Y /\tY} \tau_{\mv, \lv} W^{w\chi}_{\lv},
\ee
where the constants $\tau_{\mv, \lv}$ depend on $w$ and $\chi$. 
McNamara proves a precise formula for the structure constants when $w=s_i$.
Let $\lceil x \rceil$ denote the smallest integer that is greater than or equal to $x$.
\begin{nprop}\label{actions:Asi:whit}
We have 
$A_{s_i} W^{\chi}_{\mv} = \tau^{(1)}_{\mv, \mv} W^{s_i\chi}_{\mv} + \tau^{(2)}_{\mv, s_i\mv} W^{s_i\chi}_{s_i \mv}$ where
\be 
\tau^{(1)}_{\mv,\mv} = 
(1-v) \frac{\bfs^{n(\av_i)\av_i 
\left\lceil \frac{\Bs(\mv,\av_i)/\Qs(\av_i)+1}{n(\av_i)} \right\rceil }}{1- {\bfs}^{n(\av_i)\av_i}} 
\quad \mbox{ and } \quad 
\tau^{(2)}_{\mv, s_i\mv} = v \bg_{\Bs(\mv,\av_i)}. 
\ee
\end{nprop} 
\noindent 
In particular, if $s_i \mv = \mv$, then 
$\tau_{\mv, \mv} = \tau^{(1)}_{\mv, \mv}  + \tau^{(2)}_{\mv, \mv}$.
Note that in~\cite[Theorem 13.1]{mcnamara:cs} McNamara computes the coefficients for $\bar{T}_{s_i}$ which is a renormalized version of our $A_{s_i}$ (\cf~\cite[equation before (4.1)]{mcnamara:cs}). 
This is why our denominators and the one in $\loccit$ are not equal.

\begin{proof}
This is essentially~\cite[Theorem 13.1]{mcnamara:cs}, with two minor differences. 
First, McNamara works with additive character $\psi$ of conductor $\O$, while we use character of conductor $\pi \O$ in this paper. 
The proof stays the same, but one has to shift the basis of the Whittaker space by a $\rhov$ (so for example McNamara has $\tau_{\mv, s_i\mv + \av_i} \neq 0$, while we have $\tau_{\mv, s_i\mv} \neq 0$).
Secondly, McNamara computes the map $A_{s_i} : \Wh(s_i\chi) \to \Wh(\chi)$, from which one can easily deduce our formula using~\eqref{eq:Wh:Upsi:dual} (\cf~\cite[(17), (22)]{bbb}).  
\end{proof}

\section{Hecke algebras, quantum groups and quantum symmetric pairs}
\label{sec:quantum}

Let $\Cq := \C[q,q^{-1}]S^{-1}$ for an indeterminate $q$, where $S$ is generated by $q-q^{-1}$ and quantum integers $[a]_q = (q^{a}-q^{-a})/(q-q^{-1})$.
We can then specialize $q$ to any non-zero complex number that is not a root of unity.  

\subsection{Schur--Weyl type dualities in type A}
\label{subsec:aha}

\tpoint{Type A affine Hecke algebra}
\label{subsub:aHa:A}
Let $\WA$ be the finite Weyl group of type A with generators $s_i, 1 \leq i \leq r-1$. 
Then $\WA \cong W_{\mcDA}$ via the isomorphism $s_i \mapsto s_{r-i}$ (see \S\ref{subsub:rootdatumA} and Remark~\ref{norem:WmcD:WA:WC}).

Set indeterminates $x_i$ for $1 \leq i \leq r$.  
Define $\HaffA = \HaffA(r)$ to be the $\Cq$ algebra with generators $T_i$ for $1 \leq i \leq r-1$ and $x_i^{\pm 1}$ for $1 \leq i \leq r$ and relations
\be 
\label{eq:quadratic:braid:HaffA}
(T_i-q^{-1})(T_i+q)=0, \quad T_i T_{i+1} T_i = T_{i+1} T_{i} T_{i+1}, \quad  T_i T_j= T_j T_i \mbox{ when } |i-j|>1, \\
\label{eq:Bernstein:HaffA}
x_i x_i^{-1}=1=x_i^{-1}x_i, \quad x_i x_j=x_jx_i, \quad T_i x_i T_i =  x_{i+1}, \quad T_i x_j = x_j T_i \mbox{ when }j \not\in\{i, i+1\}.
\ee
Define $T_w:=T_{i_1}\cdots T_{i_k}$ for a reduced expression $w= s_{i_1}\cdots s_{i_k} \in \WA$ as standard. 
Then $\HaffA$ has basis $T_w x^{\mv}$ for $w \in \WA=S_r, \mv \in \ZZ^r$, where we write $x^{\mv} = x_1^{\mv_1}x_2^{\mv_2}\cdots x_r^{\mv_r}$ for $\mv \in\Z^r$. 
The finite Hecke algebra $\HA$ is the subalgebra of $\HaffA$ spanned by $T_w, w\in \WA$.

\begin{nrem}
We are working with the conventions in~\cite{flllww:duality}. 
The Hecke algebra $\HaffA$ is the subalgebra of the three parameter algebra in~\cite[\S2.3]{flllww:duality} obtained by discarding the generator $T_0$.
\end{nrem}

\tpoint{The quantum group}\label{subsub:QG:def:A}
Fix a positive integer $m$. 
The quantum group $\Uqgl$\footnote{if $m=2$ or $m=1$, one needs special definitions, see~\cite[\S1.1]{kashiwara:miwa:stern} for more details} is the associative unital algebra over $\Cq$ generated by 
\be
E_i, F_i \quad (0 \leq i \leq m-1) \quad \mbox{and} \quad D_a^{\pm 1} \quad (0 \leq a \leq m),
\ee
subject to the following quantum Cartan relations for $0 \leq i, j, a, b \leq m-1$:
\be 
\begin{split}
D_a D_b = D_b D_a, \quad D_a D_a^{-1} = 1 = D_a^{-1} D_a, \quad D_m=D_0, \\
D_a E_jD_a^{-1} = q^{\delta_{aj}-\delta_{a-1,j}}E_j, \quad
D_a F_jD_a^{-1} = q^{-\delta_{aj}+\delta_{a-1,j}}F_j,\\
E_i F_j-F_jE_i = \delta_{ij} \frac{K_i - K_i^{-1}}{q-q^{-1}}, \quad \mbox{where} \quad K_{i}:=D_iD_{i+1}^{-1},
\end{split}
\ee
where $\delta_{a,b} = 1$ if $a \equiv b \pmod{m}$ and $0$ else, as well as quantum Serre relations 
\be 
\begin{aligned}
E_i^{2}E_j + E_jE_i^{2} = (q + q^{-1})E_iE_jE_i, \quad \mbox{if } i-j \equiv \pm1 \pmod{m},\\
F_i^{2}F_j + F_jF_i^{2} = (q + q^{-1})F_iF_jF_i, \quad \mbox{if }  i-j \equiv \pm1 \pmod{m},\\
E_iE_j=E_jE_i, \quad F_iF_j=F_jF_i, \quad \mbox{if }  i-j \not\equiv \pm 1 \pmod{m}.
\end{aligned}
\ee 

The quantum group $\Uqsl$ is the subalgebra of $\Uqgl$ generated by $E_i, F_i, K_i$. 
We have a finite subalgebra $\Uqglfin \subset \Uqgl$ generated by $E_i, F_i$ with $i \neq 0$ and all $D_j$ and similarly for $\Uqslfin \subset \Uqsl$. 
The quantum group $\Uqgl$ is a Hopf algebra with comultiplication
\be 
\label{eq:Uq:comultiplication}
\begin{aligned}
&\Delta(E_i) = E_i \otimes K_i^{-1} + 1 \otimes E_i, \\
&\Delta(F_i) = K_i \otimes F_i + F_i \otimes 1, \quad 
\Delta(D_a) = D_a \otimes D_a,
\end{aligned}
\ee
and antipode $S$ for which we will not need an explicit expression.

\tpoint{The module $\Vmz$}
\label{subsub:Vmz:even}
There is a standard action of $\WA$ on $\Z^r$ where $s_i$ permutes the $i$ and $i+1$ components. 
We define the module $\Vmz$ after~\cite[\S2.2]{flllww:duality}\footnote{Our $m$ is the $n$ in~\cite{flllww:duality}, our $r$ is unrelated to the $r$ in~\cite{flllww:duality}; $\loccit$ work with $m$ even, but for type A theory, we do not need to impose this restriction}. 
Consider the vector space $\Vmz$ with basis $\{w_j\}_{j\in \Z}$ or alternatively with basis $\{z^k v_{i}\}_{k \in \Z, 0 \leq i \leq m-1}$.
The correspondence between the two basis is 
\be \label{eq:w:tozv:correspondence}
z^k v_i \mapsto w_{i+km}.
\ee 
We abuse notation and write $z^k w_{j} = w_{j+mk}$. 
There is an action of $\Uqgl$ on $\Vmz$~\cite[(2.1.1)]{flllww:duality}:
\be 
\label{eq:Uq:action:w}
E_i w_{j+1} = 
\begin{cases}
	w_j, & \text{if } j\equiv i (m)\\
	0, & \text{else}
\end{cases}, \quad 
F_i w_{j} = 
\begin{cases}
w_{j+1}, & \text{if } j\equiv i(m)\\
0, & \text{else}
\end{cases}, \quad 
D_a w_{j} = 
\begin{cases}
	qw_j, & \text{if } j\equiv a(m)\\
	w_j, & \text{else}
\end{cases}
\ee
or alternatively, in the second basis, as
\be
\label{eq:Uq:action:v}
D_a(z^k v_j) = q^{\delta_{a,j} } z^k v_j,\quad 
E_i(z^k v_j) = \delta_{i,j-1} z^{k-\delta_{j,0}} v_{j-1}, \quad
F_i(z^k v_j) = \delta_{i,j} z^{k+\delta_{j,m-1}} v_{j+1},
\ee
where again, $\delta_{a,b}$ is taken$\pmod{m}$, as well as the coefficients of $v_i$ (so $E_{m-1}v_0 = z^{-1}v_{m-1} = w_{-1}$). 
Since $\Uqgl$ is a a Hopf algebra, it acts on 
\be\label{eq:def:Vnzd} 
\Vmzr := V_m(z_1) \otimes \cdots \otimes V_m(z_r),
\ee 
where we are using $z_1, \cdots,z_r$ to distinguish copies of $\Vmz$ in the tensor product.
The module $\Vmzr$ has basis $w_{\bfj} := w_{j_{1}} \otimes \cdots \otimes w_{j_r}$ for $\bfj \in \Z^{r}$, or alternatively basis 
\be 
\bfz^{\bfk}v_{\bfi} := z_1^{k_1}v_{i_1} \otimes \cdots \otimes z_r^{k_r}v_{i_r} = z_1^{k_1} \cdots z_r^{k_r} v_{i_1}\otimes \cdots \otimes v_{i_r}
\mbox{ for }\bfk \in \Z^r, \bfi\in [0,m-1]^r,
\ee 
where $[0,m-1]= \{0, \cdots, m-1\}$.

\tpoint{Double commuting action}
Recall the algebra $\HaffA$ defined in \S\ref{subsub:aHa:A}. 
For $j \in \ZZ$ we write $\ulj$ for its representative modulo $m$ such that $0 \leq \ulj <m$; we write $\ulbfj = (\ulj_1,\cdots, \ulj_r)$. 
Define the box
\be 
\boxA := \{ \bfj \in \Z^r \mid 0 \leq \bfj_i \leq m-1 \}.
\ee
For $w_{\bfj}$ a basis element of $\Vmzr$, write $w_{\bfj}= w_{\ulbfj} z^{\bfk}$ for $\ulbfj \in\boxA$ (so this last equation is essentially a definition of $\bfk = \bfk(w_{\bfj})$).
Define, following~\cite[\S2.4, (2.4.1), (2.4.2)]{flllww:duality}:
\be 
\label{eq:HaffA:action:T}
w_{\bfj} \cdot T_i &=& 
\begin{cases}
	w_{\bfj \cdot s_i} + (q^{-1}-q)w_{\ulbfj} \frac{z_i(z^{\bfk \cdot s_i} - z^{\bfk})}{z_{i+1}-z_i}, & \text{ if }\quad  \ulj_{i+1}>\ulj_{i},\\
	q^{-1} w_{\ulbfj} z^{\bfk \cdot s_i} + (q^{-1}-q)w_{\ulbfj} \frac{z_i(z^{\bfk \cdot s_i} - z^{\bfk})}{z_{i+1}-z_i} , 
	& \text{ if } \quad \ulj_{i+1} = \ulj_{i},\\
	w_{\bfj \cdot s_i} + (q^{-1}-q)w_{\ulbfj} \frac{z_{i+1}z^{\bfk \cdot s_i}-z_i z^{\bfk}}{z_{i+1}-z_i},
	& \text{ if } \quad \ulj_{i+1} < \ulj_{i}, 
\end{cases} \\
\label{eq:HaffA:action:x}
w_{\bfj} \cdot x_i &=& z_i^{-1} w_{\bfj}.
\ee
Equation~\eqref{eq:HaffA:action:T} reduces to the following equation if $\bfj\in \boxA \iff z^{\bfk}=1$:
\be 
\label{eq:HaffA:action:T:box}
w_{\bfj} \cdot T_i &=& 
\begin{cases}
	w_{\bfj \cdot s_i}, & \text{ if }\quad  \ulj_{i+1}>\ulj_{i},\\
	q^{-1} w_{\ulbfj} , 
	& \text{ if } \quad \ulj_{i+1} = \ulj_{i},\\
	w_{\bfj \cdot s_i} + (q^{-1}-q)w_{\ulbfj},
	& \text{ if } \quad \ulj_{i+1} < \ulj_{i}.
\end{cases} 
\ee

\begin{nprop}
	\label{prop:double:comm:A}
	\begin{enumerate}[label=(\arabic*)]
		\item The assignments in~\eqref{eq:HaffA:action:T},~\eqref{eq:HaffA:action:x} induce a right action of $\HaffA$ on $\Vmzr$.
		\item The right action of $\HaffA$ and the left action of $\Uqgl$ on $\Vmzr$ commute, which induces a map $\Psi: \Uqgl \to \End_{\HaffA} \Vmzr$.
		\item The following double commutant property holds;
		\be
		\End_{\Uqgl} (\Vmzr) \cong \left({\HaffA}\right)^{op}, \quad \Psi (\Uqgl) \cong  \End_{\HaffA} (\Vmzr),
		\ee
		where for the first isomorphism we impose the condition $m\geq r$ and for the second $m > r$.
	\end{enumerate}
\end{nprop}
\begin{proof}
The first two are standard results, which are known from~\cite{kashiwara:miwa:stern} (see \S\ref{subsub:kms:flllww} for details on how to relate the conventions in~\cite{flllww:duality} to those in~\cite{kashiwara:miwa:stern}).
The third result is~\cite[Theorem 3.8.1]{deng:du:fu}.
\end{proof}

\begin{nrem}
The action in~\eqref{eq:HaffA:action:T:box} depends only on the relative order of the residues $j_i, j_{i+1}$; in other words we may shift the box $\boxA$ by a factor of $(1,\cdots, 1)$. 
In particular, if $n=2d+1$, the action stays the same if we impose $\bfj \in \boxC = [-d,d]^r$ instead of $\bfj \in \boxA$.
\end{nrem}

\tpoint{The quantum affine Schur algebra}
\label{subsub:qasa:A}
Motivated by the result above, define the type A \emph{quantum affine Schur algebra}:
\be
\SmrA := \End_{\HaffA} \Vmzr.
\ee
Proposition~\ref{prop:double:comm:A}(3) implies that if $m>r$, we have a surjective algebra homomorphism
\be \label{eq:map:qag:qasa}
\Psi : \Uqgl \to \SmrA.
\ee

\begin{nrem}
	\label{rem:qasa:A:properties}
Following~\cite[\S1.1]{deng:du:fu}, define $\Theta_{\Delta}(m,r)$  to be the set of matrices $(a_{ij})_{i, j \in \Z}$ such that $a_{ij} \in \N$, $a_{i+m, j+m} =a_{i,j}$ and  $\sum_{1\leq i\leq m,j\in \Z } =d$.
Then the algebra $\SmrA$ has standard basis $e_A$ indexed by $A \in \Theta_{\Delta} (m,r)$~\cite[Definition 3.1.1]{deng:du:fu} for which an algorithm for multiplication is understood (see~\cite[\S3.5]{lai:luo:jlms}). 
It also has a BLM type basis $f_A$~\cite[Proposition 5.9]{flllw:memoirs2} whose multiplication coefficients satisfy positivity properties and which satisfies a stabilization property as $r\to \infty$ useful to construct the dotted quantum affine $\mathfrak{gl}_n$ (see~\cite[\S6]{du:fu:imrn}).
\end{nrem}

\tpoint{Intertwiners and the R-matrix}
\label{subsub:intertwiners:Rmatrices}
Let us now introduce the $R$-matrix $R \in \End (V_m(z)^{\otimes 2})$:
\be \label{eq:def:Rmatrix:z}
R : z_1^{k_1}z_2^{k_2} v_{i_1} \otimes v_{i_2} \mapsto 
\begin{cases}
	(q z_2 - q^{-1}z_1) 
	z_1^{k_1}z_2^{k_2} v_{i_1} \otimes v_{i_2}, & \text{ if }\quad  i_1=i_2,\\
	(z_2-z_1) z_1^{k_1}z_2^{k_2} v_{i_1} \otimes v_{i_2} + 
	z_1(q-q^{-1}) z_1^{k_1}z_2^{k_2} v_{i_2} \otimes v_{i_1}, 
	& \text{ if } \quad i_1>i_2,\\
	(z_2-z_1) z_1^{k_1}z_2^{k_2} v_{i_1} \otimes v_{i_2} +
	z_2(q-q^{-1}) 
	z_1^{k_1}z_2^{k_2} v_{i_2} \otimes v_{i_1}, & \text{ if } \quad i_1<i_2. 
\end{cases} 
\ee
Define $R_{i,i+1} \in \End (\Vmzr)$ to be the map that acts as $R$ on the $i$ and $i+1$ components of $\Vmzr$ and as the identity everywhere else. 
Let $P:V_m(z_1)\otimes V_{m}(z_2) \to V_{m}(z_2) \otimes V_m(z_1)$ be the flip map $P : z_1^{k_1} z_2^{k_2} v_{i_1} \otimes v_{i_2} \mapsto z_1^{k_2} z_2^{k_1}  v_{i_2} \otimes v_{i_1}$, and define $P_{i,i+1}$ similarly.
Define
\be \label{eq:Si:Ti}
S_i := T_i (x_i^{-1}-x_{i+1}^{-1}) + (q-q^{-1}) x_i^{-1} \in \HaffA.
\ee

\begin{nlem}\label{lem:int:Rmatrix:A}
	\begin{enumerate}[label=(\arabic*)]
		\item The map $P R$ is a $\Uqgl$ homomorphism.
		\item We have the following relation in $\End (\Vmzr)$:
		\be\label{eq:Si:Ri}
		S_i = P_{i,i+1} R_{i,i+1}.
		\ee
	\end{enumerate}
\end{nlem}
The proof of $(1)$ is a simple computation showing that $P R$ commutes with the action of the generators of $\Uqgl$ on $V_m(z)^{\otimes 2}$ given via \eqref{eq:Uq:comultiplication} and \eqref{eq:Uq:action:v}.
The proof of (2) is another computation comparing~\eqref{eq:def:Rmatrix:z} and~\eqref{eq:HaffA:action:T} via~\eqref{eq:Si:Ri} (see~\cite[\S2.2]{bbbg:cmp} for a related result). 

\begin{nrem}
	The map $R$ can be realized as (a normalized version of) the action of the universal R-matrix of $\Uqgl$ on the space $V_m(z)^{\otimes 2}$. 
	This was first computed by Jimbo~\cite{jimbo:lmp} (in a slightly different setting, working with finite dimensional evaluation modules).
\end{nrem}

We call $S_{i}$ the intertwiner associated to the simple reflection $s_i$. 
In $\HaffA$ we have $S_{i} x^{\mv} = x^{\mv s_i} S_{i}$.

\tpoint{Connecting KMS to FLLLWW}
\label{subsub:kms:flllww}

The Hecke algebra $\HaffA$ and its module $\Vmzr$ are the same objects appearing in~\cite[\S1.2]{kashiwara:miwa:stern}. 
The connection goes as follows: we have $q_{KMS} = q^{-1}$, 
\be
T_i^{KMS} = -q^{-1} T_i^{-1}, \quad y_j^{KMS}=x_j^{-1}, \quad z_i^{KMS}=z_i^{-1}.
\ee
For the quantum group, we have the correspondence $E_i^{KMS}=E_i, F_i^{KMS}=F_i, K_i^{KMS}=K_i^{-1}$. 

On the space $V_m(z)$, the correspondence is given by taking $z_i^{KMS} = z_i^{-1}$ 
and relabelling the KMS basis $v^{KMS}_i, i \in [1,m]$ to $v_i, i\in [0, m-1]$.

\tpoint{The quantum Fock space}
\label{subsub:qFock:space:A}

Define the (quasi-)idempotent attached to the sign character 
\be \label{eq:def:Ar}
A^{(r)} := \sum_{w\in W} (-q)^{\ell(w)} T_w.
\ee  
It satisfies $T_i A^{(r)} = A^{(r)} T_i = -q A^{(r)}$.
Set 
\be
\FqA :=\Vmzr \Ar =  \Vmzr / \ker \Ar, \quad  \HsphA := \Ar \HaffA \Ar. 
\ee
The element $\Ar$ is a quasi-idempotent, meaning that up to a renormalization, it squares to itself, so $\HsphA$ is a subalgebra of $\HaffA$.
The algebra $\HsphA$ has (standard) basis $\Ar x^{\bfj} \Ar$ for $\bfj \in P^+:= \{ \bfj \in \Z^r \mid j_{i \geq j_{i+1}} \}$. 
It also has a ``dual'' basis $c_{\bfj}$ given by the preimage of the irreducible $L_{\bfj}$ in $\Rep \mathfrak{gl}_r(\C)$ under the isomorphism $\HsphA \cong \C[\Rep \mathfrak{gl}_r(\C)]$.

Denote by $[w_{\bfj}]$ the image of $w_{\bfj}$ in $\FqA$ and let $P^{++} := \{ \bfj \in \Z^r \mid j_{i > j_{i+1}} \}$.
\begin{nprop}\label{prop:qFockspace:A}
	\begin{enumerate}[label=(\arabic*)]
	\item The space $\ker \Ar$ is an $\Uqgl$ submodule of $\Vmzr$; as such $\FqA$ is endowed with the structure of an $\Uqgl$ module.
	\item The algebra $\HsphA$ maps $\ker \Ar$ to $\{0\}$; as such $\FqA$ is a right $\HsphA$ module.  
	\item 	The set $\{ [w_{\bfj}] \mid \bfj \in P^{++} \}$ forms a basis of $\FqA$. 
	\item The following relations hold in $\FqA$:
	\be 
	\label{eq:FockA:relations:one}
	[w_{\bfj}] + [w_{\bfj \cdot s_i}]=0 & &\mbox{ if } \bfj_i \equiv \bfj_{i+1}\pmod{m} \\ 
	\label{eq:FockA:relations:two}
	\mbox{} 
	[w_{\bfj}]+q^{-1}[w_{\bfj \cdot s_i}] + 
	[w_{\bfj \cdot s_i-l\av_i}] + q^{-1}[w_{\bfj+l \av_i}]=0 
	& &\mbox{ if } \bfj_{i+1} - \bfj_{i} \equiv l \pmod{m}, \,\, 0<l<m.
	\ee
	\end{enumerate}
\end{nprop}
\noindent The results of the proposition are proved in~\cite[\S1.3]{kashiwara:miwa:stern} and can be translated to our setting via~\S\ref{subsub:kms:flllww}.
In particular, part $(3)$ is~\cite[Proposition 1.3]{kashiwara:miwa:stern} and part $(4)$ is (41), (42) in $\loccit$ 

We note here that if $\bfj \cdot s_i = \bfj$ for simple reflection $s_i$, then $[w_{\bfj}]=0$. 
If $\bfj \cdot w = \bfj$ for $w\in W$, it does not always imply $[w_{\bfj}]=0$; for example, if we take $r=3, m=2$, then one can compute $[w_{(0,3,0)}] = (q^{-2}-1)[w_{(2,1,0)}] \neq 0$.

The relations~\eqref{eq:FockA:relations:one},\eqref{eq:FockA:relations:two} are useful in understanding the action of the spherical Hecke algebra on $\FqA$, as we may use the ``straightening relations'' to rewrite any element $[w_{\bfj}]$ in terms of the basis.  

\begin{nrem}
	We call $\FqA$ the (type A) Fock space.
	It is the Fock space for \emph{finite} rank $r$, not the rank $r \to \infty$ one, which is the main object of study in~\cite{kashiwara:miwa:stern}.
	It is a level $0$ $\Uqgl$ module, not level $1$.
\end{nrem}

\tpoint{Quantum Fock space and canonical basis}
\label{subsub:qFockspace:canonical:basis}
We follow~\cite{leclerc:thibon} in this paragraph (see also~\cite{leclerc:thibon:imrn}). 
Our Fock space $\FqA$ is denoted $\mathcal{F}_r$ in~\cite{leclerc:thibon} (compare Proposition~\ref{prop:qFockspace:A} to~\cite[Proposition 5.9]{leclerc:thibon}).
Define a semi-linear bar involution $\overline{\phantom{a}}: \FqA \to \FqA$ (\cf~\cite[Proposition 5.7]{leclerc:thibon}) 
\be
\overline{q} = q^{-1}, \quad \mbox{and} \quad
\overline{[w_{\bfj}]} = (-1)^{\ell(w_0)} q^{\ell(w_0) - \ell(w_{0,\nu})} [w_{w_0 \bfj}],
\ee
where $w_{0,\nu}$ is the longest Weyl group element in the stabilizer of $\bfj + \rhov$.
Here we use $\rhov = (r-1, \cdots, 0)$.
Then the involution on $\FqA$ is compatible with the involution on $\HsphA$ induced from the bar involution on $\HaffA$, namely we have 
\be
\overline{x v} = \overline{x} \cdot \overline{v} \quad \mbox{ for any } \quad x \in \HsphA, v \in \FqA.
\ee
Leclerc and Thibon~\cite[Theorem 5.11]{leclerc:thibon} show there exists a unique canonical basis $G_{\bfj}$ of $\FqA$ that is $ \overline{\phantom{a}}$ invariant and in the expansion 
\be \label{eq:expansion:G:w}
G_{\bfj} = \sum_{\bfi} p_{\bfj, \bfi} [w_{\bfi}],
\ee
the coefficients $p_{\bfj, \bfi} \in q^{-1}\Z[q^{-1}]$.
The basis $G_{\bfj}$ has two important properties the first of which is the tensor product theorem~\cite[Theorem 6.6]{leclerc:thibon}. 
For $\bfj \in P^+$ write $\bfj = \bfj^{0} + m \bfj^{1}$ such that $\bfj^{0}$ is $m$-restricted, i.e. $0 \leq j^{0}_{i} - j^{0}_{i+1} < m$.
Then
\be
G_{\bfj^{0}+\rhov} \cdot c_{\bfj^{1}} = G_{\bfj +\rhov},
\ee 
where $c_{\bfj}$ is the ``canonical'' basis of $\HsphA$ (the element $c_{\bfj}$ corresponds to the irreducible $V_{\bfj} \in \Rep U(\mathfrak{gl}_r)$).
Moreover by~\cite[Theorem 5.12]{leclerc:thibon} (based on~\cite{varagnolo:vasserot}), the coefficients in the expansion~\eqref{eq:expansion:G:w} are the parabolic Kazhdan--Lusztig polynomials appearing in Lusztig's conjecture relating irreducibles to standards in $\Rep U_{\zeta} (\mathfrak{gl}_r)$, for $\zeta$ a primitive $2m$ root of unity.  

\tpoint{Finite dimensional representations of $\Uqsl$}
\label{subsub:rep:uqsl:fd}
Let $\RepUqsl$ denote the category of finite dimensional $\Uqsl$ modules of type $\mathbf{1}$ (see~\cite[\S12.2B]{chari:pressley:qg} for definition and properties).

Let $\ReplUqsl$ denote the full subcategory of $\RepUqsl$ consisting of representations of degree $l$ (see $\loccit$). 
The irreducible representations in this category, when viewed as $\Uqslfin$ representations, appear as (not necessarily irreducible) subrepresentations of $V_m^{\otimes l}$. 
Here, $V$ denotes the defining, $m$-dimensional, $\Uqslfin$ representation.
One should not confuse the degree with central level of a representation; the evaluation representations here have central level $0$.

Fix a non-zero complex number $u \in \C^*$.
A basic example of object in $\RepUqsl$ is the evaluation representation $V_m(u)$ with basis $\{ v_i \}_{0 \leq i \leq m-1}$.
The action is basically the same as the one in~\eqref{eq:Uq:action:v}, but one replaces the indeterminate $z$ with the complex number $u$. 
In fact we have that $V_m(u)\cong V_m(z) / (z-u)V_m(z)$. 

As $\Uqsl$ is a Hopf algebra, the tensor product $V_m(u_1)\otimes \cdots \otimes V_m(u_r)$ is a (degree $r$) $\Uqsl$ representation.
Every irreducible $V \in \RepUqsl$ is isomorphic to a subquotient of a tensor product of evaluation representations~\cite[Corollary 12.2.13]{chari:pressley:qg}.

\tpoint{Chari--Pressley duality}
\label{subsub:FSWA}
Let $\Rep \HaffA$ denote the category of \emph{left} finite dimensional modules of $\HaffA$.
There is an embedding $\HaffA (r_1) \otimes \HaffA (r_2) \hookrightarrow \HaffA (r_1+r_2)$ which can be used to define $\Ind_{\HaffA (r_1) \otimes \HaffA (r_2)}^{\HaffA (r_1+r_2)} M_1 \otimes M_2$ for $M_i \in \Rep \HaffA(r_i)$. 

Let $\bfu=(u_1,\cdots,u_r) \in (\C^*)^r$.
We have that $\HaffA(1) \cong \C[x^{\pm 1}]$. 
We can define $M_{u_i}$ to be the one dimensional module of $\HaffA(1)$ on which $x$ acts by multiplication by $u_i$.  
Define 
\be \label{eq:def:Mu:A}
M_{\bfu} := \Ind_{\HaffA(1) \otimes \cdots \otimes \HaffA(1)}^{\HaffA(r)} M_{u_1} \otimes \cdots \otimes M_{u_r} \cong \HaffA \otimes_{\C[x_1^{\pm},\cdots,x_r^{\pm1}]} \C_{\bfu},
\ee
where $\C_{\bfu}$ is the one dimensional module of ${\C[x_1^{\pm},\cdots,x_r^{\pm1}]}$ where $x_i$ acts by multiplication by $u_i$.
Then $M_{\bfu}$ is a finite dimensional $\HaffA(r)$ module of dimension $r!$. 
The action of $\HaffA(r)$ on it can be made precise, see, for example,~\cites{reeder, casselman:spherical}.
Consider the functor
\be \label{eq:def:SWaffine}
\FSWA :\Rep \HaffA \to \Rep \Uqsl, \quad  
\FSWA: M \mapsto \Vmzr \otimes_{\HaffA} M. 
\ee
The functor was introduced and studied in~\cite{chari:pressley:duality} in a slightly different formulation. 
See~\cite[\S3,\S4.2]{deng:du:fu} for the present formulation and connection to~\cite{chari:pressley:duality}.
The following is proved in~\cite{chari:pressley:duality}:
\begin{nprop}
The functor $\FSWA$ has the following properties:
\begin{enumerate}[label=(\arabic*)]
	\item $\FSWA$ is exact.
	\item $\FSWA$ maps induction of Hecke modules to tensor product of quantum group modules.  
	\item $\FSWA$ maps into the subcategory $\Rep^r \Uqsl$; is an equivalence of categories $\Rep \HaffA \to \Rep^r \Uqsl$ if $m > r$.
\end{enumerate}
\end{nprop}
\noindent Set $\bfu^{-1} := (u_1{^{-1}, \cdots, u_r^{-1}})$. 
By the second property, it is easy to see that (\cite[Example 12.3.17]{chari:pressley:qg}):
\be 
\FSWA (M_{\bfu^{-1}}) = V_m(\bfu):=V_m(u_1)\otimes \cdots \otimes V_m(u_r).
\ee

\tpoint{The finite dimensional $R$-matrix}

Define $R(u_1,u_2): V_m(u_1) \otimes V_m(u_2) \to V_m(u_1) \otimes V_m(u_2)$ to be the map:
\be
\label{eq:def:Rmatrix:fd}
R(u_1,u_2) : v_i \otimes v_j \mapsto 
\begin{cases}
	(q u_2u_1^{-1} - q^{-1} ) 
	v_{i} \otimes v_{j}, & \text{ if }\quad  i=j,\\
	(u_2u_1^{-1}-1) v_{i} \otimes v_{j} + 
	(q-q^{-1}) v_{j} \otimes v_{i}, 
	& \text{ if } \quad i>j,\\
	(u_2u_1^{-1}-1) v_{i} \otimes v_{j} +
	u_2u_1^{-1}(q-q^{-1}) v_{j} \otimes v_{i}, & \text{ if } \quad i<j. 
\end{cases} 
\ee
Then the matrix $R(u_1,u_2)$ only depends on $u_2/u_1$ and is the specialization of~\eqref{eq:def:Rmatrix:z}
\be
R((u_1,u_2)) = z_1^{-1} R(z_1,z_2) \mid_{z_1=u_1,z_2=u_2}.
\ee
Define $R_{i,i+1}(u_i, u_{i+1}) = R_{i,i+1} : V_m(\bfu) \to V_m(\bfu)$ to be map acting as $R(u_i, u_{i+1})$ on the $i, i+1$ components of the tensor product and as the identity everywhere else. 

Then similar to~\S\ref{subsub:intertwiners:Rmatrices}, we have that $P R(u_1,u_2)$ is an $\Uqsl$ homomorphism with $R(u_1,u_2)$ coming from the universal $R$ matrix (up to some normalization)~\cite{jimbo:lmp}.  

The map $P R(u_1,u_2)$ is an isomorphism if and only if $u_2 /u_1 \not\in \{q^{2}, q^{-2}\}$. 
This is precisely where the tensor product $V_{m}(u_1) \otimes V_m(u_2)$ is irreducible, which matches the irreducibility of $I(\chi)$ via
 \eqref{eq:FBCSW:properties} (also determined by the invertibility of $\barA_{s}$).

\subsection{Schur--Weyl type dualities in type C}
\label{subsec:aha:C}
In this subsection we work with $m$ an odd positive integer, and set $m=2d+1$.

\tpoint{Type C Hecke algebras}
\label{subsub:aHa:C}
Let $\WC$ be the finite Weyl group of type C with generators $s_i, 0 \leq i \leq r-1$. 
Then $\WC \cong W_{\mcDC}$ via the isomorphism $s_i \mapsto s_{r-i}$ (see \S\ref{subsub:rootdatumC} and Remark~\ref{norem:WmcD:WA:WC}). 
We have an embedding $\WA \hookrightarrow \WC,  s_i \mapsto s_i$ for $1 \leq i \leq r-1$.

Let $\HaffC$ be the unital $\Cq$ associated algebra with generators $T_0, T_i$ for $1 \leq i \leq r-1$ and $x_i^{\pm 1}$ for $1 \leq i \leq r$ and relations
\be
\label{eq:quadratic:braid:HaffC}
(T_0-1)(T_0+q^2) &=& 0, \quad T_0T_1T_0T_1 = T_1T_0T_1T_0, \quad T_0T_i=T_iT_0 \mbox{ for } i>1,\\
\label{eq:Bernstein:HaffC}
T_0 x_1^{-1}T_0 &=& q^2 x_1 + (q^2-1)T_0, \quad T_0 x_i = x_i T_0 ,\mbox{ for } i > 1,
\ee
plus the relations in~\eqref{eq:quadratic:braid:HaffA},~\eqref{eq:Bernstein:HaffA}.
Then $\HaffC$ has basis $T_w x^{\bfj}$ for $w \in \WC$ and $\bfj \in \ZZ^r$, where as before we write $T_w := T_{s_{i_1}}\cdots T_{s_{i_k}}$ for a reduced expression $w=s_{i_1}\cdots s_{i_k}$ and $x^{\bfj} = x_1^{j_1}x_2^{j_2}\cdots x_r^{j_r}$ for $\bfj \in\Z^r$. 

The Hecke algebra $\HaffC$ is the specialization of the three parameter affine Hecke algebra of~\cite[\S2.3]{flllww:duality} at $(q_0, q_1)=(1,q^2)$ (\cf~\cite[\S3.3]{flllww:duality}).
It is clear that we have an embeddings $\HaffA  \hookrightarrow
\HaffC$ that respects the naming conventions (i.e. $T_i \mapsto T_i$ for $i \neq 0$ and $x_i \mapsto x_i$).

Denote by $\ell_0 (w)$ the number of occurrences of $s_0$ in a reduced expression for $w$; it is well defined because all braid relation preserve the number of $s_0$ in a reduced expression. 
Let 
\be \label{eq:def:Cr}
\Cr := \sum_{w\in \WC} (-q)^{\ell(w)}q^{-\ell_0(w)} T_w\in \HC \subset \HaffC
\ee
Then $\Cr$ is a quasi-idempotent which satisfies 
\be \label{eq:Cr:properties}
T_i \Cr = \Cr T_i = -q \Cr, \quad
T_0 \Cr = \Cr T_0 = -q^{2} \Cr, \quad 
(\Cr)^2 = \mcP(q^{2})\Cr,
\ee 
where $\mcP = \mcP_{\WC}$. 
Define the spherical Hecke algebra 
\begin{equation}
	\HsphC = \Cr \HaffC \Cr \cong \C[x_1^{\pm}, \cdots, x_r^{\pm}]^W,
\end{equation}
where $W$ acts on $\C[x_1^{\pm}, \cdots, x_r^{\pm}]$ as follows: 
$s_i$ acts as in type A and $s_0 : x_1 \mapsto x_1^{-1}$ and leaves $x_j, j\neq1$ invariant. 
Then $\HsphC$ has basis $\Cr x^{\bfj} \Cr$ for $\bfj \in \Z^r$ such that $0  \leq j_1 \leq \dots \leq j_r$.

\tpoint{The $\imath$quantum group: type C}
\label{subsub:iquantum:group:typeC}
Recall the quantum group $\Uqsl$ from \S\ref{subsub:QG:def:A} with generators $E_i, F_i, K_i$ for $i \in [0,m-1]=[0,2d]$.
By reducing mod $m$, we can think of $i\in [-d,d]$ (this imposes no problem on the relations, since they are cyclic$\pmod{m}$).
 
For $i \in [-d, d]$, define $\istar \in [-d, d]$ such that $\istar \equiv -i-1 \pmod{m}$.
Define $\UqCsl$ (the object denoted $\mathbb{U}^{ji}(\widehat{\mathfrak{sl}}_m)$ in~\cite[\S4.1]{flllww:duality} under the type C specialization $q_0=1, q_1=q^2$) to be the subalgebra of $\Uqsl$ with generators 
\be
\label{eq:UqCsl:defining}
\begin{split}
&k_i^{\pm 1} := K_iK_{\istar}^{-1} &\mbox{ for } 0 \leq i \leq d-1\\
&b_i := E_i + F_{\istar} K_i^{-1}, \quad f_i := E_{\istar} + F_i K_{\istar}^{-1}, &\mbox{ for } 1 \leq i \leq d-1 \\
&b_0 := E_0+F_{-1} K_0^{-1}, \quad f_0 := E_{-1} + qF_0 K_{-1}^{-1} \\
&t_d := E_d + q^{-1} F_d K_d^{-1} + q^{-1} K_d^{-1}.
\end{split}
\ee
One may alternatively define $\UqCsl$ as an algebra with generators as above and relations in~\cite[equation after (4.1.1)]{flllww:duality}, then show the existence of an injective homomorphism $\UqCsl \hookrightarrow \Uqsl$ (\cf~\cite[Proposition 4.1]{flllww:duality}). 
The embedding allows to restrict the coproduct of $\Uqsl$ to $\UqCsl$. 
Via this restriction, $\UqCsl$ is not a coalgebra, rather a \emph{coideal subalgebra} of $\Uqsl$, i.e. the restriction of $\Delta$ to $\UqCsl$ maps 
\be \label{eq:Delta:C:coideal}
\Delta : \UqCsl \to \UqCsl \otimes \Uqsl.
\ee 
The subalgebra $\UqCsl$ is the quantum symmetric pair coideal subalgebra associated to the following Dynkin diagram with involution in~\cite[Figure 2]{flllww:duality}.

Redefine $\Vmz$ to be the vector space with basis $v_i z^{k}$ for $-d \leq i \leq d$ and $k\in \Z$, or alternatively basis $\{w_j\}_{j\in \Z}$ where for $j = i + mk$ with $-d \leq i \leq d$ we have $w_j = v_i z^k$.
Because of the reindexing of generators of $\Uqsl$, we get an action of $\Uqsl$ on $\Vmz$ that is the same as before: the formulas in~\eqref{eq:Uq:action:w} are unchanged and only the identification $w_j = z^k v_i$ changes.  

The embedding $\UqCsl \hookrightarrow \Uqsl$ then defines an action of $\UqCsl$ on $\Vmz$, and via the coproduct on $\Vmzr$.
The action can be made explicit via~\eqref{eq:UqCsl:defining}.

\tpoint{The module and double commuting action}
There is an action of $\WC$ on $\Z^r$, where $s_i$ permutes the $i$ and $i+1$ components and $s_0$ negates the \emph{first} component. 
Define 
\be 
\boxC := \{ \bfj \in \Z^r \mid -d \leq j_i \leq d \}.
\ee
Consider the action of $\HaffC$ on $\Vmzr$ as follows. 
The generators $T_i$ for $1 \leq i \leq r-1$ and $x_j$ for $1\leq j \leq r$ act as in type A, i.e. via the formulas~\eqref{eq:HaffA:action:T} and~\eqref{eq:HaffA:action:x}, or alternatively~\eqref{eq:HaffA:action:T:box} and~\eqref{eq:HaffA:action:x} \emph{when $\bfj \in \boxC$}.
The generator $T_0$ acts as follows on $w_{\bfj} , \bfj \in \boxC$:
\be \label{eq:HaffC:action:T0}
w_{\bfj} \cdot T_0 &=& 
\begin{cases}
	w_{\bfj \cdot s_0}  & \text{ if }\quad  j_{1}>0,\\
	w_{\bfj}, 
	& \text{ if } \quad j_{1} = 0,\\
	q^2 w_{\bfj \cdot s_0} + (1-q^2)w_{\bfj},
	& \text{ if } \quad j_{1} < 0. 
\end{cases}
\ee
We use the Bernstein relation to define $w_{\bfj} T_0$ for all $\bfj \in \Z^r$.

In the language of~\cite{flllww:duality}, this is precisely the action of $T_0$ in~\cite[(2.4.5)]{flllww:duality}, specialized at $(q_0,q_1)=(1,q^2)$ on the subspace $'V_m(z)^{\otimes r} \subset V_{m+1}(z)^{\otimes r}$.
As such it gives, by~\cite[Proposition 2.5]{flllww:duality}, a right action of $\HaffC$ (the $(q_0,q_1)=(1,q^2)$ specialization of the three parameter algebra in $\loccit$).
\begin{nprop}
	\label{prop:double:comm:C}
	\begin{enumerate}[label=(\arabic*)]
		\item Equations~\eqref{eq:HaffC:action:T0},~\eqref{eq:HaffA:action:x} and the shifted~\eqref{eq:HaffA:action:T:box}, induce a right action of $\HaffC$ on $\Vmzr$.
		\item The right action of $\HaffC$ and the left action of $\UqCsl$ on $\Vmzr$ commute, which induces a map $\Psi: \UqCsl \to \End_{\HaffC} \Vmzr$.
		\item If $d \geq r$, the following double commutant property holds;
		\be
		\End_{\UqCsl} (\Vmzr) \cong \left({\HaffC}\right)^{op}, \quad \Psi (\UqCsl) \cong  \End_{\HaffC} (\Vmzr).
		\ee
	\end{enumerate}
\end{nprop}
\begin{proof}
This is essentially~\cite[Prop. 2.5, 3.3 and Thm. 4.3]{flllww:duality} specialized at $q_0=1, q_1=q^{2}$.
\end{proof}

\tpoint{Quantum affine Schur algebra: type C}
\label{subsub:qasa:C} 
Define the type C quantum affine Schur algebra:
\be
\SmrC := \End_{\HaffC} \Vmzr.
\ee
From Proposition~\ref{prop:double:comm:C} we get an algebra homomorphism
\be \label{eq:map:qasp:qasa}
\Psi : \UqCsl \to \SmrC.
\ee
which is surjective if $d \geq r$. 
As before, the structure of the algebra $\SmrC$ is quite well understood with generalization of the properties of $\SmrA$ listed in~\S\ref{subsub:qasa:A} proved in~\cites{flllw:memoirs1, flllw:memoirs2, flllww:duality}.

\tpoint{The quantum Fock space: type C}
\label{subsub:qFockspace:C}
Define the type C quantum Fock space
\be \label{eq:def:qFC:HsphC}
\FqC :=\Vmzr \Cr =  \Vmzr / \ker \Cr,
\ee
where $\Cr$  is the quasi-idempotent defined in~\eqref{eq:def:Cr}. 
Denote by $[w_{\bfj}]:=w_{\bfj} \Cr$ the image of $w_{\bfj}$ in $\FqC$.
For $\bfj \in \boxC$, define $\neg (\bfj)$ to be the number of negative coefficients in $\bfj$.
We have the following type C analogue of Proposition~\ref{prop:qFockspace:A}. 
\begin{nprop}\label{prop:qFockspace:C}
	\begin{enumerate}[label=(\arabic*)]
		\item The space $\ker \Cr$ is an $\UqCsl$ submodule of $\Vmzr$; as such $\FqC$ is endowed with the structure of an $\UqCsl$ module.
		\item The algebra $\HsphC$ maps $\ker \Cr$ to $\{0\}$; as such $\FqC$ is a right $\HsphC$ module.  
		\item 	The set $\{ [w_{\bfj}] \mid j_1 > j_2 > \cdots > j_r > 0 \}$ forms a basis of $\FqC$. 
		\item The following relations hold in $\FqC$: for $i>0$ we have
		\be 
		\label{eq:FockC:relationsA:one}
		[w_{\bfj}] + [w_{\bfj \cdot s_i}]=0 & &\mbox{ if } \bfj_i \equiv \bfj_{i+1}\pmod{m} \\ 
		\label{eq:FockC:relationsA:two}
		\mbox{} 
		[w_{\bfj}]+q^{-1}[w_{\bfj \cdot s_i}] + 
		[w_{\bfj\cdot s_i-l\av_i}] + q^{-1}[w_{\bfj+l \av_i}]=0 
		& &\mbox{ if } \bfj_{i+1} - \bfj_{i} \equiv l \pmod{m},
		\ee
		for $0<l<m$. 
		For $i=0$ we have 
		\be 
		\label{eq:FockC:relationsC:one}
		[w_{\bfj}] + [w_{\bfj \cdot s_0}]=0 & &\mbox{ if } \bfj_1 \equiv 0\pmod{m} \\ 
		\label{eq:FockC:relationsC:two}
		\mbox{} 
		[w_{\bfj}]+q^{-2}[w_{\bfj \cdot s_0}] =0 
		& &\mbox{ if } \bfj_{1}  = l, \,\, 0<l \leq d.
		\ee
		If $2\bfj_1 >m$ and $2\bfj_1 \neq 0\pmod{m}$, set $j_1':= j_1-\res_{m}(2j_1)$ and $\bfj' := (j_1',j_2,\cdots)$. Then
		\be
		\label{eq:FockC:relationsC:three}
		\mbox{} 
		q^{-\neg(\bfj)}[w_{\bfj}]+q^{-1-\neg(\bfj s_0)}[w_{\bfj \cdot s_0}] + 
		q^{-1-\neg(\bfj')}[w_{\bfj'}] + q^{-\neg(\bfj' s_0)}[w_{\bfj' s_0}]=0.
		\ee
	\end{enumerate}
\end{nprop}
\begin{proof}
	Parts (1)-(3) are standard. 
	The relations for $s_i$, $i \neq0$ work just as in type A.
	The relations for $s_0$ follow from~\eqref{eq:HaffC:action:T0} and~\eqref{eq:Cr:properties} on a case by case basis. 
\end{proof}

\tpoint{Intertwiners and the $K$-matrix}
\label{subsub:intertwiners:Kmatrix}
Let us now introduce the $K$-matrix $K \in \End (\Vmz)$:
\be 
K : z^k v_i\mapsto 
z^{-k} \cdot
\begin{cases}
	(z-1)v_{-i} + (1-q^2)v_i, & \text{ if }\quad  i>0,\\
	(z-q^2) v_0, & \text{ if } \quad i=0,\\
	q^2(z-1)v_{-i} + (1-q^2)z v_{i}, & \text{ if } \quad i<0, 
\end{cases} 
\ee
and let $K_i \in \End (\Vmzr)$ to be the map that acts as $K$ on the $i$ component of $\Vmzr$ and as the identity everywhere else. 
Recall the elements $S_i \in \HaffA \subset \HaffC$ defined in~\eqref{eq:Si:Ti} and define
\be \label{eq:S0:T0}
S_0 := T_0 (x_1^{-1}-1) + (1-q^2) \in \HaffC.
\ee

\begin{nlem}
	\label{lem:K:UqCsl:hom:intertwiner}
	\begin{enumerate}[label=(\arabic*)]
		\item The map $K$ is an $\UqCsl$ homomorphism.
		\item We have the following relation in $\End (\Vmzr)$:
		\be\label{eq:S0:K}
		S_0 = K_{1}.
		\ee
		\item We have the equality $S_{0} x^{\bfj} = x^{\bfj s_0} S_{0}$.
	\end{enumerate}
\end{nlem}
\begin{proof}
Since this statement is less standard than the type A analogue, let us explain a proof. 

Part (3) follows from $S_0x_1 = x_1^{-1}S_0$ and $S_0x_i = x_iS_0$ for $i >1$ which follow from~\eqref{eq:Bernstein:HaffC}. 

Part (2): we can see from~\eqref{eq:S0:T0} and \eqref{eq:HaffC:action:T0} that $S_0$ is $z_1$ anti-linear (meaning $S_0(z_1 f) = z_1^{-1}S_0(f)$) and $z_i$ linear for $i>1$. 
The same can be shown about $K_1$ from the definition so we only need to check they match on $\boxC$.
Both $S_0$ and $K_1$ act on the first component, so we may take $r=1$ and we need show $v_i S_0 = K_1 v_i$.
If $d\geq i>0$, then 
\be
v_i S_0 = v_i (T_0 (x_1^{-1}-1) + (1-q^2))
= (z_1 - 1)v_{-i} + (1-q^{2}) v_i = K_1 v_i.
\ee 
The cases $i=0$ and $i<0$ work similarly. 

Part (1) now follows from Proposition~\ref{prop:double:comm:C}(2) and $S_0=K_1$.  
\end{proof}

\begin{nrem}
	The matrix $K$ is the quasi-split type AIII K-matrix for $m$ odd. 
	It is the matrix appearing in~\cite[(9.7), (9.8)]{appel:przezdziecki}
	where we set in the notation of $\loccit$ $\lambda=-q, \mu=q^{-1}$ (see also~\cite[Theorem 9.3, (9.3), (9.6)]{regelskis:vlaar:preprint}).
	By~\cite[Cor. 7.9]{appel:vlaar}, $K$ is the image of the universal $K$ matrix associated to $\UqCsl$ acting on $V_m(z)$.
\end{nrem}

\tpoint{Finite dimensional representations}
Recall the categories $\RepUqsl$ and $\ReplUqsl$ introduced in~\S\ref{subsub:rep:uqsl:fd}.
Since $\UqCsl$ is a subalgebra of $\Uqsl$, we may define $\RepUqCsl$ to be the representations in $\RepUqsl$ viewed as $\UqCsl$ representations (in other words $\RepUqCsl$ has the same objects as $\RepUqsl$, but the morphisms in this category are $\UqCsl$ homomorphisms).
Similarly define $\ReplUqCsl$. 

Recall the module $V_m(u)$ defined in \S\ref{subsub:rep:uqsl:fd} (now with basis $\{v_{i}\}_{-d \leq i \leq d}$) and the map $PR(u_1,u_2) : V_m(u_1) \otimes V_m (u_2) \to V_m(u_2) \otimes V_m(u_1)$  from~\eqref{eq:def:Rmatrix:fd}.
Since $\UqCsl$ is a subalgebra of $\Uqsl$, $V_{m}(u) \in \RepUqCsl$ and $P R(u_1,u_2)$ is a morphism in this category. 
Define $K = K(u) : V_m(u) \to V_m(u^{-1}),$ 
\be \label{eq:K:matrix:fd}
K : v_i \mapsto 
\begin{cases}
	(u^{-1}-1)v_{-i} + (1-q^2) v_i & \text{ if } \quad i>0,\\
	(u^{-1}-q^2)v_0, & \text{ if }\quad  i=0,\\ 
	q^2 (u^{-1}-1) v_{-i} + (1-q^{2})u^{-1}v_i, & \text{ if } \quad i<0. 
\end{cases} 
\ee
The proof of the following fact resembles the proof of Proposition~\ref{lem:K:UqCsl:hom:intertwiner}, so we skip it. 
\begin{nprop}
	The map $ K(u) : V_m(u) \to V_m(u^{-1})$ is an $\UqCsl$ homomorphism.
\end{nprop}

Set $\Rv (a,b) := P R(a,b)$.
One of the important properties of the K matrix is that together with the R-matrix they satisfy the reflection equation
\be \label{eq:reflectioneq:K:fd}
\Rv(b^{-1}, a^{-1}) K_1 (b) \Rv (a^{-1}, b) K_1(a) = 
K_1(a) \Rv (b^{-1}, a) K_1(b) \Rv (a,b)
\ee
as maps $V_{m}(a) \otimes V_{m}(b) \to V_{m}(a^{-1}) \otimes V_{m}(b^{-1}) $. 
The $K$ matrix also satisfies the unitarity condition
\be
K(u^{-1}) K(u) = (u-q^2)(u^{-1}-q^2) \operatorname{id} \quad \mbox{ as elements in } \End(V_m(u)).
\ee
$K(u)$ is invertible iff $u \not\in q^{\pm 2}$. 
The pair $(\Rv, K)$ plays the same role in type C that $\Rv$ plays in type A.

\tpoint{The functor $\FSWC$}
\label{subsub:FSWC}
Let $\Rep \HaffC$ denote the category of finite dimensional modules of $\HaffC$.
There is an embedding $\HaffC (r_1) \otimes \HaffA (r_2) \hookrightarrow \HaffC (r_1+r_2)$ which can be used to define $\Ind_{\HaffC (r_1) \otimes \HaffA (r_2)}^{\HaffC (r_1+r_2)} M_1 \otimes M_2$ for $M_1 \in \Rep \HaffC(r_1), M_2 \in \Rep \HaffA(r_2)$. 

Similar to how we defined $M_{\bfu}$ in \eqref{eq:def:Mu:A},
let $\bfu=(u_1,\cdots,u_r) \in (\C^*)^r$ and define 
$M_{\bfu}^C := \HaffC \otimes_{{\C[x_1^{\pm},\cdots,x_r^{\pm1}]}} \C_{\bfu}$.
Consider the functor
\be \label{eq:def:SWaffine:C}
\FSWC :\Rep \HaffC \to \Rep \UqCsl, \quad  
\FSWC: M \mapsto \Vmzr \otimes_{\HaffC} M. 
\ee
\begin{nprop}
	The functor $\FSWC$ has the following properties:
	\begin{enumerate}[label=(\arabic*)]
		\item $\FSWC$ is exact.
		\item $\FSWC$ maps induction of $\HaffC$ module tensor $\HaffA$ module to tensor product of $\UqCsl$ module tensor $\Uqsl$ module (which is an $\UqCsl$ module by the coideal property of $\UqCsl$).
	\end{enumerate}
\end{nprop}
The first part follows from the fact that $\Vmzr$ is a projective $\HaffC$ module. 
The second part follows from the fact that $\HaffC(r_1) \otimes \HaffA(r_2)$ acts factorwise on $V_m(z)^{r_1} \otimes V_m(z)^{r_2}$ and~\eqref{eq:Delta:C:coideal}.

Set $\bfu^{-1} := (u_1{^{-1}, \cdots, u_r^{-1}})$. 
Using the second property, we get:
\be 
\FSWC (M^C_{\bfu^{-1}}) = V_m(\bfu):=V_m(u_1)\otimes \cdots \otimes V_m(u_r).
\ee

\section{Dualities for the general linear group}
\label{sec:dualitiesA}

In this section we will work with the $\GL_r$ root system $\mcD=\mcD_A$ introduced in~\S\ref{subsub:rootdatumA} and its (Savin) twist $\mcDt$ built from the data $(\Qs, n)$ introduced in~\eqref{eq:metdata:savin:nice:cover} by the procedure described in~\S\ref{subsub:metrootdatum}.
The corresponding metaplectic group is $\tG = \GLrn$; all $p$-adic objects in this section will be associated to this group. 
Set $\tn =m$.

\tpoint{Specializations}
\label{subsub:pq:specialization:A}
Recall the ring $\Cvg$ from \S\ref{sub:quantum:heke:algebra} and the $p$-adic specialization $\mathfrak{p}$ in~\eqref{eq:padic:specialization}. 
Define the \emph{quantum specialization}
$\mathfrak{q}: \Cvg \to \Cq$:
\be
\label{eq:q:specialization}
\tau \mapsto  {q^{-1}}, \quad \bbg_k \mapsto -1 \mbox{ for } k\equiv 0\pmod{n}, \quad \bbg_k \mapsto -q^{-1} \mbox{ else }.
\ee
All isomorphisms in this section will hold assuming the two specializations above. 
To emphasize this we will use the statement ``under the $\mfpq$ specialization''.
Recall (Remark~\ref{norem:WmcD:WA:WC}) that $s_i \in W_{\mcDA}$ will correspond to $s_{r-i} \in \WA$.

\subsection{Iwahori level dualities}
\label{sub:Iwahori:dualities}

\tpoint{Matching the algebras} 

Recall the affine Hecke algebra $\tHaff$ in \S\ref{subsub:affine:Hecke} for the root datum $\mcDt$ of type A twisted with Savin's twist from \S\ref{subsub:twisted:root:datum:A}. 
Write $\YY_i := \YY_{\tn e_i} \in \tHaff$.
We specialize
\be 
\label{eq:specialization:HaffA:n}
v^{-1}= \tau^{2}, \quad \tau^{-1} = q, \quad \tn = m.
\ee 

\begin{nlem}\label{lem:Haff:iso:p:combinatorial:q}
Under the $\mfpq$ specialization in~\S\ref{subsub:pq:specialization:A}, we have the following isomorphism of algebras
\be \label{eq:Haff:iso:p:combinatorial:q}
\thiw \cong \tHaff \cong \HaffA, \quad 
\scrT_j \mapsto \bbT_j \mapsto -q^{-1}T_{r-j}^{-1}, \quad 
\theta_{\tn e_i} \mapsto \YY_{\tn e_i} \mapsto x_{r+1-i}^{-1},  
\ee
for $1 \leq j \leq r-1, 1\leq i \leq r$.
\end{nlem}
\begin{proof}
The left hand side isomorphism is~\eqref{eq:Haff:HIwa:iso}. 
On the right hand side, note that under the identification $\tau=q^{-1}$, the quadratic relation for $\bbT_i$~\eqref{eq:Haff:quadratic:tau} and for $-q^{-1}T_i^{-1}$~\eqref{eq:quadratic:braid:HaffA} coincide. 
The quadratic and braid relations coincide after index reversal $j \mapsto r-j$.
Now the only non-trivial thing left is to match the Bernstein relation.
Let $\YY_i=\YY_{\tn e_i}$. 
We have from~\eqref{eq:Haff:relations2} that 
\be 
\TT_i \YY_{i+1} - \YY_{i}\TT_i = (\tau^2-1) \frac{\YY_{i+1}-\YY_{i}}{1-\YY_{i}^{-1}\YY_{i+1}} = -(\tau^2-1)\YY_i.
\ee
The second equation implies after multiplying by $\TT_i$ on the right and using the quadratic formula for $\TT_i$ that 
$ \TT_i \YY_{i+1}\TT_i = \tau^2 \YY_{i}.$
Applying the~\eqref{eq:Haff:iso:p:combinatorial:q} map (plus reversal of indices) this becomes 
$(-q^{-1} T_i^{-1}) x_{i}^{-1} (-q^{-1} T_i^{-1}) = q^{-2}x_{i+1}^{-1}$ which matches $T_i x_i T_i =x_{i+1}$ from~\eqref{eq:Bernstein:HaffA}. 
The commutativity of $\TT_i$ and $\YY_j$ for $j \neq i, i+1$ is clear from~\eqref{eq:Haff:relations2}, and as such we get all relations from~\eqref{eq:quadratic:braid:HaffA},\eqref{eq:Bernstein:HaffA}. 
The fact that the latter relations generate all the Bernstein relations is a standard exercise. 
\end{proof}

\begin{notrem}
	\label{rem:specialization}
	The statement ``under the $\mfpq$ specialization we have $\thiw \cong \tHaff \cong \HaffA$'' is short hand for the following statements
	\be 
	\thiw \cong \tHaff \otimes_{\Cvg} \C, \quad
	\HaffA \cong \tHaff \otimes_{\Cvg} \Cq \quad \mbox{ and } \quad
	\thiw \cong \HaffA \otimes_{\Cq} \C,
	\ee
	where in the latter we use the specialization $\Cq \to \C, q \mapsto \sqrt{v}$.
	We will continue to use such short hand notation throughout the paper.
\end{notrem}

\tpoint{Matching the modules} 
Recall the modules $\twiw, \VV, \Vmzr$ over $\thiw \cong \tHaff \cong \HaffA$, respectively. 
\begin{nprop}\label{prop:iso:module:p:comb:q}
	Under the $\mfpq$ specialization, we have isomorphisms  
	\be 
	\twiw \cong \VV \cong \Vmzr, \quad 
	\Avg^{-1} (\vvp_{\mv}) \mapsto \vvp_{\mv}, \quad \vv_{\mv} \mapsto w_{\bfj}, \mbox{ where } j_k = \mv_{r+1-k},  
	\ee
	as modules over the Hecke algebra $\thiw \cong \tHaff \cong \HaffA$. 
\end{nprop}
\begin{proof}
	The first isomorphism, $\avg$, is stated in Theorem~\ref{thm:isomorphism:av:iwahori}.
	We note that $\avg$ maps the $p$-adic basis $\mathbf{v}_{\mv}$ to $v^{-\la \mv, \rho \ra }\vvp_{\mv}$ when $\mv$ is dominant; for general $\mv$ it is harder to describe $\avg (\mathbf{v}_{\mv})$.  
	
	The second map is clearly an isomorphism of vector spaces. 
	To see that it  is an intertwiner, note that it intertwines the action of the polynomial part under the identification $\YY_i \mapsto x^{-1}_{r+1-i}$:
	\be 
	\vv_{\mv} \YY_i = \vv_{\mv + \tn e_i}, \quad  w_{\bfj} x^{-1}_i =  w_{\bfj} z_i= w_{\bfj+\tn e_i}.
	\ee
	Now we may rewrite~\eqref{eq:VV:TT:fundamental} by using~\eqref{eq:Haff:TT:inverse} for $\mv \in [0,m-1]^r$ as follows: 
	\be
	\label{eq:TTi:actionA:box}
	&\vv_{\mv} \cdot \TT^{-1}_{s_i}= 
	\begin{cases}  
		-\tau^{-1} \vv_{\mv \cdot s_i} + (\tau^{-2}-1)\vv_{\mv}  & \mbox{ if } \mv_{i+1} > \mv_{i},   \\
		 -\vv_{\mv} = -\vv_{\mv \cdot s_i} & \mbox{ if }  \mv_{i+1} = \mv_{i},    \\
		-\tau^{-1} \vv_{\mv \cdot s_i} & \mbox{ if } \mv_{i+1} < \mv_{i}. 
	\end{cases} 
	\ee
	Under the matching $\tau \leftrightarrow q^{-1}, -\tau \TT^{-1}_j \leftrightarrow T_{r-j}$ and $\mv_{k} \leftrightarrow \bfj_{r+1-k}$ equation~\eqref{eq:TTi:actionA:box} matches to~\eqref{eq:HaffA:action:T:box}.
Using the fact that the action of $T_i$ and $x_j$ in $\Vmzr$ is determined by the actions in~\eqref{eq:HaffA:action:x}~\eqref{eq:HaffA:action:T:box} (and same for $\tHaff$), we get the desired result (see also Remark~\ref{rem:box:Bernstein:generation}).
\end{proof}

\begin{ncor}
	There is a left action of $\Uqglpadic$ on $\twiw$ commuting with the action of $\thiw$. 
\end{ncor}

\tpoint{Intertwiners and R-matrices}
\label{subsub:intertwiner:Rmatrix}
Define: 
\be 
\scrS_i := - v^{-1/2} \scrT_{i}^{-1} (\theta_{\tn e_{i+1}}-\theta_{\tn e_{i}}) + (v^{1/2}-v^{-1/2}) \theta_{\tn e_{i+1}} \in \thiw.
\ee
Then $\scrS_i$ corresponds to $S_{r-i} \in \HaffA$ defined in~\eqref{eq:Si:Ti} under the isomorphism~\eqref{eq:Haff:iso:p:combinatorial:q}.
From Lemma~\ref{lem:int:Rmatrix:A} we conclude:
\begin{ncor} \label{cor:Si:intertwiner:Rmatrix}
	The map $\scrS_i \in End(\twiw)$ is given in terms of $\Uqglpadic$ $R$-matrix via~\eqref{eq:Si:Ri}.
\end{ncor}

The map $\scrS_i$ has a $p$-adic meaning in terms of intertwining integrals. 
Denote $\C[\theta] := \C [\theta_{\pm \tn e_1}, \cdots, \theta_{\pm \tn e_r}] \subset \thiw$.
Set $\bfu \in (\C^*)^r$ and let $\C_{\bfu}$ be the one dimensional module of $\C[\theta]$ on which $\theta_{\tn e_j}$ acts by $u_j$. 

Let $M_{\bfu} := \thiw \otimes_{\C[\theta]} \C_{\bfu}$.
Then $M_{\bfu} = I(\chi_{\bfu^{-1}})^{\Iop}$, and up to a constant, the intertwiner $A_{s_i}$ 
from~\eqref{eq:def:intertwiner} induces the map $\scrS_i$ on the space $M_{\bfu}$.
The constant can be computed to be $\frac{\sqrt{v}}{u_{i+1}-u_{i}}$ by comparing to~\cite[\S13.7]{mcnamara:principal:series}
As such, Corollary~\ref{cor:Si:intertwiner:Rmatrix} can be seen as a ``universal'' version of Proposition~\ref{prop:bbb:A}.

\tpoint{Endomorphism algebra and structure theory}
Proposition~\ref{prop:iso:module:p:comb:q} implies:
\begin{ncor}\label{cor:end:Schur:A}
Under the $\mfpq$ specialization we have $\End_{\thiw} (\twiw) \cong \SmrA$.
\end{ncor}

The quantum affine Schur algebra has a very rich, well-studied structure theory, and it would be good to understand how that interplays with the $p$-adic part.  
In particular, it would seem appropriate to try to understand a $p$-adic interpretation of the standard basis and BLM type basis and their properties (see Remark~\ref{rem:qasa:A:properties}).

\subsection{Spherical level dualities}
\label{sub:spherical:dualities:A}
We work under the same specialization as in~\S\ref{sub:Iwahori:dualities}.

\tpoint{Matching the algebras}
Recall $\epsilon \in \tHaff$ from~\eqref{eq:epsilon:definition} and $\Ar \in \HsphA$ from~\eqref{eq:def:Ar}.
\begin{nlem}
	Under the $\mfpq$ specialization, we have the following isomorphism of algebras
	\be \label{eq:Hsph:iso:p:combinatorial:q}
	\thsp \cong \tHsph \cong \HsphA.  
	\ee
\end{nlem}
\begin{proof}
	The first part is~\eqref{eq:Hsph:iso:padic:combinatorial}. 
	The second part follows from Lemma~\ref{lem:Haff:iso:p:combinatorial:q} plus the observation 
	\be \label{eq:epsilon:to:Ar}
	\epsilon \in \tHaff \mapsto q^{-r(r-1)}\Ar \in \HsphA \quad 
	\mbox{ under the isomorphism}~\eqref{eq:Haff:iso:p:combinatorial:q}.
	\ee
	To see the latter, note that the map $\bbT_j \to -q^{-1}T_{r-j}^{-1}$ maps the idempotent corresponding to trivial module in $\tHaff$ to the sign idempotent in $\HaffA$. 
	To compute the ratio, note that $\epsilon^2 = \mcP (q^{-2})\epsilon$, while $(\Ar)^2 = \mcP(q^{2})\Ar$, which implies the ratio is $\mcP(q^{-2})/\mcP(q^2) = q^{-r(r+1)}$.
\end{proof}

Here $\epsilon$ maps to $\Ar$ (up to a constant) because the isomorphism between $\tHaff \cong \HaffA$ implicitly uses the Iwahori--Matsumoto (IM) involution.  

\tpoint{Matching the modules}
\begin{nprop}\label{prop:iso:sph:module:p:comb:q}
	Under the $\mfpq$ specialization, we have the following isomorphism of $\thsp \cong \tHsph \cong \HsphA$ modules:
	\be \label{eq:iso:twsp:qFockA}
	\twsp \cong \VVsph \cong \FqA, 
	\quad J_{\mv} \mapsto v^{- \langle \mv, \rho \rangle }[\vvp_{\mv}], \quad 
	[\vv_{\mv}] \mapsto q^{-r(r-1)}[w_{\bfj}], \mbox{ where } j_k = \mv_{r+1-k}.
	\ee
\end{nprop}
\begin{proof}
	The first isomorphism is~\eqref{eq:Wsph:iso:p:combinatorial}.
	The second isomorphism follows from Proposition~\ref{prop:iso:module:p:comb:q} plus~\eqref{eq:epsilon:to:Ar}. 
\end{proof}

Proposition~\ref{prop:qFockspace:A}(1) can then be used to induce a left action of $\Uqglpadic$ on $\twsp$.

\tpoint{Canonical basis and the space $\twsp$}
Recall the basis $c_{\mv}, \mv \in \tY$ of $\thsp$ defined in~\S\ref{subsub:thsp:padic}. 
Then Proposition~\ref{prop:iso:sph:module:p:comb:q} plus the results in~\S\ref{subsub:qFockspace:canonical:basis} imply the existence of a basis $\mathscr{G}_{\mv}, \mv \in Y^{++}$ of $\twsp$ such that the tensor product theorem holds
\be
\mathscr{G}_{\mv} \star c_{\lv} = \mathscr{G}_{\mv + \lv}
\ee
when $\mv$ is $\tn$-restricted. 
Let $U_{\zeta} (\mathfrak{gl}_r)$ denote Lusztig's version of quantum $\mathfrak{gl}_r$ at $\zeta$ an $n$-th root of unity and by $\C_q[\Rep U_{\zeta} (\mathfrak{gl}_r)]$ the enriched Grothendieck ring of its finite dimensional representation theory (as defined in~\cite[\S7.4]{buciumas:patnaik})
This result implies the following theorem of~\cite{buciumas:patnaik} for $\GLrn$:
\begin{nthm}
	There is an isomorphism $\twsp \cong \C_q [\Rep U_{\zeta} (\mathfrak{gl}_r)]$ as modules over $\twsp \cong \C[\Rep U (\mathfrak{gl}_r)]$.
	The canonical basis $\mathscr{G}_{\mv}$ corresponds (up to a normalization) to the irreducible basis in $\C_q [\Rep U_{\zeta} (\mathfrak{gl}_r)]$. 
	The standard basis $J_{\mv}$ corresponds (up to a normalization, see~\eqref{eq:iso:twsp:qFockA}) to the costandard basis in $\C_q [\Rep U_{\zeta} (\mathfrak{gl}_r)]$.
\end{nthm}
The last statement in the Theorem follows from the fact that the transition coefficients between $\mathscr{G}_{\mv}$ and $J_{\nv}$ are the Kazhdan--Lusztig polynomials that appear in Lusztig's conjecture (see~\cite[Theorem 5.12]{leclerc:thibon}) proved by Varagnolo--Vasserot~\cite{varagnolo:vasserot} (\cf~\cite[Proposition 7.5.3]{buciumas:patnaik}).

The main isomorphism follows from the characterization of the action of $\C[\Rep U (\mathfrak{gl}_r)]$ on $\C_q [\Rep U_{\zeta} (\mathfrak{gl}_r)]$ via quantum Frobenius, see~\cite[\S7.5.1]{buciumas:patnaik} for more details. 
The idea of proof stays the same as in~\cite{buciumas:patnaik}, however the identification of $\twsp$ with the quantum Fock space allows us to use the work of Leclerc--Thibon and bypass a lot of the technical material developed in sections 3 and 4 of~\cite{buciumas:patnaik}.

\subsection{Finite dimensional dualities}
\label{sub:fd:dualities:A}

\tpoint{Whittaker coinvariants and quantum affine groups}
\label{subsub:whit:coinv:thm:proof1}

\begin{nthm}\label{thm:functor:equivalence:A}
Let $\sigma \in \ReptGI$. 
Under the $\pq$ specialization we have 
\be \label{eq:equivalence:Wh:SW:A}
\Wh(\sigma) \cong \FSWA (\sigma^{\Iop})^*, \quad
\sigma_{U,\psi^{-1}} \cong \FSWA (\sigma^{\Iop}). 
\ee	
\end{nthm}
\begin{proof}
Recall that by Proposition~\ref{prop:functor:equiv:padic}, we have 
\be \label{eq:Wh:fctr:IWh:fctr}
\Wh(\sigma) \cong (\twiw \otimes_{\thiw} \sigma^{\Iop} )^*,
\ee
and by Proposition~\ref{prop:iso:module:p:comb:q} and~\eqref{eq:def:SWaffine} we have 
\be \label{eq:iso:WhHecke:FSWA}
(\twiw \otimes_{\thiw} \sigma^{\Iop} ) \cong \Vmzr \otimes_{\HaffA} \sigma^{\Iop} = \FSWA (\sigma^{\Iop}). 
\ee
The two equations above prove the first statement, while the second follows by taking duals. 
\end{proof}

\begin{ncor}\label{cor:dim:formula:A}
Let $\sigma \in \ReptGI$. 
Under the $\pq$ specialization we have 
\be
\dim \Wh(\sigma) = \dim \sigma_{U,\psi^{-1}} = \dim \FSWA (\sigma^{\Iop}).
\ee	
In particular, if $m > r$, then $\FSWA$ is an equivalence and $\dim \sigma_{U, \psi^{-1}} >0$ for any $\sigma \in \RepGLrnI$.
\end{ncor}

\begin{nrem}\label{rem:vs:vs:rep:A}
	The isomorphisms in~\eqref{eq:equivalence:Wh:SW:A} are vector space isomorphisms which allow one to endow the space $\sigma_{U, \psi^{-1}}$ and $\Wh(\sigma)$ with the structure of an $\Uqsl$ module or $\SmrA$ module.
	However, if we are willing to restrict to representations of $\thiw$, the isomorphism ~\eqref{eq:iso:WhHecke:FSWA} is an isomorphism of $\End_{\thiw} \twiw \cong \SmrA$ modules. 
\end{nrem}

The corollary allows one to compute $\dim (\sigma_{U,\psi^{-1}})$ for any $\sigma \in \RepGLrnI$, by computing instead the dimension of the corresponding $\Uqsl$ module, for which there is an algorithm by Frenkel--Mukhin~\cite{frenkel:mukhin} and Nakajima~\cites{nakajima,nakajima:annals}.  
These results can then be extended to blocks outside of the principal block by the work of Zou~\cite{zou:gg}.

\tpoint{Unramified principal series}

Let $\chi_{\bfs} = \chi \in (\C^*)^r \cong T_{(\Qs, n)}^{\vee}$. 
Recall the unramified principal series representation $I(\chi)$ of $\GLrn$ from \S\ref{subsub:ups}. 
Under the $\pq$ specialization we have   
\be \label{eq:fswa:Ifixed:A}
 \FSWA \circ (-)^{\Iop} : \RepGLrnI \to \RepUqsl
\ee
is an exact functor, maps parabolic induction into tensor product (here we need the Levi subgroups to be block compatible~\cite{kaplan:lapid:zou}) and is an equivalence into $\Rep^r \Uqsl$ if $\tn=m  > r$.  
Set $\chi_\bfs (\varpi^{\tn ei})=u_i^{-1}$ and $\bfu = (u_1,\cdots,u_r)$. 
This means $u_i = s_i^{-\tn}$.
Set $k = r-i$. 
Then the composition~\eqref{eq:fswa:Ifixed:A} maps 
\be
\label{eq:FBCSW:properties}
\begin{split}
I(\chi_{\bfs}) \mapsto I(\chi_{\bfs})^{\Iop} & \mapsto V_m(w_0 \bfu) := V_m(u_r) \otimes \cdots \otimes V_{m}(u_1), \\
A_{s_{i}} & \mapsto \frac{q u_{i+1}}{u_{i+1}-u_{i}} (PR)_{k,k+1}(u_{i+1}, u_{i}).
\end{split}
\ee

\tpoint{Whittaker coinvariants and quantum affine groups II}
\label{subsub:proof:dim:A}
Let us now reprove~\cite[Theorem 1.1]{bbb} in our setting. 
Recall the functor $(-)_{U,\psi^{-1}}$ from~\S\ref{subsub:whittaker:coinvariants} and the map $A_{s_i}$ from~\eqref{eq:Asi:Whittaker} and
Proposition~\ref{actions:Asi:whit} which we will now make explicit for $\GLrn$. 

Let $\chi = \chi_{\bfs} \in T_{(\Qs, n)}^{\vee} \cong (\C^*)^r$ and write $u_i := \bfs^{-\tn(e_i)} = \chi(\varpi^{-\tn e_i})$ such that $u_{i+1}/u_{i} = \bfs^{\tn \av_i}$.

The space $I(\chi)_{U,\psi^{-1}}$ has basis $W^{\chi}_{\mv}$ for $\mv \in Y / \tY \simeq [ 0, m-1]^r$.
Note that if $s_i \mv = \mv$, then $\tau^{(1)}_{\mv,\mv} + \tau^{(2)}_{\mv, \mv} = \frac{\bfs^{\tn \av_i}-v}{1-\bfs^{\tn \av_i}}$, where we used $\bg_0=-1$. 
In this situation, Proposition~\ref{actions:Asi:whit} becomes:
\be \label{eq:Asi:Wco:explicit}
A_{s_i} : W^{\chi}_{\mv} \mapsto 
\begin{cases}
	\frac{\bfs^{\tn \av_i}-v}{1-\bfs^{\tn \av_i}} W^{s_i \chi}_{\mv} & \text{ if }\quad  \mv_{i}=\mv_{i+1},\\
	\frac{(1-v)\bfs^{\tn \av_i}}{1-\bfs^{\tn \av_i}} W^{s_i \chi}_{\mv} + v \bg_{2(\mv_i-\mv_{i+1})} W^{s_i \chi}_{s_i \mv}, 
	& \text{ if } \quad \mv_i>\mv_{i+1},\\
	\frac{1-v}{1-\bfs^{\tn \av_i}} W^{s_i \chi}_{\mv} + v \bg_{2(\mv_i-\mv_{i+1})} W^{s_i \chi}_{s_i \mv},
	& \text{ if } \quad \mv_i<\mv_{i+1}. 
\end{cases} 
\ee
Define the normalized intertwiner $\barA_{s_i} = \sqrt{v^{-1}} (1-\bfs^{-\tn \av_i})  A_{s_i} = \sqrt{v^{-1}} (1-\frac{u_i}{u_{i+1}})  A_{s_i}$.
\begin{nprop}
	\label{prop:bbb:A}
	Let $\chi = \chi_{\bfs} \in  (\C^*)^r \cong T_{(\Qs, n)}^{\vee}$. 
	Set $k=r-i$.
	There is an isomorphism of vector spaces $\theta_{\chi}: I(\chi)_{U,\psi^{-1}} \to V_m(w_0 \bfu)$ such that the following diagram commutes:
	\be
	\begin{tikzcd}[column sep = 8em, row sep = 2em]
		I(\chi)_{U, \psi^{-1}} \arrow[r, "\theta_{\chi}"] \arrow[d, "{\barA_{s_i}}" left] 
		& V_m(w_0\bfu) \arrow[d, "{P_{k,k+1}R_{k,k+1} (u_{i+1}, u_{i})}"] \\
		I(s_i \chi)_{U, \psi^{-1}} \arrow[r, "\theta_{s_i \chi}"] 
		& V_m(s_k w_0 \bfu)
	\end{tikzcd}
	\ee
\end{nprop}

The above is essentially~\cite[Theorem 1.1]{bbb}, with two differences: first we use an additive character of different conductor, and as such we do not need to shift by $\rhov$ as done in $\loccit$; secondly, by introducing the quantum basis of $I(\chi)_{U, \psi^{-1}}$, we are able to match the (normalized) intertwining integral with the R-matrix on the nose, without a need for Drinfeld twisting the quantum group (which was originally used to introduce Gauss sums in the R-matrix). 

\begin{proof}
Recall the constant $\kappa(\mv)$ defined in~\eqref{eq:vv:qbasis:pbasis}; they satisfy $\kappa(s_i \mv) / \kappa(\mv) =-\sqrt{v}\bg_{\langle \mv, a_i \rangle \Qs(\av_i)}$ from~\eqref{eq:kappa:ratio}. 
Define 
\be
{^{\mathfrak{q}}}W^{\chi}_{\mv} = \kappa (\mv) W^{\chi}_{\mv}.
\ee
In the new basis, the normalized intertwiner $\barA_{s_i}$ acts as follows: 
\be \label{eq:Asi:normalized:quantum:formula}
\barA_{s_i} : {^{\mathfrak{q}}}W^{\chi}_{\mv} \mapsto 
\begin{cases}
	(\sqrt{v} \frac{u_i}{u_{i+1}}-\sqrt{v}^{-1}) {^{\mathfrak{q}}}W^{s_i \chi}_{\mv} & \text{ if }\quad  \mv_{i}=\mv_{i+1},\\
	(\sqrt{v}-\sqrt{v}^{-1}) {^{\mathfrak{q}}}W^{s_i \chi}_{\mv} +
    (\frac{u_i}{u_{i+1}} -1)  {^{\mathfrak{q}}}W^{s_i \chi}_{s_i \mv}, 
	& \text{ if } \quad \mv_i>\mv_{i+1},\\
	\frac{u_i}{u_{i+1}} (\sqrt{v} - \sqrt{v}^{-1}) {^{\mathfrak{q}}}W^{s_i \chi}_{\mv} 
	+(\frac{u_i}{u_{i+1}} -1) {^{\mathfrak{q}}}W^{s_i \chi}_{s_i \mv},
	& \text{ if } \quad \mv_i<\mv_{i+1}. 
\end{cases} 
\ee 
Define the isomorphism
\be \label{eq:iso:Whit:fdUqmod:A}
\theta_{\chi}: I(\chi)_{U,\psi^{-1}} \to V_m(w_0\bfu), \quad 
{^{\mathfrak{q}}}W^{\chi}_{\mv} \mapsto 
v_{m-1-\mv_r} \otimes \cdots \otimes v_{m-1-\mv_1}.
\ee
With this isomorphism, we have the relation 
\be
\theta_{s_i \chi} \circ \barA_{s_i} = P_{k,k+1} R_{k,k+1} (u_{i+1},u_i) \circ \theta_{\chi}
\ee
from comparing~\eqref{eq:Asi:normalized:quantum:formula} to~\eqref{eq:def:Rmatrix:fd}.
\end{proof}

\begin{nrem}
	Note that in Proposition~\ref{prop:bbb:A} we are comparing the normalized intertwiner and R-matrices with no poles.
	As such the result holds for any $\chi$, not only those where $I(\chi)$ is irreducible.
\end{nrem}

\tpoint{An alternate proof of Corollary~\ref{cor:dim:formula:A}}
\label{subsub:alternative:proof:dim:A}
Let us sketch a (somewhat) different proof of Corollary~\ref{cor:dim:formula:A}. 
Assume $\sigma \in \ReptGI$ is irreducible. 
As already noted in Proposition~\ref{prop:subquotient:ups}, $\sigma$ is a subquotient of $I(\chi)$ for some $\chi \in T_{(\Qs, n)}^{\vee}$. 
We will use a stronger statement, namely that there is a $\chi \in T_{(\Qs, n)}^{\vee}$ and $w \in W$ such that $\sigma$ is isomorphic to $\Im A_w$, where $A_w : I(\chi) \mapsto I(w\chi)$ which follows from Zelevinsky classification~\cite{zelevinsky} and is equivalent to a similar statement on the affine Hecke algebra $\HaffA$ via the Borel--Casselman equivalence.
Now since $\thiw \cong \HaffA$ and the Borel Casselman equivalence holds for $\GLrn$, we get the same statement at the metaplectic level (at least for Savin's cover). 

We have isomorphisms of vectors $I(\chi)_{U, \psi^{-1}} \cong i(\chi) \cong V_m(\bfu)$ (for the first isomorphism see \eqref{eq:iso:ichi:Wh}, the second follows by basic dimension count). 
We therefore get isomorphism~\eqref{eq:equivalence:Wh:SW:A} for $\sigma = I(\chi)$ by noting~\eqref{eq:FBCSW:properties}. 

Now let $\sigma \in \ReptGI$ be irreducible and write $\sigma = \Im A_w : I(\chi) \to I(w\chi)$.
Then by~\eqref{eq:FBCSW:properties}, 
\be
\FSWA (\sigma^{\Iop}) \cong \Im R_w,
\ee 
where $R_w$ is the map corresponding to $A_w$ under~\eqref{eq:FBCSW:properties}.
By Proposition~\ref{prop:bbb:A}, we get that
\be
\sigma_{U, \psi^{-1}} = \Im R_w,
\ee 
from which the conclusion follows.

\section{Dualities for the symplectic group}
\label{sec:dualitiesBC}

In this section we will work with the $\Sp_{2r}$ root system $\mcD=\mcD_C$ introduced in~\S\ref{subsub:rootdatumC} and its twist $\mcDt$ built from the data $(\Qs, n)$ introduced in~\S\ref{subsub:twisted:root:datum:C} by the procedure described in~\S\ref{subsub:metrootdatum}.
The corresponding metaplectic group is $\tG = \Sprn$; all $p$-adic objects in this section will be associated to this group. 
Set $n$ odd and  work with the same specialization as in~\S\ref{subsub:pq:specialization:A},~\eqref{eq:padic:specialization} and recall:
\be 
\label{eq:specialization:HaffC:nodd}
v^{-1}= \tau^{2}, \quad  \tau^{-1} = q, \quad n = \tn = m =2d+1.
\ee 
We will use the syntax ``under the $\mathfrak{pq}$ specialization'' when writing down isomorphism of algebras or modules (\cf Remark~\ref{rem:specialization}).
Recall (Remark~\ref{norem:WmcD:WA:WC}) that $s_i \in W_{\mcDC}$ will correspond to $s_{r-i} \in \WC$.

\subsection{Iwahori level dualities}
\label{sub:Iwahori:dualities:C:nodd}
\tpoint{Matching the algebras} 
Recall the affine Hecke algebra $\tHaff$ in \S\ref{subsub:affine:Hecke} for the twisted root datum $\mcDt$ of type C introduced in \S\ref{subsub:twisted:root:datum:C}. 
Since $n$ is odd, therefore $\tn=n$, $\tY = n Y = n \Z^{r}$ and $\tav_i = n \av_i$. 
Write $\YY_i := \YY_{n e_i} \in \tHaff$.
Recall $\HaffC$ introduced in~\S\ref{subsub:aHa:C}.

\begin{nlem}\label{lem:Haff:iso:p:combinatorial:q:C}
	Under the $\pq$ specialization, we have the following isomorphism of algebras
	\be \label{eq:Haff:iso:p:combinatorial:q:C}
	\thiw \cong \tHaff \cong \HaffC, \quad 
	\scrT_j \mapsto \bbT_j \mapsto -q^{-1}T_{r-j}^{-1},\quad 
	\scrT_r \mapsto \TT_r \mapsto -T_0^{-1}, \quad 
	\theta_{n e_i} \mapsto \YY_i \mapsto x_{r+1-i}^{-1},
	\ee
	for $1 \leq j \leq r-1, 1\leq i \leq r$.
\end{nlem}
\begin{proof}
	The left hand side isomorphism is again Proposition~\ref{prop:Haff:HIwa:iso}. 
	On the right hand side, the proof of Lemma~\ref{lem:Haff:iso:p:combinatorial:q} applies verbatim for $j<r$ and all $i$. 
	We need to make sure that $\TT_r \mapsto -T_0^{-1}$ respects the relations. 
	The quadratic relation for $T_0$~\eqref{eq:quadratic:braid:HaffC} becomes, after inverting, negating and replacing $q$ by $\tau^{-1}$ the same as the quadratic relation in~\eqref{eq:Haff:relations1}. 
	All other relations in~\eqref{eq:quadratic:braid:HaffC},~\eqref{eq:Bernstein:HaffC} clearly match with the corresponding $\tHaff$ relations except of $T_0 x_1^{-1}T_0 = q^2 x_1 + (q^2-1)T_0$. 
	
	Now consider the Bernstein relation~\eqref{eq:Haff:relations2} for $\TT_r$ and $\mv =-n e_r$ and recall $\tav_r=n e_r$:
	\be 
	\TT_{r} \YY_{-\tn e_r} - \YY_{\tn e_r} \TT_{r} = (\tau^2-1)\frac{\YY_{-\tn e_r}-\YY_{ \tn e_r}}{1-\YY_{-\tav_r}}
	= -(\tau^2-1) (1+\YY_{\tn e_r}).
	\ee 
	We multiply by $\TT_r$ on the right and write $\YY_{n e_i}=\YY_i$ to obtain 
	\be 
	\begin{split}
	&\TT_{r} \YY_{r}^{-1} \TT_r = 
	\YY_{r} \TT_{r}^2 - (\tau^2-1) (1+\YY_{r}) \TT_r \\  
	&=(\tau^2-1) \YY_{r} \TT_{r} + \YY_{r} \tau^2
	-(\tau^2-1) (1+\YY_{r}) \TT_r
	=\tau^2 \YY_{r} - (\tau^2-1)\TT_r, 
	\end{split}
	\ee
	where in the middle we used the quadratic relation~\eqref{eq:Haff:quadratic:tau}. 
	The equation above becomes after applying the map~\eqref{eq:Haff:iso:p:combinatorial:q:C}: 
	$T_0^{-1} x_1 T_0^{-1} = q^{-2}x_1^{-1} + (q^{-2}-1)T_0^{-1}$ 
	or alternatively 
	$T_0 x_1^{-1}T_0 = q^{2}x_1 + (q^{2}-1)T_0$, the required equation. 

	We have then seen that the relations for $\tHaff$ imply all the relations for $\HaffC$ under the map~\eqref{eq:Haff:iso:p:combinatorial:q:C}. 
	To see the reverse statement, we use the inverse of the isomorphism which maps $T_0 \mapsto -\TT_r^{-1}, T_i \mapsto -\tau^{-1} \TT^{-1}_{r-j}$; 
	one may then check the Bernstein relation~\eqref{eq:Haff:relations2} manually for $\TT_r$ and $\TT_i$ using~\eqref{eq:Bernstein:HaffA},~\eqref{eq:Bernstein:HaffC}.
	We leave the details to the reader.   
\end{proof}

\tpoint{Matching the modules} 
\label{subsub:module:pq:C:nodd}
Recall the modules $\twiw, \VV, \Vmzr$ over $\thiw \cong \tHaff \cong \HaffC$, respectively. 
For $\bfj \in \Z^r$, define $\neg (\bfj)$ to be the number of coefficients $j_i$ in $\bfj$ such that if we write $j_i = k + nl$ for $-d \leq k \leq d$, then $k$ is negative. 
Recall $\neg (\bfj)$ defined in~\S\ref{subsub:qFockspace:C}.

\begin{nprop}\label{prop:iso:module:p:comb:q:C:nodd}
	Under the $\pq$ specialization, we have isomorphisms  
	\be \label{eq:iso:HaffC:module}
	\twiw \cong \VV \cong \Vmzr, \quad \Avg^{-1} (\vvp_{\mv}) \mapsto \vvp_{\mv}, 
	\quad   \vv_{\mv} \mapsto q^{-\neg(\bfj)} w_{\bfj}, \mbox{ where } j_k = \mv_{r+1-k}, 
	\ee
	as modules over the Hecke algebra $\thiw \cong \tHaff \cong \HaffC$. 
\end{nprop}
\begin{proof}
	The first isomorphism is stated in Theorem~\ref{thm:isomorphism:av:iwahori}.
	
	The second map is obviously an isomorphism of vector spaces. 
	It follows from Proposition~\ref{prop:iso:module:p:comb:q} that it is an $\HaffA $ intertwiner (where we view $\HaffA$ as a subalgebra of $\HaffC$). 
	This is because the actions of $\TT_i$ (or $T_i$) and $\YY_i$ (or $x_i$) leave invariant $\Span(w_{\bfj})_{\neg(\bfj)=a}$ for a fixed $a$, so the same argument as in type A works after we renormalize by $q^{-\neg{\bfj}}$ on the appropriate subspace and replace $\boxA$ by $\boxC$.

	We need to check that the map in~\eqref{eq:iso:HaffC:module} intertwines the action of $\TT_r \mapsto -T_0^{-1}$.
	We write the action~\eqref{eq:VV:TT:fundamental} explicitly for $\TT_r$, noting that $n(\av_r)=n = 2d+1$ and $\la \mv, a_r \ra =2\mv_r$:
	\be \label{eq:action:TTr:nodd}
	&\vv_{\mv} \cdot \TT_{r}= 
	\begin{cases}  
		-\tau \vv_{\mv \cdot s_r} & \mbox{ if } -d \leq  \mv_r < 0,   \\
		-\tau \vv_{\mv \cdot s_r} +(\tau^2-1) \vv_{\mv} & \mbox{ if }  0 < \mv_r \leq d,    \\
		-\vv_{\mv} = -\vv_{\mv \cdot s_r}  & \mbox{ if } \mv_r = 0.
	\end{cases} 
	\ee 
	Using the formula for the inverse of $\TT_r$~\eqref{eq:Haff:TT:inverse} we get
	\be \label{eq:action:TTr:inverse:nodd}
	&\vv_{\mv} \cdot (- \TT^{-1}_{r})=
	\vv_{\mv} \cdot (- \tau^{-2} \TT_{r} - (\tau^{-2}-1))= 
	\begin{cases}  
		\tau^{-1} \vv_{\mv \cdot s_r} + (1-\tau^{-2})\vv_{\mv} & \mbox{ if } -d \leq  \mv_r < 0,   \\
		\tau^{-1} \vv_{\mv \cdot s_r} & \mbox{ if }  0 < \mv_r \leq d,    \\
		\vv_{\mv}  & \mbox{ if } \mv_r = 0.
	\end{cases} 
	\ee 
	Noting that if $\mv_r>0$, $\neg(\mv \cdot s_r) = \neg(\mv)+1$, the equation above becomes~\eqref{eq:HaffC:action:T0} under $\TT_r \mapsto -T_0^{-1}, \vv_{\mv} \mapsto q^{-\neg(\bfj)} w_{\bfj}$ as in~\eqref{eq:iso:HaffC:module}.
	This finishes the proof.
\end{proof}

\tpoint{Endomorphism algebra and structure theory}
Proposition~\ref{prop:iso:module:p:comb:q:C:nodd} implies:
\begin{ncor}\label{cor:end:Schur:C}
	Under the $\mfpq$ specialization we have $\End_{\thiw} (\twiw) \cong \SmrC$.
\end{ncor}
As before, this allows one to move several results~\cites{flllw:memoirs1, flllw:memoirs2, flllww:duality} (about basis, multiplication formulas, stabilization etc.) about $\SmrC$ to $\End_{\thiw} (\twiw)$.
We will come back to this point in a subsequent paper.

\tpoint{Intertwiners and $K$-matrices}
Define
\be
\scrS_r := -\scrT_{r}^{-1} (\theta_{n e_{r}}-1) + (1-v) \in \thiw,
\ee
which corresponds to  
$S_0 \in \HaffC$ defined in~\eqref{eq:S0:T0} under the isomorphism~\eqref{eq:Haff:iso:p:combinatorial:q:C}.
\begin{ncor} \label{cor:S0:intertwiner:Kmatrix}
	The $p$-adic map $\scrS_r \in End(\twiw)$ matches the $\UqCslpadic$ $K$-matrix via~\eqref{eq:S0:K}.
\end{ncor} 
As in type A (\cf \S\ref{subsub:intertwiner:Rmatrix}), 
if we denote $\C[\theta] := \C [\theta_{\pm n e_1}, \cdots, \theta_{\pm n e_r}] \subset \thiw$ and for $\bfu \in (\C^*)^r$ we let $M_{\bfu} := \thiw \otimes_{\C[\theta]} \C_{\bfu}$, such that $M_{\bfu} = I(\chi_{\bfu})^{\Iop}$,  
the intertwiners $A_{s_i}$ 
from~\eqref{eq:def:intertwiner} will induce maps on $M_{\bfu}$:
\be
A_{s_{i}} \mapsto 
\frac{\sqrt{v}}{u_{i+1}- u_{i}} \scrS_{i}, \\
A_{s_r} \mapsto 
\frac{u_r}{u_r-1} \scrS_{r}.
\ee
Then Corollary~\ref{cor:S0:intertwiner:Kmatrix} can be seen as a ``universal'' version of Proposition~\ref{prop:bbb:C}. 

\subsection{Spherical level dualities}
We work with the same $\pq$ specialization as in~\S\ref{sub:Iwahori:dualities:C:nodd}.

\tpoint{Matching the algebras}
Recall the algebras $\thsp$ from~\S\ref{subsub:thsp:padic}, $\tHsph$ from \S\ref{subsub:spherical:Hecke:VVsph} and $\HsphC$ from \eqref{eq:def:qFC:HsphC}. 
\begin{nlem}
	Under the $\mfpq$ specialization, we have the following isomorphism of algebras
	\be \label{eq:Hsph:iso:p:combinatorial:q:C}
	\thsp \cong \tHsph \cong \HsphC.  
	\ee
\end{nlem}
\begin{proof}
	The first part is again~\eqref{eq:Hsph:iso:padic:combinatorial}. 
	The second part follows from Lemma~\ref{lem:Haff:iso:p:combinatorial:q:C} noting that  
	\be \label{eq:epsilon:to:Cr}
	\epsilon \in \tHaff \mapsto q^{-2r^2}\Cr \in \HsphC \quad 
	\mbox{ under the isomorphism}~\eqref{eq:Haff:iso:p:combinatorial:q:C}.
	\ee
	Indeed, note that the map $\bbT_j \to -q^{-1}T_{r-j}^{-1}$ maps the trivial module of the finite part of $\HaffC$ to the sign module of the finite part of $\HaffA$.
	Because of the different normalization of the quadratic relation for $T_0$~\eqref{eq:quadratic:braid:HaffC}, the idempotent in $\HaffC$ corresponding to the sign module will satisfy precisely~\eqref{eq:Cr:properties}.   
	Then $\epsilon$ and $\Cr$ differ by a scalar; to compute the scalar, note that $\epsilon^2 = \mcP_{\WC} (q^{-2})\epsilon$, $(\Cr)^2 = \mcP_{\WC}(q^{2})\Cr$, which implies the ratio is $\mcP_{\WC}(q^{-2})/\mcP_{\WC}(q^2) = q^{-2\ell(w_0)}=q^{-2r^2}$.
\end{proof}

\tpoint{Matching the Fock space}
\begin{nprop}\label{prop:iso:sph:module:p:comb:q:C:nodd}
	Under the $\pq$ specialization, we have the following isomorphism of $\thsp \cong \tHsph \cong \HsphC$ modules:
	\be 
	\twsp \cong \VVsph \cong \FqC, 
	\quad J_{\mv} \mapsto v^{- \langle \mv, \rho \rangle }[\vvp_{\mv}], \quad 
	[\vv_{\mv}] \mapsto q^{-2r^2 - \neg(\bfj)} [w_{\bfj}], \mbox{ where } j_k = \mv_{r+1-k}.
	\ee
\end{nprop}
\begin{proof}
	The first isomorphism is~\eqref{eq:Wsph:iso:p:combinatorial}.
	The second isomorphism follows from Proposition~\ref{prop:iso:module:p:comb:q:C:nodd} and~\eqref{eq:epsilon:to:Cr}. 
\end{proof}

We immediately get the following Corollary:
\begin{ncor}
	There is a left action of $\UqCslpadic$ on $\twsp$. 
\end{ncor}
\noindent Together with J. Li and Przeździecki, we plan to study canonical basis of $\FqC$ in a future work.

\subsection{Finite dimensional dualities}
\tpoint{Whittaker coinvariants and quantum affine groups}
Recall that we work with $\tG = \Sprn$.
\begin{nthm}\label{thm:functor:equivalence:C}
	Let $\sigma \in \ReptGI$. 
	Under the $\pq$ specialization we have 
	\be \label{eq:equivalence:Wh:SW:C}
	\Wh(\sigma) \cong \FSWC (\sigma^{\Iop})^*, \quad
	\sigma_{U,\psi^{-1}} \cong \FSWC (\sigma^{\Iop}). 
	\ee	
\end{nthm}
\begin{proof}
	The proof works exactly like the proof of Theorem~\ref{thm:functor:equivalence:A}: 
	Proposition~\ref{prop:functor:equiv:padic} stays the same and we now use Proposition~\ref{prop:iso:module:p:comb:q:C:nodd} and~\eqref{eq:def:SWaffine:C}.
\end{proof}

\begin{ncor}\label{cor:dim:formula:C}
	Let $\sigma \in \ReptGI$. 
	Under the $\pq$ specialization we have 
	\be
	\dim \Wh(\sigma) = \dim \sigma_{U,\psi^{-1}} = \dim \FSWC (\sigma^{\Iop}).
	\ee	
\end{ncor}

As in Remark~\ref{rem:vs:vs:rep:A}, we may upgrade the isomorphisms to isomorphisms of $\SmrC$ modules.
But now the Theorem and Corollary are a lot weaker, as we do not understand the theory of Frenkel--Mukhin and Nakajima on how to compute dimensions of irreducible $\UqCsl$ representations. 
In fact we do not even know when $\FSWC$ is an equivalence. 
There is a lot of interest recently in quantum affine symmetric pairs~\cites{appel:przezdziecki,appel:vlaar,li:przezdziecki}, so we hope these questions will be answered in the near future.

\tpoint{Unramified principal series}

Let $\chi=\chi_{\bfs} \in  T_{(\Qs, n)}^{\vee}$ and let $I(\chi)$ be the unramified principal series representation of $\Sprn$ introduced in \S\ref{subsub:ups}.
Working under the $\pq$ specialization we have   
\be 
\FSWC \circ (-)^{\Iop} : \RepSprnI \to \RepUqCsl
\ee
is an exact functor. 
Let $k=r-i$ and set $u_i = \chi(\varpi^{-n e_i})$.
The composition maps 
\be
\begin{split} 
\label{eq:FBCSW:properties:C}
I(\chi_{\bfs}) \mapsto I(\chi_{\bfs})^{\Iop} \mapsto V_m(u_r) \otimes \cdots \otimes V_{m}(u_1), \\
A_{s_i} \mapsto \frac{\sqrt{v} u_{i+1}}{u_{i+1}-u_i}P_{k,k+1}R_{k,k+i}(u_{i+1}, u_{i}), \qquad
A_{s_r} \mapsto  \frac{u_r}{u_r-1} K_1(u_r).
\end{split}
\ee

\tpoint{Whittaker coinvariants and quantum affine groups II}

Let $\chi = \chi_{\bfs} \in T_{(\Qs, n)}^{\vee} \cong (\C^*)^r$. 
Write $u_i = \bfs^{-\tn(e_i)} = \chi(\varpi^{-\tn e_i})$ such that $u_{i+1}/u_{i} = \bfs^{\tn \av_i}$ and $u_{r} = \bfs^{-\tn \av_r}$.

The space $I(\chi)_{U,\psi^{-1}}$ (see~\S\ref{subsub:whittaker:coinvariants}) has basis $W^{\chi}_{\mv}$ for $\mv \in Y / \tY \simeq [-d, d]^r$.
In this setting, Proposition~\ref{actions:Asi:whit} says that $A_{s_i}$ will be given by~\eqref{eq:Asi:Wco:explicit} for $i < r$ and
\be
A_{s_r} : W^{\chi}_{\mv} \mapsto 
\begin{cases}
	\frac{\bfs^{\tn \av_r}-v}{1-\bfs^{\tn \av_r}} W^{s_r \chi}_{\mv} & \text{ if }\quad  \mv_{r}=0,\\
	\frac{(1-v)\bfs^{\tn \av_r}}{1-\bfs^{\tn \av_r}} W^{s_r \chi}_{\mv} + v \bg_{2\mv_r} W^{s_r \chi}_{s_r \mv}, 
	& \text{ if } \quad \mv_r>0,\\
	\frac{1-v}{1-\bfs^{\tn \av_r}} W^{s_r \chi}_{\mv} + v \bg_{2\mv_r} W^{s_r \chi}_{s_r \mv},
	& \text{ if } \quad \mv_r<0. 
\end{cases} 
\ee
As before we consider the normalized intertwiner 
\be
\barA_{s_i} = \sqrt{v}^{-1} (1-\bfs^{-\tn \av_i})  A_{s_i} \mbox{ for } i < r 
\quad \mbox{ and } \quad 
\barA_{s_r} = (1-\bfs^{\tn \av_r})  A_{s_r}.
\ee

\begin{nprop}
	\label{prop:bbb:C}
	Let $\chi \in T_{(\Qs, n)}^{\vee}$ with $u_i = \bfs^{-\tn(e_i)} = \chi(-\varpi^{\tn e_i})$. 
	There is an isomorphism of vector spaces $\theta_{\chi}: I(\chi)_{U,\psi^{-1}} \to V_m(u_r) \otimes \cdots \otimes V_{m}(u_1)$ such that the following diagrams commutes:
	\be
	& \begin{tikzcd}[column sep = 8em, row sep = 2em]
		I(\chi)_{U, \psi^{-1}} \arrow[r, "\theta_{\chi}"] \arrow[d, "{\barA_{s_i}}" left] 
		& V_m(u_r) \otimes \cdots \otimes V_m(u_{i+1}) \otimes V_{m}(u_{i}) \otimes \cdots \otimes V_m(u_1) \arrow[d, "{P_{k,k+1}R_{k,k+1} (u_{i+1}, u_{i})}" left] \\
		I(s_i \chi)_{U, \psi^{-1}} \arrow[r, "\theta_{s_i \chi}"] 
		& V_m(u_r) \otimes \cdots \otimes V_m(u_{i}) \otimes V_{m}(u_{i+1}) \otimes \cdots  \otimes V_m(u_1)
	\end{tikzcd}
	\\
	& \begin{tikzcd}[column sep = 8em, row sep = 2em]
		I(\chi)_{U, \psi^{-1}} \arrow[r, "\theta_{\chi}"] \arrow[d, "{\barA_{s_r}}" left] 
		& V_m(u_r) \otimes \cdots \otimes V_m(u_1) \arrow[d, "{K_{1} (u_r)}"] \\
		I(s_r\chi)_{U, \psi^{-1}} \arrow[r, "\theta_{s_r \chi}"] 
		& V_m(u_r^{-1}) \otimes \cdots \otimes V_m(u_1)
	\end{tikzcd}
	\ee
\end{nprop}

\begin{proof}
	Recall the quantity $\neg (\mv)$ defined in~\S\ref{subsub:module:pq:C:nodd}. 
	Define the quantum basis  
	\be \label{eq:quantum:basis:fd:C}
	{^{\mathfrak{q}}}W^{\chi}_{\mv} = q^{- \neg(\mv)} \kappa(\mv) W^{\chi}_{\mv}.
	\ee
	With respect to this new basis, the action of $\barA_{s_i}$ for $i < r$ is given by~\eqref{eq:Asi:normalized:quantum:formula} as $\barA_{s_i}$ leaves invariant subspaces with fixed $\neg (\bfj)$. 
	The action of $\barA_{s_r}$ is given by 
	\be \label{eq:Asr:bbb:C}
	\barA_{s_r} : {^{\mathfrak{q}}}W^{\chi}_{\mv} \mapsto 
	\begin{cases}
	(\bfs^{\tn \av_r}-v) {^{\mathfrak{q}}}W^{s_r \chi}_{\mv} & \text{ if }\quad  \mv_{r}=0,\\
	(1-v)\bfs^{\tn \av_r} {^{\mathfrak{q}}}W^{s_r \chi}_{\mv} - 
	v (1-\bfs^{\tn \av_r})  {^{\mathfrak{q}}}W^{s_r \chi}_{s_r \mv}, 
	& \text{ if } \quad \mv_r>0,\\
	(1-v) {^{\mathfrak{q}}}W^{s_r \chi}_{\mv} - (1-\bfs^{\tn \av_r}) {^{\mathfrak{q}}}W^{s_r \chi}_{s_r \mv},
	& \text{ if } \quad \mv_r<0. 
	\end{cases} 
	\ee 
	Define the isomorphism 
	\be \label{eq:iso:Whit:fdUqmod:C}
	\theta_{\bfu}: I(\chi)_{U,\psi^{-1}} \to V_m(u_r) \otimes \cdots \otimes V_{m}(u_1), \quad 
	{^{\mathfrak{q}}}W^{\chi}_{\mv} \mapsto v_{-\mv_r} \otimes \cdots \otimes v_{-\mv_1}.
	\ee
	The commutativity of the left diagram is the same as in Proposition~\ref{prop:bbb:A}. 
	The commutativity of the right diagram follows from equations~\eqref{eq:Asr:bbb:C} and~\eqref{eq:K:matrix:fd}.
\end{proof}
	
\begin{nrem}
	Note that the map in~\eqref{eq:iso:Whit:fdUqmod:C} is consistent with the map in~\eqref{eq:iso:Whit:fdUqmod:A} as far as $\barA_{s_i}$ for $i <r$ are concerned.
	The coefficient $m-1-\mv_i$ is replaced by $-\mv_i$ because we replaced $\boxA = [0,m-1]^r$ by $\boxC = [-d,d]^{r}$.  
	So we could have used the basis defined in~\eqref{eq:quantum:basis:fd:C} with the factor $\sqrt{v}^{-\neg(\mv)}$ in the proof of Proposition~\ref{prop:bbb:A} (but that would obviously complicate things for no real gain).
\end{nrem}

\bibliography{pqdual}
\end{document}